\documentclass[11pt, reqno]{amsart}
\usepackage{amssymb,latexsym,amsmath,amsfonts,mathdots,enumitem}
\usepackage{latexsym}
\usepackage[mathscr]{eucal}
\usepackage{soul,xcolor}
\usepackage{colortbl,xcolor}
\usepackage{lmodern}
\usepackage{sansmathaccent}
\usepackage[utf8]{inputenc}

\usepackage{tikz}
\usetikzlibrary{shapes,arrows}
\usetikzlibrary{matrix,calc,shapes,arrows,positioning}
\pdfmapfile{+sansmathaccent.map}

\newcommand{\D}{\mathbb D}\newcommand{\T}{\mathbb T}\newcommand{\C}{\mathbb C}\newcommand{\G}{\mathbb G}
\usepackage[a4paper,margin=25mm]{geometry}
\numberwithin{equation}{section}

\theoremstyle{plain}

\newtheorem{thm}{Theorem}[section]

\newtheorem{cor}[thm]{Corollary}
\newtheorem{lem}[thm]{Lemma}
\newtheorem{prop}[thm]{Proposition}
\theoremstyle{definition}

\newtheorem{rem}[thm]{Remark}

\numberwithin{equation}{section}

\def\C{{\mathbb C}}

\def\beq{\begin{eqnarray}}
\def\eeq{\end{eqnarray}}
\def\beqa{\begin{eqnarray*}}
\def\eeqa{\end{eqnarray*}}

\def\beqn{\begin{equation}}
\def\eeqn{\end{equation}}

\def\mg#1{}

\renewcommand{\epsilon}{\varepsilon}
\renewcommand{\phi}{\varphi}

\begin{document}

\title[Function theory and Toeplitz operators on coefficient domains]{Function Theory, Toeplitz Operators and Invariant Geometry of Domains Associated with $\mu$-Synthesis}
\author{Aparna Gupta, \, Shubhankar Mandal, \, Avijit Pal, \ and \, Bhaskar Paul}

\address[A. Gupta] {Department of Mathematics, IIT Bhilai, 6th Lane Road, Jevra, Chhattisgarh 491002}
	\email{A. Gupta:aparnagupta@iitbhilai.ac.in}
	
\address[S. Mandal]{Department of Mathematics, IIT Bhilai, 6th Lane Road, Jevra, Chhattisgarh 491002}
\email{S. Mandal:shubhankarm@iitbhilai.ac.in}

\address[A. Pal]{Department of Mathematics, IIT Bhilai, 6th Lane Road, Jevra, Chhattisgarh 491002 }
\email{A. Pal:avijit@iitbhilai.ac.in}
\address[B. Paul]{Department of Mathematics, IIT Bhilai, 6th Lane Road, Jevra, Chhattisgarh 491002}
	\email{B. Paul:bhaskarpaul@iitbhilai.ac.in} 



\begin{abstract}
We develop a function-theoretic and operator-theoretic framework
for a family of domains $G_{1,n}\subset\mathbb C^{2n+1}$
arising from the structured singular value associated with
uncertainty matrices of the form $\operatorname{diag}(z,wI_n)$.
We establish intrinsic characterizations of these domains and
their closures in terms of polynomial nonvanishing and rational
Schur functions, and investigate their polynomial convexity
and approximation properties. We identify the distinguished
boundary with the extremal set of the highest mixed coefficient
and show that every point of this boundary is a polynomial
peak point. The reflection identities characterizing the
distinguished boundary provide the foundation for a
Brown--Halmos-type characterization of Toeplitz operators on
the associated boundary Hardy spaces. For a natural product
measure, we obtain an orthogonal Fourier decomposition of
the Hardy space and establish its faithful realization as a
reproducing kernel Hilbert space of holomorphic functions.
We further derive moment-matrix representations of the
Szeg\"{o} and Bergman kernels, together with a matrix-weighted
fibre decomposition of the latter. Exploiting the automorphisms
induced by variable-wise M\"obius transformations, we obtain
an explicit formula for the Bergman kernel along a distinguished
automorphism orbit and determine the corresponding pullback
of the Bergman metric. We also establish a prescribed-denominator
transfer-function realization theorem, which identifies the
coefficient images of the structured singular value ball and
the operator norm ball. Concerning the invariant geometry,
we construct rational complex geodesics through every point
of $G_{1,n}$ and identify the symmetrized $(n+1)$-disc as a
holomorphic retract, thereby establishing the failure of the
triangle inequality for the Lempert function whenever $n\geq2$.
Finally, we investigate the operator-algebraic structure of
the associated Toeplitz operators, obtaining complete isometric
and complete order embeddings of the symbol space, an essential
norm formula, and a continuous-symbol exact sequence for the
Toeplitz $C^*$-algebra.
\end{abstract}
\maketitle
\section{Introduction}

The interplay between complex function theory, operator theory
and robust control has provided a rich source of problems
concerning the geometry and function theory of nonconvex
domains in several complex variables. A particularly important
class of such domains arises from the structured singular
value, which plays a fundamental role in the formulation of
robust stability and $\mu$-synthesis problems. The study of
these domains provides a framework in which certain
matrix-valued interpolation problems can be reformulated
as scalar-valued interpolation problems on higher-dimensional
complex domains. This connection has motivated extensive
investigations into their function-theoretic, geometric and
operator-theoretic properties.
Among the most prominent examples of domains arising in
this context are the symmetrized bidisc and the tetrablock.
The function theory of the symmetrized bidisc, particularly
its interpolation theory and invariant geometry, has been
investigated extensively by Agler and Young \cite{AY}
and Costara \cite{Costara}. The tetrablock was introduced
by Abouhajar, White and Young \cite{AWY} in connection with
a Schwarz interpolation problem arising from $\mu$-synthesis.
These domains exhibit several remarkable properties that
distinguish them from classical convex domains. In particular,
their function theory reflects the algebraic structure of
the underlying matrix uncertainty, while their boundary
geometry gives rise to natural classes of operators on
Hilbert spaces. Subsequent investigations by Bharali
\cite{Bharali} and Zapa{\l}owski \cite{Zap} have extended
this circle of ideas to more general domains associated
with the structured singular value.
The present paper is concerned with a family of coefficient
domains associated with an uncertainty structure consisting
of one scalar block and one repeated scalar block. Our
principal objective is to develop a unified framework for
the study of their boundary geometry, spaces of holomorphic
functions, Toeplitz operators, matricial realizations and
invariant distances. A central theme of this investigation
is that the algebraic relations characterizing the
distinguished boundary have consequences extending beyond
the boundary geometry itself. Indeed, these relations
provide the foundation for the construction of natural
Hardy spaces, the characterization of Toeplitz operators
and the construction of complex geodesics.
For a positive integer $n$, consider the uncertainty
structure
\[
E_{1,n}
=
\left\{
\begin{pmatrix}
z&0\\
0&wI_n
\end{pmatrix}
:z,w\in\mathbb C
\right\}.
\]
Associated with this structure is the structured singular
value $\mu_{1,n}$, defined on $M_{n+1}(\mathbb C)$ by
\[
\mu_{1,n}(M)
=
\left(
\inf
\left\{
\max\{|z|,|w|\}:
\det\left(
I_{n+1}-M\operatorname{diag}(z,wI_n)
\right)=0
\right\}
\right)^{-1},
\]
where the reciprocal of the infimum of the empty set
is understood to be zero. Thus, $\mu_{1,n}(M)$ measures
the reciprocal of the smallest norm of a structured
perturbation that renders the corresponding matrix
singular. For the role of the structured singular value
in robust control and $\mu$-synthesis, we refer the reader
to Packard and Doyle \cite{PD}.
The determinant
\(
\det\left(
I_{n+1}-M\operatorname{diag}(z,wI_n)
\right)
\)
is a polynomial of degree at most one in $z$ and of
degree at most $n$ in $w$. Consequently, it admits a
unique representation of the form
\[
\det\left(
I_{n+1}-M\operatorname{diag}(z,wI_n)
\right)
=
Q_{\textbf{y}}(w)-zP_{\textbf{x}}(w),
\]
where
\begin{align*}
Q_{\textbf{y}}(w)
=
1+\sum_{j=1}^{n}(-1)^j y_jw^j,\quad
P_{\textbf{x}}(w)
=
\sum_{j=1}^{n+1}(-1)^{j-1}x_jw^{j-1},
\end{align*}
with
\(
\textbf{x}=(x_1,\ldots,x_{n+1})\in\mathbb C^{n+1},
\textbf{y}=(y_1,\ldots,y_n)\in\mathbb C^n.
\)
This representation determines a polynomial coefficient
map
\[
\pi:M_{n+1}(\mathbb C)\longrightarrow\mathbb C^{2n+1},
\qquad
\pi(M)=(\textbf{x},\textbf{y}).
\]
Throughout this paper, $\mathbb D$ denotes the open unit
disc in the complex plane and $\mathbb T$ denotes the
unit circle. For $(\textbf{x},\textbf{y})\in\mathbb C^{2n+1}$, write
\[
R_{\textbf{x},\textbf{y}}(z,w)=Q_{\textbf{y}}(w)-zP_{\textbf{x}}(w).
\]
We consider the coefficient domain
\[
G_{1,n}
=
\left\{
(\textbf{x},\textbf{y})\in\mathbb C^{2n+1}:
R_{\textbf{x},\textbf{y}}(z,w)\neq0
\text{ for all }
(z,w)\in\overline{\mathbb D}^{\,2}
\right\},
\]
and denote its closure by
\(
\Gamma_{1,n}=\overline{G_{1,n}}.
\)
For $n=1$, the domain $G_{1,1}$ coincides, up to a
permutation of coordinates, with the tetrablock. Thus,
the family $\{G_{1,n}\}_{n\geq1}$ may be regarded as a
natural extension of the tetrablock associated with
uncertainty structures having a repeated scalar block.
Let $s_j$ denote the $j$th elementary symmetric
polynomial in $n$ variables, and let
\[
\mathbb G_n
=
\left\{
\big(s_1(\lambda),\ldots,s_n(\lambda)\big):
\lambda\in\mathbb D^n
\right\}
\]
be the symmetrized $n$-disc. We write
$\Gamma_n=\overline{\mathbb G_n}$.
One of the fundamental observations underlying our
investigation is that membership in $G_{1,n}$ admits
a description in terms of the symmetrized $n$-disc
and a rational Schur function. More precisely,
\[
(\textbf{x},\textbf{y})\in G_{1,n}
\quad\Longleftrightarrow\quad
\textbf{y}\in\mathbb G_n
\quad\text{and}\quad
\left\|\frac{P_{\textbf{x}}}{Q_{\textbf{y}}}\right\|_{H^\infty(\mathbb D)}
<1.
\]
This characterization separates the stability of the
denominator from the contractivity of the associated
rational function.
In particular, the projection onto the denominator
coordinates identifies $\mathbb G_n$ as the base of
a family of balanced convex fibres. For a fixed
$y\in\mathbb G_n$, the corresponding fibre is given by
\[
F_{\textbf{y}}
=
\left\{
x\in\mathbb C^{n+1}:
\left\|\frac{P_{\textbf{x}}}{Q_{\textbf{y}}}\right\|_\infty<1
\right\}.
\]
Each $F_y$ is the open unit ball of a norm on
$\mathbb C^{n+1}$. Although the entire domain need not
be convex, this fibrewise convexity is particularly
useful in the study of its holomorphic functions,
Bergman spaces and invariant geometry.
The first part of the paper is devoted to the
geometric and function-theoretic properties of
$G_{1,n}$ and its closure. The defining polynomial
$R_{\textbf{x},\textbf{y}}$ provides a convenient means of reducing
certain multivariable questions to one-variable
polynomial problems. In particular, diagonal
restrictions of the form
\(
t\longmapsto R_{\textbf{x},\textbf{y}}(\lambda t,t), \lambda\in\mathbb T,
\)
yield coefficient estimates through elementary
symmetric functions of the reciprocals of the roots. Together with the weighted radial transformations
\[
\delta_r(\textbf{x},\textbf{y})
=
\left(
(r^jx_j)_{j=1}^{n+1},
(r^jy_j)_{j=1}^{n}
\right),
\quad 0\leq r\leq1,
\]
these estimates establish boundedness and
contractibility of the coefficient domain and
lead to a polynomial nonvanishing characterization
of its closure.
We further establish polynomial convexity of
$\Gamma_{1,n}$ and show that every continuous
function on $\Gamma_{1,n}$ which is holomorphic
on $G_{1,n}$ can be approximated uniformly by
coordinate polynomials. In other words, if
\(
A(G_{1,n})
=
C(\Gamma_{1,n})\cap\mathcal O(G_{1,n})
\)
and $P(\Gamma_{1,n})$ denotes the uniform closure
of the coordinate polynomials on $\Gamma_{1,n}$,
then
\(
A(G_{1,n})=P(\Gamma_{1,n}).
\)
A central result of the boundary analysis is the
identification of the distinguished boundary of
$G_{1,n}$. We establish that
\[
bG_{1,n}
=
\left\{
(\textbf{x},\textbf{y})\in\Gamma_{1,n}:
|x_{n+1}|=1
\right\}.
\]
Moreover, the points of this extremal set are
characterized by the reflection relations
\(
x_j
=
x_{n+1}\overline{y_{n+1-j}},
 1\leq j\leq n.
\)
Consequently, the map
\(
\tau:\Gamma_n\times\mathbb T
\longrightarrow bG_{1,n}
\)
defined by
\[
\tau(y,\eta)
=
\left(
\eta\overline{y_n},
\ldots,
\eta\overline{y_1},
\eta,
y_1,\ldots,y_n
\right)
\]
is a homeomorphism.
The proof of the distinguished-boundary
characterization combines polynomial reflection,
a family of rational analytic discs attached to
the extremal set, and an explicit construction of
polynomial peak functions. In particular, we show
that every point of $bG_{1,n}$ is a polynomial
peak point for $\Gamma_{1,n}$.
The significance of these reflection identities
extends beyond the description of the distinguished
boundary. They express the conjugates of the
coordinate functions in terms of holomorphic
coordinates and the inverse of a single unimodular
coordinate. This algebraic feature is the starting
point of the operator-theoretic investigations
undertaken in the subsequent sections.

The study of Toeplitz operators on Hardy spaces
originates in the classical work of Brown and
Halmos \cite{BHclass}. Their characterization of
Toeplitz operators on the Hardy space of the unit
disc in terms of the unilateral shift provides
a fundamental connection between boundary function
theory and operator theory.
In the present setting, let $\mu$ be a finite
positive Borel measure of full support on
$bG_{1,n}$, and consider the boundary Hardy space
\[
\mathcal H
=
H^2(bG_{1,n},\mu)
=
\overline{
\mathbb C[\textbf{x},\textbf{y}]|_{bG_{1,n}}
}^{\,L^2(bG_{1,n},\mu)}.
\]
Let
\(
(S_1,\ldots,S_{n+1},T_1,\ldots,T_n)
\)
denote the tuple of coordinate multiplication
operators on $\mathcal H$.
The reflection identities on the distinguished
boundary imply that the coordinate multiplier
$S=S_{n+1}$ is an isometry satisfying
\[
S_j=T_{n+1-j}^*S,
\quad
T_j=S_{n+1-j}^*S,
\quad 1\leq j\leq n.
\]
Furthermore, multiplication by $x_{n+1}$ on the
ambient boundary $L^2$ space is the minimal unitary
extension of $S$.
This minimality property is the principal ingredient
in establishing a Brown--Halmos-type characterization
of Toeplitz operators. For
$\varphi\in L^\infty(bG_{1,n},\mu)$, define
\(
\mathcal T_\varphi
=
P_{\mathcal H}M_\varphi|_{\mathcal H}.
\)
We prove that an operator $A\in\mathcal B(\mathcal H)$
is of the form $\mathcal T_\varphi$ if and only if
\begin{align*}
S^*AS=A,\quad
S_j^*AS=AT_{n+1-j},\quad
T_j^*AS=AS_{n+1-j},\quad
\quad 1\leq j\leq n.
\end{align*}
The symbol is uniquely determined up to equality
almost everywhere, and the correspondence
$\varphi\mapsto\mathcal T_\varphi$ is isometric.
The proof proceeds by first lifting an operator
satisfying the classical Brown--Halmos relation
to the minimal unitary extension of $S$. The
remaining relations are then used to show that
the lifted operator commutes with the entire
boundary multiplication algebra. In this manner,
the geometry of the distinguished boundary
determines the additional algebraic conditions
required for the characterization of Toeplitz
operators.
We subsequently exploit the product parametrization
of $bG_{1,n}$ to obtain a concrete model of the
boundary Hardy space. For the measure induced by
normalized Lebesgue measure on $\mathbb G_n$ and
normalized Haar measure on $\mathbb T$, we obtain
an orthogonal Fourier decomposition in terms of
an increasing family of coefficient spaces.
This decomposition identifies the wandering
subspace of the distinguished-coordinate isometry
and establishes that it is a pure isometry of
infinite multiplicity.
As an immediate operator-theoretic consequence,
the only compact Toeplitz operator on the
resulting Hardy space is the zero operator.

The construction of a Hardy space as a closed
subspace of a boundary $L^2$ space does not, by
itself, guarantee that its elements admit a
holomorphic realization on the underlying domain.
Establishing boundedness of interior point
evaluations is therefore an essential analytic
step in the development of the function theory
of these spaces.
For the product boundary measure described above,
we establish that, for every compact subset
$L\subset G_{1,n}$, there exists a constant
$C_L>0$ such that
\[
\sup_{Z\in L}|p(Z)|^2
\leq
C_L\int_{bG_{1,n}}|p|^2\,d\mu
\]
for every holomorphic polynomial $p$.
The proof combines the analytic discs arising
from the boundary analysis with subharmonic
mean-value inequalities, volume averaging and
a change of variables in the product
parametrization of the distinguished boundary.
Using these estimates and the torus symmetries
of the domain, we establish a faithful
holomorphic realization of the boundary Hardy
space as a reproducing kernel Hilbert space
on $G_{1,n}$. The general theory of reproducing
kernels goes back to Aronszajn \cite{Aronszajn};
the principal issue here is to obtain the
evaluation estimates from the specific
geometry of the coefficient domain.
The torus action also yields an orthogonal
decomposition into finite-dimensional polynomial
weight spaces. By introducing the corresponding
boundary moment matrices $C_q$, we obtain the
Szeg\"{o} kernel representation
\[
\mathbb S(Z,W)
=
\sum_q
M_q(Z)^TC_q^{-1}\overline{M_q(W)},
\]
where $M_q$ is the column of monomials of weight
$q$. The series converges locally uniformly
on $G_{1,n}\times G_{1,n}$.

 A further objective of this paper is to clarify
the relationship between the intrinsic coefficient
description of $G_{1,n}$ and the matricial
description arising from the structured singular
value.
Given a point $(\textbf{x},\textbf{y})\in G_{1,n}$, the rational
function $\frac{P_{\textbf{x}}}{Q_{\textbf{y}}}$ belongs to the strict Schur
class. However, a realization of this rational
function alone need not retain the prescribed
denominator $Q_{\textbf{y}}$, particularly when the numerator
and denominator have common factors.
To overcome this difficulty, we construct a
state-space realization whose state matrix has
the prescribed characteristic polynomial.
A strict storage inequality then allows us
to obtain a strictly contractive colligation
through a change of state coordinates.
More precisely, we establish the existence
of a matrix
\[
M=
\begin{pmatrix}
a&b\\
c&D
\end{pmatrix}
\in M_{n+1}(\mathbb C),
\qquad \|M\|<1,
\]
such that
\[
Q_y(w)=\det(I_n-wD)\quad\text{
and}\quad
\frac{P_{\textbf{x}}}{Q_{\textbf{y}}}
=
a+wb(I_n-wD)^{-1}c.
\]
The argument does not require the realization
to be minimal and therefore accommodates
possible cancellations between $P_x$ and $Q_y$.
As a consequence, we obtain the matricial
identifications
\[
G_{1,n}
=
\pi\left(
\{M\in M_{n+1}(\mathbb C):\|M\|<1\}
\right)\quad \text{
and}\quad
G_{1,n}
=
\pi\left(
\{M\in M_{n+1}(\mathbb C):
\mu_{1,n}(M)<1\}
\right).
\]
A compactness argument further yields
\(
\Gamma_{1,n}
=
\pi\left(
\{M\in M_{n+1}(\mathbb C):\|M\|\leq1\}
\right).
\)
These identities connect the intrinsic
function theory of the coefficient domain
with its original matrix-theoretic motivation.
In addition to the boundary Hardy spaces,
we investigate the Bergman space $A^2(G_{1,n})$
defined with respect to Lebesgue volume on
the interior of the domain.
The torus invariance of $G_{1,n}$ yields an
orthogonal decomposition of its Bergman space
into finite-dimensional polynomial weight
spaces. Introducing the associated interior
moment matrices $H_q$, we obtain the
representation
\[
B_{G_{1,n}}(Z,W)
=
\sum_q
M_q(Z)^TH_q^{-1}\overline{M_q(W)}
\]
for the Bergman kernel, with locally uniform
convergence.
The balanced convex structure of the fibres
over $\mathbb G_n$ provides a second,
complementary description. By decomposing
holomorphic functions according to their
homogeneous degrees in the numerator
coordinates, we identify the corresponding
Bergman subspaces with matrix-weighted spaces
of holomorphic functions on $\mathbb G_n$.
This yields a fibrewise representation of
the Bergman kernel in terms of matrix-valued
reproducing kernels on the base.
Although these representations involve
moment matrices whose entries are generally
not explicit, the automorphism structure
of the domain allows us to obtain a closed
formula for the Bergman kernel when one
argument belongs to a particular orbit.
For $(a,b)\in\mathbb D^2$, let $\xi(a,b)$
denote the coefficient point corresponding
to the polynomial
\(
(1-az)(1-bw)^n.
\)
We show that variable-wise M\"obius
transformations induce biholomorphic
automorphisms of $G_{1,n}$ and that the
points $\xi(a,b)$ belong to the automorphism
orbit of the origin.
An explicit computation of the complex
Jacobian of these automorphisms, together
with the transformation law for Bergman
kernels (see \cite{Krantz}), yields
\[
B_{G_{1,n}}(Z,\xi(a,b))
=
\frac{1}{
\operatorname{Vol}(G_{1,n})
R_Z(\overline a,\overline b)^{2n+2}
}.
\]
In particular, the Bergman kernel does not
vanish whenever either argument belongs
to this orbit.
The formula also provides explicit
information about the Bergman metric.
Writing $g_{G_{1,n}}$ for the Bergman
metric, we obtain
\[
\xi^*g_{G_{1,n}}
=
(2n+2)
\frac{|da|^2}{(1-|a|^2)^2}
+
n(2n+2)
\frac{|db|^2}{(1-|b|^2)^2}.
\]
Thus, the restriction of the Bergman
metric to the distinguished orbit admits
a particularly simple description in
terms of the Poincar\'e metrics of the
two disc variables.

The invariant geometry of domains associated
with $\mu$-synthesis constitutes another
important aspect of their function theory.
The classical theorem of Lempert \cite{Lempert}
establishes the coincidence of the
Carath\'eodory distance and the Lempert
function on bounded convex domains.
Remarkably, analogous equality phenomena
hold for certain nonconvex domains,
including the symmetrized bidisc and
the tetrablock; see \cite{Costara,EKZ}.
In contrast, Nikolov, Pflug and Zwonek
\cite{NPZ} established that the Lempert
function on the symmetrized $m$-disc
fails to satisfy the triangle inequality
whenever $m\geq3$.
In this paper, we first establish that
every point of $G_{1,n}$ lies on a rational
complex geodesic which extends
holomorphically to a neighbourhood of
the closed unit disc and maps the unit
circle into the distinguished boundary.
These geodesics arise naturally from
the reflected-polynomial construction
used in the boundary analysis. Their
highest mixed coordinate is a disc
automorphism, which provides an explicit
holomorphic left inverse.
The balanced convex fibres furnish
additional families of complex geodesics.
We also show that the map
\(
\xi:\mathbb D^2\longrightarrow G_{1,n}
\)
considered in the Bergman kernel analysis
embeds the bidisc as a holomorphic retract.
Despite the existence of these families
of complex geodesics, the global Lempert
property fails in higher dimensions.
Indeed, we establish that the symmetrized
$(n+1)$-disc is a holomorphic retract
of $G_{1,n}$.
The construction combines diagonal
restriction of the defining polynomial
with symmetric multi-affine polarization.
The Grace--Walsh--Szeg\"{o} coincidence
theorem, for which we refer to
\cite{Marden}, ensures that the polarized
polynomial retains the required
nonvanishing property.
The resulting holomorphic retract allows
us to transfer the obstruction established
in \cite{NPZ} to $G_{1,n}$. In particular,
for every $n\geq2$, there exist points
$Z,W\in G_{1,n}$ such that
\[
c_{G_{1,n}}(Z,W)
\leq
k_{G_{1,n}}(Z,W)
<
\ell_{G_{1,n}}(Z,W).
\]
Here $c_{G_{1,n}}$, $k_{G_{1,n}}$ and
$\ell_{G_{1,n}}$ denote the
Carath\'eodory distance, Kobayashi
distance and Lempert function,
respectively.
Consequently, the Lempert function on
$G_{1,n}$ fails to satisfy the triangle
inequality for $n\geq2$. Together with
the known Lempert property of the
tetrablock, this establishes that the
global Lempert equality within the
family $\{G_{1,n}\}_{n\geq1}$ holds
precisely when $n=1$.
This result illustrates the distinction
between the existence of a complex
geodesic through each point of a domain
and the substantially stronger
requirement that every pair of points
can be joined by a Carath\'eodory
complex geodesic.

The final part of the paper returns to
the operator-theoretic consequences of
the Brown--Halmos characterization.
We establish that the symbol correspondence
is a complete isometry and a complete
order embedding. For the product boundary
measure, purity of the distinguished-coordinate
isometry also gives the essential norm
identity
\[
\|\mathcal T_\Phi\|_{\mathrm{ess}}
=
\|\mathcal T_\Phi\|
=
\|\Phi\|_{L^\infty},
\]
for matrix-valued essentially bounded
symbols $\Phi$.
We further obtain an asymptotic product
formula. More precisely, if
$\varphi_1,\ldots,\varphi_l$ are
essentially bounded boundary functions,
then
\[
\operatorname*{s-lim}_{r\to\infty}
S^{*r}
\mathcal T_{\varphi_1}\cdots
\mathcal T_{\varphi_l}
S^r
=
\mathcal T_{\varphi_1\cdots\varphi_l}.
\]
This formula provides a means of
recovering the product of the symbols
from the corresponding product of
Toeplitz operators.
Let
\(
\mathfrak T
=
C^*(\mathcal T_f:f\in C(bG_{1,n}))
\)
be the $C^*$-algebra generated by
Toeplitz operators with continuous
symbols, and let $\mathfrak J$ denote
its semicommutator ideal. In the spirit
of classical Toeplitz algebra theory
\cite{Douglas}, we establish the exact
sequence
\[
0\longrightarrow\mathfrak J
\longrightarrow\mathfrak T
\overset{\sigma}{\longrightarrow}
C(bG_{1,n})
\longrightarrow0,
\]
where
\(
\sigma(\mathcal T_f)=f,
 f\in C(bG_{1,n}).
\)
An important distinction from the
classical one-variable setting is
that the semicommutator ideal contains
an infinite-rank projection, namely
the wandering-subspace projection
of the distinguished-coordinate
isometry. Consequently, this ideal
is not contained in the ideal of
compact operators.
We also characterize the joint
commutant of the coordinate multiplication
tuple in the faithful holomorphic
realization of the Hardy space.
The operators in this commutant are
precisely the bounded holomorphic
multiplication operators, and each
of them admits a realization as an
analytic Toeplitz operator.
Taken together, the results of this
paper demonstrate how the coefficient
structure of $G_{1,n}$ governs its
boundary function theory, reproducing
kernels, invariant geometry and
associated operator algebras.

The paper is organized as follows.
In Section~2, we introduce the coefficient
domains $G_{1,n}$ and $\Gamma_{1,n}$ and
establish their elementary geometric
properties. We obtain coefficient
estimates, polynomial nonvanishing
characterizations, rational-function
descriptions, weighted radial
transformations, polynomial convexity
and uniform polynomial approximation.
Section~3 is devoted to the distinguished
boundary of $G_{1,n}$. We establish the
reflection identities, construct rational
analytic discs attached to the extremal
set, identify the distinguished boundary
and show that every distinguished-boundary
point is a polynomial peak point.
We also investigate the topology of
the distinguished boundary.
In Section~4, we introduce the boundary
Hardy spaces associated with finite
positive full-support measures on the
distinguished boundary. We establish
the existence of commuting normal
extensions of the coordinate
multiplication tuple and prove
minimality of the unitary extension
of the distinguished-coordinate
isometry.
In Section~5, we establish a
Brown--Halmos-type characterization
of Toeplitz operators. The proof
is based on a norm-preserving
lifting argument and the identification
of the commutant of the boundary
multiplication algebra. We also
establish uniqueness of symbols
and the corresponding norm identity.
Section~6 concerns the Fourier
decomposition of the boundary
Hardy space for a natural product
measure. We identify the wandering
subspace of the distinguished-coordinate
isometry, establish its purity and
infinite multiplicity, and prove
the absence of nonzero compact
Toeplitz operators.
In Section~7, we investigate bounded
point evaluations and the holomorphic
realization of the boundary Hardy
space. We establish faithfulness
of this realization and derive a
moment-matrix representation of
the Szeg\"{o} kernel.
Section~8 is devoted to prescribed-denominator
transfer-function realizations.
We construct strictly contractive
colligations and establish the
identification of the coefficient
images of the structured singular
value ball and the ordinary matrix
unit ball.
In Section~9, we study the Bergman
space of $G_{1,n}$. We derive
moment-matrix and matrix-weighted
fibre representations of the
Bergman kernel.
In Section~10, we investigate the
automorphisms induced by variable-wise
M\"obius transformations. We obtain
an explicit formula for the Bergman
kernel along a distinguished
automorphism orbit and determine
the corresponding pullback of
the Bergman metric.
Section~11 concerns complex geodesics
and invariant distances. We construct
several families of complex geodesics,
establish holomorphic retracts of
$G_{1,n}$, and prove the failure
of the global Lempert property
for $n\geq2$.
Finally, in Section~12, we investigate
further structural properties of
Toeplitz operators, including complete
isometry, complete order embeddings,
essential norms, asymptotic products,
the continuous-symbol exact sequence,
essential spectra and the joint
commutant of the coordinate
multiplication tuple.

\section{Basic geometric properties of $G_{1,n}$.}
We begin by investigating some basic geometric properties of
the coefficient domain $G_{1,n}$. The defining nonvanishing
condition for the polynomial $R_{\textbf{x},\textbf{y}}$ on the closed bidisc
provides a natural means of studying the geometry of $G_{1,n}$
through the location of the zeros of suitable one-variable
polynomials. More precisely, by restricting $R_{\textbf{x},\textbf{y}}$ to
appropriate complex lines through the origin, one obtains
polynomials whose coefficients can be expressed in terms of
elementary symmetric functions of points in the unit disc.
This observation enables us to establish explicit bounds on
the coordinates of $G_{1,n}$ and, in particular, to deduce
its boundedness.
Another important feature of $G_{1,n}$ is the weighted
homogeneity inherent in its defining polynomial. Although
the domain is not defined by a homogeneous polynomial in
the usual sense, its coefficient structure gives rise to
a natural family of weighted radial transformations under
which the defining nonvanishing condition is preserved.
These transformations not only establish the connectedness
and contractibility of $G_{1,n}$ but also provide a useful
tool for approximating points of its closure by points of
the domain.
Of particular significance is the estimate on the highest
mixed coefficient $x_{n+1}$. As we shall see in the subsequent
sections, the extremal case $|x_{n+1}|=1$ determines the
distinguished boundary of $G_{1,n}$ and leads to a collection
of reflection identities relating the $x$-coordinates to
the $y$-coordinates. These identities will subsequently
play a central role in the function-theoretic and
operator-theoretic investigations of the coefficient domain.
We collect these preliminary observations in the following
proposition.	
\begin{prop}\label{basic}
The set $G_{1,n}$ is a bounded contractible domain in
$\C^{2n+1}$ containing the origin. Moreover, for every
$(\textbf{x},\textbf{y})\in G_{1,n}$, the following inequalities hold:
\begin{align}\label{g1n}
 |y_j|<\binom{n}{j},\quad
 |x_j|+|y_j|<\binom{n+1}{j},\quad 1\leq j\leq n\quad \text{and}\quad
 |x_{n+1}|<1. 
\end{align}
Moreover, for every $(\textbf{x},\textbf{y})\in\Gamma_{1,n}$, we have
\[
 |y_j|\leq\binom{n}{j},\quad
 |x_j|+|y_j|\leq\binom{n+1}{j},
 \quad 1\leq j\leq n,\quad\text{
and}\quad
 |x_{n+1}|\leq 1.
\]
\end{prop}

\begin{proof}
We first establish that $G_{1,n}$ is open. Fix
$(\textbf{x},\textbf{y})\in G_{1,n}$. Since the polynomial $R_{\textbf{x},\textbf{y}}$ is
nonvanishing on the compact set $\overline{\mathbb D}^{\,2}$,
we have
\[
 m:=\min_{(z,w)\in\overline{\mathbb D}^{\,2}}
 |R_{\textbf{x},\textbf{y}}(z,w)|>0.
\]
For any $(\textbf{x}',\textbf{y}')\in\C^{2n+1}$ and
$(z,w)\in\overline{\mathbb D}^{\,2}$, it follows from the
definition of $R_{\textbf{x},\textbf{y}}$ that
\begin{align*}
 &|R_{\textbf{x}',\textbf{y}'}(z,w)-R_{\textbf{x},\textbf{y}}(z,w)|\\
 &\quad=
 \left|
 \sum_{j=1}^{n}(-1)^j(y'_j-y_j)w^j
 -
 z\sum_{j=0}^{n}(-1)^j(x'_{j+1}-x_{j+1})w^j
 \right|\\
 &\quad\leq
 \sum_{j=1}^{n}|y'_j-y_j|
 +
 \sum_{j=1}^{n+1}|x'_j-x_j|.
\end{align*}
Consequently, if $(\textbf{x}',\textbf{y}')$ is sufficiently close to
$(\textbf{x},\textbf{y})$, then
\[
 \sup_{(z,w)\in\overline{\mathbb D}^{\,2}}
 |R_{\textbf{x}',\textbf{y}'}(z,w)-R_{\textbf{x},\textbf{y}}(z,w)|
 <\frac{m}{2}.
\]
It therefore follows that
\begin{align*}
 |R_{\textbf{x}',\textbf{y}'}(z,w)|
 &\geq |R_{\textbf{x},\textbf{y}}(z,w)|
       -|R_{\textbf{x}',\textbf{y}'}(z,w)-R_{\textbf{x},\textbf{y}}(z,w)|>\frac{m}{2}>0
\end{align*}
for every $(z,w)\in\overline{\mathbb D}^{\,2}$. Hence
$(\textbf{x}',\textbf{y}')\in G_{1,n}$, which proves that $G_{1,n}$ is
open. Furthermore, since
\[
 R_{\textbf{0},\textbf{0}}(z,w)=1,\quad (z,w)\in\C^2,
\]
the origin belongs to $G_{1,n}$.
We next establish the coordinate estimates. To this end,
fix $(\textbf{x},\textbf{y})\in G_{1,n}$ and $\lambda\in\mathbb T$. Restricting
the polynomial $R_{\textbf{x},\textbf{y}}$ to the complex line
\(
 \{(\lambda t,t):t\in\C\},
\)
we obtain
\begin{equation}\label{diag}
 \begin{split}
 R_{\textbf{x},\textbf{y}}(\lambda t,t)
 &=
 1+\sum_{j=1}^{n}(-1)^j
 (y_j+\lambda x_j)t^j+(-1)^{n+1}\lambda x_{n+1}t^{n+1}.
 \end{split}
\end{equation}
By the defining property of $G_{1,n}$, the polynomial
$R_{\textbf{x},\textbf{y}}(\lambda t,t)$ is nonvanishing on $\overline{\mathbb D}$.
Since its degree is at most $n+1$ and its constant term
is equal to one, there exist
$a_1(\lambda),\ldots,a_{n+1}(\lambda)\in\mathbb D$ such that
\begin{equation}\label{eq:factorization-diagonal}
 R_{\textbf{x},\textbf{y}}(\lambda t,t)
 =
 \prod_{k=1}^{n+1}(1-a_k(\lambda)t).
\end{equation}
Here, if the degree of $R_{\textbf{x},\textbf{y}}(\lambda t,t)$ is strictly
less than $n+1$, the remaining parameters are taken to
be zero.
Comparing the coefficients of like powers of $t$ in
\eqref{diag} and \eqref{eq:factorization-diagonal}, we
obtain
\begin{equation}\label{eq:elementary-symmetric-identity}
 y_j+\lambda x_j
 =
 s_j(a_1(\lambda),\ldots,a_{n+1}(\lambda)),
 \quad 1\leq j\leq n,
\end{equation}
and
\begin{equation}\label{eq:product-identity}
 \lambda x_{n+1}
 =
 \prod_{k=1}^{n+1}a_k(\lambda),
\end{equation}
where $s_j$ denotes the $j$-th elementary symmetric
polynomial in $n+1$ variables.
Since $|a_k(\lambda)|<1$ for every $1\leq k\leq n+1$,
it follows from \eqref{eq:elementary-symmetric-identity}
that
\begin{align*}
 |y_j+\lambda x_j|
 &=
 \left|
 \sum_{1\leq k_1<\cdots<k_j\leq n+1}
 a_{k_1}(\lambda)\cdots a_{k_j}(\lambda)
 \right|\\
 &\leq
 \sum_{1\leq k_1<\cdots<k_j\leq n+1}
 |a_{k_1}(\lambda)\cdots a_{k_j}(\lambda)|\\
 &<\binom{n+1}{j},
 \qquad 1\leq j\leq n.
\end{align*}
Similarly, by \eqref{eq:product-identity}, we have
\[
 |x_{n+1}|
 =
 \prod_{k=1}^{n+1}|a_k(\lambda)|<1.
\]
Observe that the preceding estimates hold for every
$\lambda\in\mathbb T$. Since the function
\[
 \mathbb T\ni\lambda\longmapsto |y_j+\lambda x_j|
\]
is continuous, compactness of $\mathbb T$ implies that
\[
 \max_{\lambda\in\mathbb T}|y_j+\lambda x_j|
 <\binom{n+1}{j},
 \quad 1\leq j\leq n.
\]
Using the elementary identity
$\max_{\lambda\in\mathbb T}|u+\lambda v|
 =
 |u|+|v|,\quad u,v\in\C,
$ we conclude that
\[
 |x_j|+|y_j|<\binom{n+1}{j},
 \quad 1\leq j\leq n.
\]
To obtain the remaining coordinate estimates, observe
that
\[
 Q_{\textbf{y}}(w)=R_{\textbf{x},\textbf{y}}(0,w)\neq 0,
 \quad w\in\overline{\mathbb D}.
\]
Consequently, there exist $b_1,\ldots,b_n\in\mathbb D$ such
that
\[
  Q_{\textbf{y}}(w)=\prod_{k=1}^{n}(1-b_kw).
\]
Comparing the coefficients in the preceding identity
with those in
\[
 Q_{\textbf{y}}(w)=1+\sum_{j=1}^{n}(-1)^jy_jw^j,
\]
we obtain \(
 y_j=s_j(b_1,\ldots,b_n),
 1\leq j\leq n.
\)
In particular, $\textbf{y}\in\G_n$. Moreover, since
$|b_k|<1$ for every $1\leq k\leq n$, we have
\begin{align*}
 |y_j|
 &=
 \left|
 \sum_{1\leq k_1<\cdots<k_j\leq n}
 b_{k_1}\cdots b_{k_j}
 \right|\\
 &\leq
 \sum_{1\leq k_1<\cdots<k_j\leq n}
 |b_{k_1}\cdots b_{k_j}|\\
 &<\binom{n}{j},
 \qquad 1\leq j\leq n.
\end{align*}
This proves \eqref{g1n}.
It is now immediate from
\eqref{g1n}
that $G_{1,n}$ is bounded. Since
$\Gamma_{1,n}=\overline{G_{1,n}}$, the corresponding
non-strict inequalities on $\Gamma_{1,n}$ follow by
continuity of the coordinate functions.
It remains to establish the contractibility of
$G_{1,n}$. For $0\leq r\leq 1$, define the weighted
radial transformation
\[
 \delta_r:\C^{2n+1}\longrightarrow\C^{2n+1}
\]
by
\[
 \delta_r(\textbf{x},\textbf{y})
 =
 \bigl(
 rx_1,r^2x_2,\ldots,r^{n+1}x_{n+1},
 ry_1,r^2y_2,\ldots,r^ny_n
 \bigr).
\]
Writing
\[
 \textbf{x}^{(r)}=(r^jx_j)_{j=1}^{n+1}
 \quad\text{and}\quad
 \textbf{y}^{(r)}=(r^jy_j)_{j=1}^{n},
\]
we observe that
\begin{align*}
 Q_{\textbf{y}^{(r)}}(w)
 &=
 \sum_{j=0}^{n}(-1)^jr^jy_jw^j
 = Q_{\textbf{y}}(rw),\\
 P_{\textbf{x}^{(r)}}(w)
 &=
 \sum_{j=0}^{n}(-1)^jr^{j+1}x_{j+1}w^j
 =rP_{\textbf{x}}(rw).
\end{align*}
Consequently,
\begin{equation}\label{radial}
 \begin{split}
 R_{\delta_r(\textbf{x},\textbf{y})}(z,w)
 &=
 Q_{\textbf{y}^{(r)}}(w)-zP_{\textbf{x}^{(r)}}(w)\\
 &=
 Q_{\textbf{y}}(rw)-rzP_{\textbf{x}}(rw)\\
 &=
 R_{\textbf{x},\textbf{y}}(rz,rw).
 \end{split}
\end{equation}
Now, if $(\textbf{x},\textbf{y})\in G_{1,n}$ and
$(z,w)\in\overline{\mathbb D}^{\,2}$, then
\(
 (rz,rw)\in\overline{\mathbb D}^{\,2},
 0\leq r\leq 1.
\)
It therefore follows from \eqref{radial} that
\[
 R_{\delta_r(\textbf{x},\textbf{y})}(z,w)
 =
 R_{\textbf{x},\textbf{y}}(rz,rw)\neq 0.
\]
Hence
\(
 \delta_r(G_{1,n})\subseteq G_{1,n},
 \quad 0\leq r\leq 1.
\)
In particular, every point $(\textbf{x},\textbf{y})\in G_{1,n}$ can be
joined to the origin by the continuous path
\[
 [0,1]\ni r\longmapsto\delta_r(\textbf{x},\textbf{y}).
\]
Thus $G_{1,n}$ is path-connected. Together with the
openness and boundedness established above, this shows
that $G_{1,n}$ is a bounded domain containing the origin.
Finally, consider the continuous map
\[
 H:G_{1,n}\times[0,1]\longrightarrow G_{1,n}
\]
defined by
$ H((\textbf{x},\textbf{y}),t)=\delta_{1-t}(\textbf{x},\textbf{y}).$
By construction,
\[
 H((\textbf{x},\textbf{y}),0)=(\textbf{x},\textbf{y}),\qquad
 H((\textbf{x},\textbf{y}),1)=0
\]
for every $(\textbf{x},\textbf{y})\in G_{1,n}$, and
\[
 H(0,t)=0,\qquad t\in[0,1].
\]
Thus $H$ is a strong deformation retraction of
$G_{1,n}$ onto the origin. In particular, $G_{1,n}$
is contractible. This completes the proof.
\end{proof}
The preceding proposition establishes the basic geometric
framework for the study of the coefficient domain $G_{1,n}$.
In particular, the explicit coordinate estimates show that
$\Gamma_{1,n}$ is compact, while the weighted radial identity
\eqref{radial} provides a natural mechanism for relating the
geometry of the domain to that of its closure. The estimate $|x_{n+1}|\leq 1$ on $\Gamma_{1,n}$ is
particularly relevant to our subsequent analysis of the
boundary structure of $G_{1,n}$. Indeed, we shall show that
the distinguished boundary of $G_{1,n}$ consists precisely
of those points of $\Gamma_{1,n}$ at which equality is attained.
We next obtain an intrinsic characterization of
$\Gamma_{1,n}$ in terms of the nonvanishing of the associated
polynomial on the open bidisc. This characterization, together
with the affine dependence of $R_{\textbf{x},\textbf{y}}$ on its first variable,
also yields a description of membership in $G_{1,n}$ and
$\Gamma_{1,n}$ in terms of a rational function of one complex
variable.
The preceding proposition establishes the basic geometric
properties of the coefficient domain $G_{1,n}$. We now turn
our attention to the relationship between the geometry of
$G_{1,n}$ and the zero distribution of its associated
polynomials. Recall that membership in $G_{1,n}$ is
characterized by the nonvanishing of $R_{\textbf{x},\textbf{y}}$ on the closed
bidisc. It is therefore natural to ask whether replacing
the closed bidisc by the open bidisc yields a characterization
of the closure $\Gamma_{1,n}$.
The difficulty in establishing such a characterization lies
in the fact that nonvanishing on a fixed open set is not, in
general, preserved under locally uniform convergence without
additional assumptions. In the present setting, however, the
normalization $R_{\textbf{x},\textbf{y}}(0,0)=1$, together with the weighted
radial identity \eqref{radial}, enables us to overcome this
difficulty.
Furthermore, the affine dependence of $R_{\textbf{x},\textbf{y}}$ on its first
variable allows us to reduce the two-variable nonvanishing
condition to a contractivity condition for the rational
function
\[
 \Psi_{\textbf{x},\textbf{y}}(w):=\frac{P_{\textbf{x}}(w)}{Q_{\textbf {y}}(w)}.
\]
This reduction is particularly useful because it brings
classical one-variable function theory into the study of
the geometry of $G_{1,n}$. In particular, it provides a
natural connection between $\Gamma_{1,n}$ and the Schur
class of the unit disc.
The following proposition makes these observations precise.

\begin{prop}\label{closure}
The following assertions hold:
\begin{enumerate}
\item
The closure of $G_{1,n}$ admits the characterization
\[
 \Gamma_{1,n}
 =
 \left\{
 (\textbf{x},\textbf{y})\in\C^{2n+1}:
 R_{\textbf{x},\textbf{y}}(z,w)\neq 0
 \text{ for every }(z,w)\in\mathbb D^2
 \right\}.
\]

\item
A point $(\textbf{x},\textbf{y})\in\C^{2n+1}$ belongs to $G_{1,n}$ if
and only if $\textbf{y}\in\G_n$ and
\[
 \max_{w\in\T}
 \left|\frac{P_{\textbf{x}}(w)}{Q_{\textbf {y}}(w)}\right|<1.
\]

\item
A point $(\textbf{x},\textbf{y})\in\C^{2n+1}$ belongs to $\Gamma_{1,n}$
if and only if $\textbf{y}\in\Gamma_n$ and
\[
 \left|\frac{P_{\textbf{x}}(w)}{Q_{\textbf {y}}(w)}\right|\leq 1,
 \quad w\in\mathbb D.
\]
\end{enumerate}
\end{prop}

\begin{proof}
$(1)$.
Let $\textbf{a}=(\textbf{x},\textbf{y})\in\Gamma_{1,n}$. By the definition of
$\Gamma_{1,n}$, there exists a sequence
\[
 \textbf{a}_k=(\textbf{x}^{(k)},\textbf{y}^{(k)})\in G_{1,n},
 \quad k\geq 1,
\]
such that $\textbf{a}_k\to \textbf{a}$ as $k\to\infty$.
Since the coefficients of $R_{\textbf{x},\textbf{y}}$ depend continuously
on $(\textbf{x},\textbf{y})$, the sequence of polynomials $\{R_{\textbf{a}_k}\}$
converges locally uniformly on $\C^2$ to $R_{\textbf{a}}$.
Fix an arbitrary point $(z,w)\in\mathbb D^2$. Choose $s>1$
sufficiently close to one so that
\(
 s\max\{|z|,|w|\}<1.
\)
For each $k\geq 1$, define the one-variable polynomial
\[
 h_k(t):=R_{\textbf{a}_k}(tz,tw),\quad t\in\mathbb C.
\]
Whenever $|t|<s$, we have
\(
 |tz|<1~\text{and}~
 |tw|<1.
\)
Since $\textbf{a}_k\in G_{1,n}$, it follows that
\[
 h_k(t)\neq 0,\quad |t|<s.
\]
Moreover, the sequence $\{h_k\}$ converges locally
uniformly on $\{t\in\C:|t|<s\}$ to the polynomial
\[
 h(t):=R_{\textbf{a}}(tz,tw).
\]
By Hurwitz's theorem, either $h$ is identically zero
or $h$ is nonvanishing throughout this disc. The first
possibility is excluded by the normalization
\(
 h(0)=R_{\textbf{a}}(0,0)=1.
\)
Consequently,
\[
 h(t)\neq 0,\quad |t|<s.
\]
Since $s>1$, taking $t=1$ yields
\[
 R_{\textbf{a}}(z,w)=h(1)\neq 0.
\]
As $(z,w)\in\mathbb D^2$ was arbitrary, we obtain
\[
 \Gamma_{1,n}
 \subseteq
 \left\{
 \textbf{a}\in\C^{2n+1}:R_{\textbf{a}}\neq 0\text{ on }\mathbb D^2
 \right\}.
\]

Conversely, suppose that $\textbf{a}=(\textbf{x},\textbf{y})\in\C^{2n+1}$ satisfies
\[
 R_{\textbf{a}}(z,w)\neq 0,\quad (z,w)\in\mathbb D^2.
\]
For $0<r<1$, consider the weighted radial transformation
$\delta_r$ introduced in Proposition~\ref{basic}.
By \eqref{radial},
\[
 R_{\delta_r(\textbf{a})}(z,w)=R_{\textbf{a}}(rz,rw).
\]
If $(z,w)\in\overline{\mathbb D}^{\,2}$, then
$(rz,rw)\in\mathbb D^2$, and hence
\(
 R_{\delta_r(\textbf{a})}(z,w)\neq 0.
\)
It follows that
\(
 \delta_r(\textbf{a})\in G_{1,n}, 0<r<1.
\)
Since
\(
 \lim_{r\uparrow 1}\delta_r(\textbf{a})=\textbf{a},
\)
we conclude that $\textbf{a}\in\Gamma_{1,n}$. This establishes
the first assertion.

\medskip
\noindent
$(2)$.
Suppose first that $(\textbf{x},\textbf{y})\in G_{1,n}$. Setting $z=0$
in the defining nonvanishing condition, we obtain
\[
 Q_{\textbf {y}}(w)=R_{\textbf{x},\textbf{y}}(0,w)\neq 0,
 \quad w\in\overline{\mathbb D}.
\]
By the elementary symmetric characterization of the
symmetrized polydisc, this is equivalent to
$\textbf{y}\in\G_n$.
Fix $w\in\overline{\mathbb D}$. Consider the affine polynomial
\[
 z\longmapsto Q_{\textbf{y}}(w)-zP_{\textbf{x}}(w).
\]
If $P_{\textbf{x}}(w)=0$, this polynomial is a nonzero constant.
If $P_\textbf{x}(w)\neq 0$, its unique zero is
\(
 z=\frac{P_{\textbf{x}}(w)}{Q_{\textbf {y}}(w)}.
\)
Therefore, since $Q_{\textbf{y}}(w)\neq 0$, the polynomial
$Q_{\textbf{y}}(w)-zP_{\textbf{x}}(w)$ is nonvanishing on $\overline{\mathbb D}$
if and only if
\[
 |P_{\textbf{x}}(w)|<|Q_{\textbf{y}}(w)|.
\]
Consequently,
\(
\left|\frac{P_{\textbf{x}}(w)}{Q_{\textbf {y}}(w)}\right|<1, w\in\overline{\mathbb D}.
\)
The rational function $\frac{P_{\textbf{x}}(w)}{Q_{\textbf {y}}(w)}$ is continuous on
$\overline{\mathbb D}$ and holomorphic on a neighbourhood of
$\overline{\mathbb D}$. Thus, by compactness of $\mathbb T$,
\[
 \max_{w\in\mathbb T}
 \left|\frac{P_{\textbf{x}}(w)}{Q_{\textbf {y}}(w)}\right|<1.
\]

Conversely, suppose that $\textbf{y}\in\G_n$ and
\[
 M:=
  \max_{w\in\mathbb T}
 \left|\frac{P_{\textbf{x}}(w)}{Q_{\textbf {y}}(w)}\right|<1.
\]
Since $\textbf{y}\in\G_n$, the polynomial $Q_{\textbf{y}}$ is nonvanishing
on $\overline{\mathbb D}$. The maximum modulus principle
therefore gives
\[
 \left|\frac{P_{\textbf{x}}(w)}{Q_{\textbf {y}}(w)}\right| \leq M<1,\quad w\in\overline{\mathbb D}.
\]
For every $(z,w)\in\overline{\mathbb D}^{\,2}$, we consequently
have
\begin{align*}
 |R_{\textbf{x},\textbf{y}}(z,w)|
 &=
 |Q_{\textbf{y}}(w)|
 \left|1-z\frac{P_{\textbf{x}}(w)}{Q_{\textbf {y}}(w)}\right|\\
 &\geq
 |Q_{\textbf{y}}(w)|
 \left(1-|z|
 \left|\frac{P_{\textbf{x}}(w)}{Q_{\textbf {y}}(w)}\right|\right)\\
 &\geq
 |Q_{\textbf{y}}(w)|(1-M)>0.
\end{align*}
Hence $(\textbf{x},\textbf{y})\in G_{1,n}$.

\medskip
\noindent
$(3)$.
Suppose that $(\textbf{x},\textbf{y})\in\Gamma_{1,n}$. By the first
assertion,
\[
 R_{\textbf{x},\textbf{y}}(z,w)\neq 0,\quad (z,w)\in\mathbb D^2.
\]
In particular,
\(
 Q_{\textbf{y}}(w)=R_{\textbf{x},\textbf{y}}(0,w)\neq 0,w\in\mathbb D,
\)
which implies that $\textbf{y}\in\Gamma_n$.
For each fixed $w\in\mathbb D$, the polynomial
$Q_{\textbf{y}}(w)-zP_{\textbf{x}}(w)$ has no zero in $\mathbb D$. If $P_{\textbf{x}}(w)\neq 0$,
this implies that
\[
 \left|\frac{Q_{\textbf{y}}(w)}{P_{\textbf{x}}(w)}\right|\geq 1.
\]
Thus
\(
 |P_{\textbf{x}}(w)|\leq |Q_{\textbf{y}}(w)|.
\)
The same inequality is immediate when $P_{\textbf{x}}(w)=0$.
Consequently,
\[
 \left|\frac{P_{\textbf{x}}(w)}{Q_{\textbf {y}}(w)}\right|\leq 1,
 \quad w\in\mathbb D.
\]

Conversely, suppose that $\textbf{y}\in\Gamma_n$ and
\(
 \left|\frac{P_{\textbf{x}}(w)}{Q_{\textbf {y}}(w)}\right|\leq 1,
 w\in\mathbb D.
\)
Since $Q_{\textbf{y}}$ is nonvanishing in $\mathbb D$, for every
$(z,w)\in\mathbb D^2$ we have
\[
 \left|z\frac{P_{\textbf{x}}(w)}{Q_{\textbf {y}}(w)}\right|
 \leq |z|<1.
\]
Therefore,
\[
 R_{\textbf{x},\textbf{y}}(z,w)
 =
 Q_{\textbf{y}}(w)
 \left(1-z\frac{P_{\textbf{x}}(w)}{Q_{\textbf {y}}(w)}\right)
 \neq 0.
\]
An application of the first assertion now gives
$(\textbf{x},\textbf{y})\in\Gamma_{1,n}$, completing the proof.
\end{proof}
Proposition~\ref{closure} provides two complementary
descriptions of the coefficient domain and its closure.
The first is formulated in terms of the zero distribution
of a two-variable polynomial, whereas the second is
expressed in terms of the contractivity of a rational
function of one complex variable.
In particular, for each $(\textbf{x},\textbf{y})\in\Gamma_{1,n}$, the
function $\Psi_{\textbf{x},\textbf{y}}$ belongs to the Schur class
\[
 \mathcal{S}(\mathbb D)
 :=
 \left\{
 \varphi\in\mathcal{O}(\mathbb D):
 \sup_{w\in\mathbb D}|\varphi(w)|\leq 1
 \right\}.
\]
This observation will be used repeatedly in our subsequent
investigation of the boundary structure of $G_{1,n}$.
For a point $(\textbf{x},\textbf{y})\in G_{1,n}$, the rational function
$\Psi_{\textbf{x},\textbf{y}}$ is holomorphic on a neighbourhood of the
closed unit disc, since its denominator is nonvanishing
there. For a general point of $\Gamma_{1,n}$, however,
the polynomial $Q_{\textbf{y}}$ may have zeros on $\mathbb T$.
At first sight, the presence of such zeros appears to
obstruct the extension of $\Psi_{\textbf{x},\textbf{y}}$ to the closed
unit disc. Nevertheless, the contractivity condition
established in Proposition~\ref{closure} imposes a
strong restriction on the relative orders of vanishing
of $P_{\textbf{x}}$ and $Q_{\textbf{y}}$ at their boundary zeros.
More precisely, every boundary zero of the denominator
must be cancelled by a zero of the numerator of at least
the same multiplicity. This fact ensures that the
rational functions associated with points of
$\Gamma_{1,n}$ possess substantially stronger regularity
than is apparent from their defining expressions.

\begin{lem}\label{boundary-cancellation}
Let $(\textbf{x},\textbf{y})\in\Gamma_{1,n}$. If $P_{\textbf{x}}\not\equiv 0$, then
every zero of $Q_{\textbf{y}}$ on $\mathbb T$ is a zero of $P_{\textbf{x}}$ of at
least the same multiplicity.
In particular, after cancellation of the common factors,
the rational function
\[
\Psi_{\textbf{x},\textbf{y}}=\frac{P_{\textbf{x}}}{Q_{\textbf{y}}}
\]
extends holomorphically to an open neighbourhood of
$\overline{\mathbb D}$ and satisfies
\[
 \max_{w\in\overline{\mathbb D}}|\Psi_{\textbf{x},\textbf{y}}(w)|
 =
 \max_{w\in\mathbb T}|\Psi_{\textbf{x},\textbf{y}}(w)|
 \leq 1.
\]
\end{lem}

\begin{proof}
The assertion is immediate if $P_{\textbf{x}}\equiv 0$. We may
therefore assume that $P_{\textbf{x}}$ is not identically zero.
Let $\zeta\in\mathbb T$ be a zero of $Q_{\textbf{y}}$ of multiplicity
$m\geq 1$. Write
\[
 Q_{\textbf{y}}(w)=(w-\zeta)^mQ_0(w),
\]
where $Q_{\textbf{0}}$ is a polynomial satisfying $Q_{\textbf{0}}(\zeta)\neq 0$.
Similarly, there exists an integer $k\geq 0$ and a
polynomial $P_{\textbf{0}}$ such that
\[
 P_{\textbf{x}}(w)=(w-\zeta)^kP_{\textbf{0}}(w),
 \quad P_{\textbf{0}}(\zeta)\neq 0.
\]
Here $k=0$ is permitted if $P_{\textbf{x}}(\zeta)\neq 0$.
For $w\in\mathbb D$ sufficiently close to $\zeta$, we have
\[
 \frac{P_{\textbf{x}}(w)}{Q_{\textbf{y}}(w)}
 =
 (w-\zeta)^{k-m}\frac{P_{\textbf{0}}(w)}{Q_{\textbf{0}}(w)}.
\]
Suppose, contrary to the assertion, that $k<m$.
For $0<r<1$, put $w=r\zeta$. Then
\[
 |r\zeta-\zeta|=1-r,
\]
and consequently
\[
 \left|\frac{P_{\textbf{x}}(r\zeta)}{Q_{\textbf{y}}(r\zeta)}\right|
 =
 (1-r)^{k-m}
 \left|\frac{P_0(r\zeta)}{Q_0(r\zeta)}\right|.
\]
Since
\[
 \lim_{r\uparrow 1}
 \left|\frac{P_0(r\zeta)}{Q_0(r\zeta)}\right|
 =
 \left|\frac{P_0(\zeta)}{Q_0(\zeta)}\right|>0
\]
and $k-m<0$, it follows that
\[
 \lim_{r\uparrow 1}
 \left|\frac{P_{\textbf{x}}(r\zeta)}{Q_{\textbf{y}}(r\zeta)}\right|
 =+\infty.
\]
This contradicts Proposition~\ref{closure}, according
to which
\[
 \left|\frac{P_{\textbf{x}}(w)}{Q_{\textbf{y}}(w)}\right|\leq 1,
 \quad w\in\mathbb D.
\]
Hence $k\geq m$.
Let $\zeta_1,\ldots,\zeta_\ell$ denote the distinct
zeros of $Q_{\textbf{y}}$ on $\mathbb T$, with respective multiplicities
$m_1,\ldots,m_\ell$. Set
\[
 B(w):=\prod_{j=1}^{\ell}(w-\zeta_j)^{m_j}.
\]
By the preceding argument, $B$ divides both $P_{\textbf{x}}$ and
$Q_{\textbf{y}}$. Thus there exist polynomials $\widetilde P$ and
$\widetilde Q$ such that
\[
 P_{\textbf{x}}=B\widetilde P,\qquad Q_{\textbf{y}}=B\widetilde Q.
\]
Moreover, since $Q_{\textbf{y}}$ has no zeros in $\mathbb D$, the polynomial
$\widetilde Q$ is nonvanishing on $\overline{\mathbb D}$.
By compactness of $\overline{\mathbb D}$, there exists an open
neighbourhood $U$ of $\overline{\mathbb D}$ on which
$\widetilde Q$ is nonvanishing. Therefore,
\(
 \frac{\widetilde P}{\widetilde Q}\in\mathcal{O}(U)
\)
and this function agrees with $P_{\textbf{x}}/Q_{\textbf{y}}$ on $\mathbb D$.
The contractivity of $P_{\textbf{x}}/Q_{\textbf{y}}$ on $\mathbb D$, together with
continuity on $\overline{\mathbb D}$, gives
\[
 \left|\frac{\widetilde P(w)}{\widetilde Q(w)}\right|
 \leq 1,\quad w\in\overline{\mathbb D}.
\]
The asserted norm equality now follows from the maximum
modulus principle.
\end{proof}
The preceding lemma shows that the possible singularities
of $\Psi_{\textbf{x},\textbf{y}}$ on the unit circle are removable. In
particular, every point of $\Gamma_{1,n}$ determines a
rational Schur function that is holomorphic on a
neighbourhood of the closed unit disc.
This regularity will be especially useful in identifying
the rational inner functions associated with the
distinguished boundary of $G_{1,n}$.
We next examine the symmetries arising from the independent
rotations and contractions of the two variables of
$ R_{\textbf{x},\textbf{y}}$. The special form
\[
 R_{\textbf{x},\textbf{y}}(z,w)=Q_{\textbf{y}}(w)-zP_{\textbf{x}}(w)
\]
suggests that the transformations of the variables $z$
and $w$ induce natural transformations on the coefficient
space $\C^{2n+1}$.
The weighted radial transformations introduced in
Proposition~\ref{basic} correspond to simultaneous
contractions of both variables. Allowing the two variables
to vary independently gives a larger family of linear
transformations preserving the coefficient domain.
Besides describing the rotational symmetries of
$G_{1,n}$, these transformations enable us to identify
the interior of $\Gamma_{1,n}$ and establish the
contractibility of the closed coefficient set. They will
also provide the approximation mechanism required in
the proof of polynomial density in the domain algebra.

\begin{prop}\label{actions}
For $\alpha,\beta\in\C$, define the linear transformation
$L_{\alpha,\beta}:\C^{2n+1}\to\C^{2n+1}$ by
\[
 L_{\alpha,\beta}(\textbf{x},\textbf{y})
 =
 \left(
 (\alpha\beta^{j-1}x_j)_{j=1}^{n+1},
 (\beta^jy_j)_{j=1}^{n}
 \right).
\]
Then the following assertions hold:
\begin{enumerate}
\item
For every $\alpha,\beta\in\overline{\mathbb D}$,
\(
 L_{\alpha,\beta}(G_{1,n})\subseteq G_{1,n}
 ~\text{and}~
 L_{\alpha,\beta}(\Gamma_{1,n})\subseteq\Gamma_{1,n}.
\)

\item
If $\alpha,\beta\in\mathbb D$, then
\(
 L_{\alpha,\beta}(\Gamma_{1,n})\subseteq G_{1,n}.
\)

\item
If $\alpha,\beta\in\mathbb T$, then $L_{\alpha,\beta}$ is
a biholomorphic automorphism of $G_{1,n}$ and a
homeomorphism of $\Gamma_{1,n}$ onto itself.

\item
The interior of $\Gamma_{1,n}$ is precisely $G_{1,n}$,
that is,
\(
 \operatorname{int}\Gamma_{1,n}=G_{1,n}.
\)

\item
The compact set $\Gamma_{1,n}$ is contractible.
\end{enumerate}
\end{prop}

\begin{proof}
Let $(\textbf{x}',\textbf{y}')=L_{\alpha,\beta}(\textbf{x},\textbf{y})$. By definition,
\[
\textbf{ x}'_j=\alpha\beta^{j-1}\textbf{x}_j,
 \quad 1\leq j\leq n+1,\quad \text{
and}\quad
 \textbf{y}'_j=\beta^j\textbf{y}_j,
 \quad 1\leq j\leq n.
\]
Consequently,
\begin{align*}
 Q_{\textbf{y}'}(w)
 &=
 1+\sum_{j=1}^{n}(-1)^j\beta^jy_jw^j\\
 &=Q_{\textbf{y}}(\beta w),
\end{align*}
and
\begin{align*}
 P_{\textbf{x}'}(w)
 &=
 \sum_{j=0}^{n}(-1)^j
 \alpha\beta^jx_{j+1}w^j\\
 &=\alpha P_{\textbf{x}}(\beta w).
\end{align*}
It follows that
\begin{equation}\label{eq:two-variable-action}
 R_{L_{\alpha,\beta}(\textbf{x},\textbf{y})}(z,w)
 =
 R_{\textbf{x},\textbf{y}}(\alpha z,\beta w).
\end{equation}

$(1)$.
Suppose that $(\textbf{x},\textbf{y})\in G_{1,n}$ and
$\alpha,\beta\in\overline{\mathbb D}$. For every
$(z,w)\in\overline{\mathbb D}^{\,2}$, we have
\(
 (\alpha z,\beta w)\in\overline{\mathbb D}^{\,2}.
\)
Hence, by \eqref{eq:two-variable-action},
\[
 R_{L_{\alpha,\beta}(\textbf{x},\textbf{y})}(z,w)
 =
 R_{\textbf{x},\textbf{y}}(\alpha z,\beta w)\neq 0.
\]
Thus $L_{\alpha,\beta}(\textbf{x},\textbf{y})\in G_{1,n}$.
Similarly, if $(\textbf{x},\textbf{y})\in\Gamma_{1,n}$ and $(z,w)\in\mathbb D^2$,
then $(\alpha z,\beta w)\in\mathbb D^2$. An application of
Proposition~\ref{closure} gives
\(
 L_{\alpha,\beta}(\textbf{x},\textbf{y})\in\Gamma_{1,n}.
\)

\medskip
\noindent
$(2)$.
Suppose that $\alpha,\beta\in\D$ and
$(\textbf{x},\textbf{y})\in\Gamma_{1,n}$. For every
$(z,w)\in\overline{\mathbb D}^{\,2}$, we have
\[
 |\alpha z|\leq|\alpha|<1,\qquad
 |\beta w|\leq|\beta|<1.
\]
Thus $(\alpha z,\beta w)\in\mathbb D^2$, and
Proposition~\ref{closure}, together with
\eqref{eq:two-variable-action}, yields
\[
 R_{L_{\alpha,\beta}(\textbf{x},\textbf{y})}(z,w)\neq 0.
\]
Therefore $L_{\alpha,\beta}(\textbf{x},\textbf{y})\in G_{1,n}$.

\medskip
\noindent
$(3)$.
Suppose that $\alpha,\beta\in\mathbb T$. A direct computation
shows that
\[
 L_{\overline{\alpha},\overline{\beta}}
 \circ L_{\alpha,\beta}
 =
 L_{\alpha,\beta}
 \circ L_{\overline{\alpha},\overline{\beta}}
 =
 I.
\]
By the first assertion, both transformations preserve
$G_{1,n}$ and $\Gamma_{1,n}$. Since these transformations
are complex linear, the desired automorphism and
homeomorphism assertions follow.

\medskip
\noindent
$(4)$.
Since $G_{1,n}$ is open and contained in $\Gamma_{1,n}$,
we immediately obtain
\[
 G_{1,n}\subseteq\operatorname{int}\Gamma_{1,n}.
\]

Conversely, let $a\in\operatorname{int}\Gamma_{1,n}$.
Since the map
\[
 (0,\infty)\ni s\longmapsto\delta_s(a)
\]
is continuous and $\delta_1(a)=a$, there exists $s>1$
sufficiently close to one such that
$\delta_s(a)\in\Gamma_{1,n}.$
Observe that
$ \delta_r=L_{r,r}$
for every $r>0$, and that
$\delta_r\circ\delta_s=\delta_{rs}.$
Since $1/s\in(0,1)$, the second assertion gives
\[
 \delta_{1/s}(\delta_s(a))\in G_{1,n}.
\]
However,
\[
 \delta_{1/s}(\delta_s(a))=\delta_1(a)=a.
\]
Thus $a\in G_{1,n}$, proving the reverse inclusion.

\medskip
\noindent
$(5)$.
Consider the continuous map
$H:\Gamma_{1,n}\times[0,1]\longrightarrow\Gamma_{1,n}$
defined by
\[
 H(a,t)=\delta_{1-t}(a).
\]
The first assertion ensures that this map is well-defined.
Moreover,
\[
 H(a,0)=a,\qquad H(a,1)=0,
 \qquad a\in\Gamma_{1,n},
\]
and
\[
 H(0,t)=0,\qquad t\in[0,1].
\]
Hence $H$ is a strong deformation retraction of
$\Gamma_{1,n}$ onto the origin. In particular,
$\Gamma_{1,n}$ is contractible.
\end{proof}

The preceding proposition reveals a two-parameter family
of rotational symmetries of $G_{1,n}$. In particular,
the transformations
\[
 \{L_{\alpha,\beta}:(\alpha,\beta)\in\mathbb T^2\}
\]
define a continuous action of the two-dimensional torus
on both $G_{1,n}$ and $\Gamma_{1,n}$. Furthermore, the identity
\[
 \operatorname{int}\Gamma_{1,n}=G_{1,n}
\]
shows that the passage from the domain to its closure
does not introduce additional interior points. The
weighted radial contractions also provide a canonical
way of moving points of $\Gamma_{1,n}$ into $G_{1,n}$.
This property is fundamental to the polynomial
approximation argument developed below.
Polynomial convexity plays a fundamental role in the
function theory of domains in several complex variables.
In the present setting, it is particularly relevant to
the study of the domain algebra
\[
 A(G_{1,n})
 :=
 C(\Gamma_{1,n})\cap\mathcal{O}(G_{1,n}),
\]
equipped with the supremum norm on $\Gamma_{1,n}$.

Indeed, polynomial convexity, together with the weighted
radial structure of $G_{1,n}$, enables us to approximate
every function in $A(G_{1,n})$ uniformly by polynomials
in the coordinate variables. This approximation property
is also important from an operator-theoretic perspective,
since it allows the study of the associated function
algebra to be reduced to polynomial expressions.

Our proof of polynomial convexity is based on the
characterization of $\Gamma_{1,n}$ obtained in
Proposition~\ref{closure}. More precisely, we show that
the nonvanishing condition defining $\Gamma_{1,n}$ is
preserved upon passage to its polynomial hull. The main
ingredient is the observation that the Taylor coefficients
of the reciprocal of a suitably restricted polynomial
$R_{\textbf{x},\textbf{y}}$ are themselves polynomials in the coordinates
of $(\textbf{x},\textbf{y})$.

\begin{prop}\label{convex}
The compact set $\Gamma_{1,n}$ is polynomially convex.
Moreover,
\[
 A(G_{1,n})=P(\Gamma_{1,n}),
\]
where $P(\Gamma_{1,n})$ denotes the uniform closure in
$C(\Gamma_{1,n})$ of the restrictions of polynomials
in the coordinate variables.
\end{prop}

\begin{proof}
Put $K=\Gamma_{1,n}$ and let
\[
 \widehat K
 :=
 \left\{
 \textbf{a}\in\C^{2n+1}:
 |p(\textbf{a})|\leq\max_{\xi\in K}|p(\boldsymbol{\xi})|
 \text{ for every }p\in\C[\textbf{x},\textbf{y}]
 \right\}
\]
denote the polynomial hull of $K$.

We first establish that $\widehat K=K$. Since the
inclusion $K\subseteq\widehat K$ is immediate, it
suffices to prove the reverse inclusion. Fix $\textbf{a}\in\widehat K$ and an arbitrary point
$(z,w)\in\mathbb D^2$. Choose $s>1$ such that
\[
 s\max\{|z|,|w|\}<1.
\]
For each $\boldsymbol{\xi}\in\C^{2n+1}$, define
$q_{\boldsymbol{\xi}}(t):=R_{\boldsymbol{\xi}}(tz,tw).$
The polynomial $q_{\boldsymbol{\xi}}$ has degree at most $n+1$ and
constant term one. Thus it can be written as
\[
 q_{\boldsymbol{\xi}}(t)=1+\sum_{j=1}^{n+1}d_j(\boldsymbol{\xi})t^j,
\]
where each $d_j$ is a polynomial in the coordinate
variables of $\boldsymbol{\xi}$. For every $\boldsymbol{\xi}\in K$, Proposition~\ref{closure} implies
that $q_{\boldsymbol{\xi}}(t)\neq 0,\qquad |t|\leq s.$
Consequently, the reciprocal $1/q_\xi$ is holomorphic
on a neighbourhood of the closed disc
$\{t\in\C:|t|\leq s\}$. Consider the Taylor expansion at the origin
\[
 \frac{1}{q_{\boldsymbol{\xi}}(t)}
 =
 \sum_{k=0}^{\infty}c_k(\boldsymbol{\xi})t^k.
\]
The identity
\[
 \left(1+\sum_{j=1}^{n+1}d_j(\boldsymbol{\xi})t^j\right)
 \left(\sum_{k=0}^{\infty}c_k(\boldsymbol{\xi})t^k\right)=1
\]
gives, upon comparison of coefficients, $c_0(\boldsymbol{\xi})=1$ and
\begin{equation}\label{eq:reciprocal-recurrence}
 c_k(\boldsymbol{\xi})
 =
 -\sum_{j=1}^{\min\{k,n+1\}}
 d_j(\boldsymbol{\xi})c_{k-j}(\boldsymbol{\xi}),
 \qquad k\geq 1.
\end{equation}
Since each $d_j$ is a polynomial, induction on $k$
shows that every $c_k$ is also a polynomial in the
coordinates of $\boldsymbol{\xi}$. In particular, the recurrence
defines $c_k$ on all of $\C^{2n+1}$.

Now, by compactness of $K\times\{t:|t|=s\}$ and the
nonvanishing of $q_{\boldsymbol{\xi}}(t)$ on this set, there exists
a constant $M>0$ such that
\[
 \left|\frac{1}{q_{\boldsymbol{\xi}}(t)}\right|\leq M,
 \qquad \xi\in K,\quad |t|=s.
\]
Cauchy's integral formula gives
\[
 c_k(\boldsymbol{\xi})
 =
 \frac{1}{2\pi i}
 \int_{|t|=s}\frac{1}{q_{\boldsymbol{\xi}}(t)t^{k+1}}\,dt.
\]
Hence
\[
 |c_k(\boldsymbol{\xi})|\leq\frac{M}{s^k},
 \qquad \boldsymbol{\xi} \in K.
\]
Equivalently,
\begin{equation}\label{eq:cauchy-coefficients}
 \|c_k\|_K\leq Ms^{-k},
 \qquad k\geq 0.
\end{equation}

Since $\textbf{a}\in\widehat K$ and each $c_k$ is a polynomial,
the defining property of the polynomial hull implies
that
\[
 |c_k(\textbf{a})|
 \leq\|c_k\|_K
 \leq Ms^{-k}.
\]
Consequently, the series
\[
 F_{\textbf{a}}(t):=\sum_{k=0}^{\infty}c_k(\textbf{a})t^k
\]
converges absolutely and locally uniformly on
$\{t\in\C:|t|<s\}$. Thus $F_{\textbf{a}}$ is holomorphic on
this disc.

Using \eqref{eq:reciprocal-recurrence}, we obtain
\begin{align*}
 q_{\textbf{a}}(t)F_{\textbf{a}}(t)
 &=
 \left(1+\sum_{j=1}^{n+1}d_j(\textbf{a})t^j\right)
 \left(\sum_{k=0}^{\infty}c_k(\textbf{a})t^k\right)\\
 &=
 c_0(\textbf{a})
 +
 \sum_{k=1}^{\infty}
 \left(
 c_k(\textbf{a})+
 \sum_{j=1}^{\min\{k,n+1\}}
 d_j(\textbf{a})c_{k-j}(\textbf{a})
 \right)t^k\\
 &=1
\end{align*}
for every $|t|<s$. Since $s>1$, taking $t=1$ gives
\[
 R_{\textbf{a}}(z,w)F_{\textbf{a}}(1)=q_{\textbf{a}}(1)F_{\textbf{a}}(1)=1.
\]
In particular,
$R_{\textbf{a}}(z,w)\neq 0.$
As $(z,w)\in\mathbb D^2$ was arbitrary, Proposition~\ref{closure}
implies that $\textbf{a}\in K$. Therefore,
\[
 \widehat K\subseteq K,
\]
which establishes the polynomial convexity of $K$. We next prove that
\[
 A(G_{1,n})=P(K).
\]
Let $f\in A(G_{1,n})$. For $0<r<1$, define
\[
 f_r:=f\circ\delta_r.
\]
By Proposition~\ref{actions}, $\delta_r(K)\subseteq G_{1,n}.$
Since $\delta_r$ is continuous and $G_{1,n}$ is open,
the set
\[
 U_r:=\delta_r^{-1}(G_{1,n})
\]
is an open neighbourhood of $K$. Moreover, since
$\delta_r$ is complex linear and $f$ is holomorphic
on $G_{1,n}$, the function $f_r$ is holomorphic on
$U_r$.

The polynomial convexity of $K$ and the Oka--Weil
approximation theorem therefore imply that, for every
$\varepsilon>0$, there exists a polynomial $p$ such that
\[
 \sup_{\textbf{a}\in K}|f_r(\textbf{a})-p(\textbf{a})|<\varepsilon.
\]
Thus $f_r\in P(K)$ for every $0<r<1$. On the other hand, since $K$ is compact, the weighted radial transformations satisfy
\[
 \lim_{r\uparrow 1}
 \sup_{\textbf{a}\in K}\|\delta_r(\textbf{a})-\textbf{a}\|=0.
\]
Since $f$ is uniformly continuous on $K$, it follows that
\[
 \lim_{r\uparrow 1}
 \|f_r-f\|_K=0.
\]
The space $P(K)$ is closed in $C(K)$, and hence
$f\in P(K)$. This proves
\[
 A(G_{1,n})\subseteq P(K).
\]

Conversely, suppose that $f\in P(K)$. Then there exists
a sequence of polynomials $\{p_k\}$ converging uniformly
to $f$ on $K$. In particular, $f$ is continuous on $K$,
and the convergence is locally uniform on $G_{1,n}$.
By the Weierstrass convergence theorem, $f$ is
holomorphic on $G_{1,n}$. Consequently,
\[
 f\in A(G_{1,n}),
\]
which establishes the reverse inclusion and completes
the proof.
\end{proof}

Proposition~\ref{convex} identifies the domain algebra
$A(G_{1,n})$ with the uniform algebra generated by the
coordinate functions on $\Gamma_{1,n}$. In particular,
the Shilov boundary of $A(G_{1,n})$ coincides with that
of the polynomial algebra $P(\Gamma_{1,n})$. This identification provides the appropriate function-theoretic framework for our subsequent
description of the distinguished boundary of
$G_{1,n}$.
\section{The distinguished boundary of $G_{1,n}$}
\label{sec:distinguished-boundary}

In this section, we determine the Shilov boundary of
the domain algebra $A(G_{1,n})$. Recall that a closed
subset $E$ of $\Gamma_{1,n}$ is said to be a closed
boundary for $A(G_{1,n})$ if
\[
 \max_{\textbf{a}\in\Gamma_{1,n}}|f(\textbf{a})|
 =
 \max_{\textbf{a}\in E}|f(\textbf{a})|
\]
for every $f\in A(G_{1,n})$. The Shilov boundary,
denoted by $bG_{1,n}$, is the smallest closed boundary
for this uniform algebra.

Although the topological boundary of a domain always
provides a closed boundary for its domain algebra,
the Shilov boundary may be a substantially smaller
subset. Its identification is therefore a problem
that requires more than a description of the
topological boundary.

For the coefficient domain under consideration, the
estimate
\[
 |x_{n+1}|\leq 1,\qquad (\textbf{x},\textbf{y})\in\Gamma_{1,n},
\]
obtained in Proposition~\ref{basic}, suggests that
the extremal set
\[
 K_{1,n}
 :=
 \left\{
 (\textbf{x},\textbf{y})\in\Gamma_{1,n}:|x_{n+1}|=1
 \right\}
\]
should play a distinguished role in the boundary
geometry of $G_{1,n}$.

Our objective is to establish that $K_{1,n}$ is
precisely the Shilov boundary of $A(G_{1,n})$.
The proof proceeds in three stages. First, we derive
a collection of reflection identities characterizing
the points of $K_{1,n}$. We then construct analytic
discs passing through arbitrary points of $G_{1,n}$
whose boundary circles are contained in $K_{1,n}$.
An application of the maximum modulus principle
shows that $K_{1,n}$ is a closed boundary.

Finally, we construct an explicit polynomial peak
function at every point of $K_{1,n}$. This establishes
the minimality of $K_{1,n}$ among all closed
boundaries and yields the desired characterization.

We begin by introducing a polynomial reflection
operation that will be used throughout this section.
For a polynomial
\[
 F(w)=\sum_{j=0}^{n}f_jw^j
\]
of degree at most $n$, define its reflection with
respect to degree $n$ by
\[
 F^\sim(w)
 :=
 \sum_{j=0}^{n}\overline{f_{n-j}}w^j.
\]
Equivalently, for $w\neq 0$,
\[
 F^\sim(w)
 =
 w^n\overline{F(1/\overline w)}.
\]
It follows immediately from the definition that
\[
 (F^\sim)^\sim=F
\]
and
\begin{equation}\label{eq:reflection-circle}
 F^\sim(w)=w^n\overline{F(w)},
 \qquad w\in\mathbb T.
\end{equation}
In particular,
\[
 |F^\sim(w)|=|F(w)|,\qquad w\in\mathbb T.
\]

The following lemma shows that the extremal condition
$|x_{n+1}|=1$ forces a precise reflection relation
between the polynomials $P_{\textbf{x}}$ and $Q_{\textbf{y}}$. Equivalently,
all the $\textbf{x}$-coordinates of a point in $K_{1,n}$ are
determined by its $y$-coordinates and the unimodular
coordinate $x_{n+1}$.

This phenomenon is closely related to the reflection
identities satisfied by the elementary symmetric
functions of unimodular complex numbers.

\begin{lem}\label{reflection}
For $(\textbf{x},\textbf{y})\in\C^{2n+1}$, the following conditions
are equivalent:
\begin{enumerate}
\item
$(\textbf{x},\textbf{y})\in\Gamma_{1,n}$ and $|x_{n+1}|=1$.

\item
$\textbf{y}\in\Gamma_n$, $|x_{n+1}|=1$, and
\[
 x_j=x_{n+1}\overline{y_{n+1-j}},
 \qquad 1\leq j\leq n.
\]

\item
$\textbf{y}\in\Gamma_n$ and there exists $\eta\in\mathbb T$ such that
\[
 P_{\textbf{x}}=(-1)^n\eta Q_{\textbf{y}}^\sim.
\]
\end{enumerate}
Moreover, the unimodular constant $\eta$ in $(3)$
is necessarily equal to $x_{n+1}$.
\end{lem}

\begin{proof}
$(1)\Rightarrow(2)$.
Suppose that $(\textbf{x},\textbf{y})\in\Gamma_{1,n}$ and
$|x_{n+1}|=1$. By Proposition~\ref{closure}, we have
$y\in\Gamma_n$.

Fix $\lambda\in\mathbb T$. By Proposition~\ref{closure},
the polynomial $R_{\textbf{x},\textbf{y}}(\lambda t,t)$ is nonvanishing
for $t\in\mathbb D$. Consequently, there exist
$a_1(\lambda),\ldots,a_{n+1}(\lambda)
\in\overline{\mathbb D}$ such that
\[
 R_{\textbf{x},\textbf{y}}(\lambda t,t)
 =
 \prod_{k=1}^{n+1}(1-a_k(\lambda)t).
\]
Comparing coefficients with \eqref{diag}, we obtain
\begin{equation}\label{eq:boundary-symmetric}
 y_j+\lambda x_j
 =
 s_j(a_1(\lambda),\ldots,a_{n+1}(\lambda)),
 \qquad 1\leq j\leq n,
\end{equation}
and
\begin{equation}\label{eq:boundary-product}
 \lambda x_{n+1}
 =
 \prod_{k=1}^{n+1}a_k(\lambda).
\end{equation}
Since $\lambda\in\mathbb T$ and $|x_{n+1}|=1$, it follows that
\[
 \prod_{k=1}^{n+1}|a_k(\lambda)|=1.
\]
As $|a_k(\lambda)|\leq 1$ for every $k$, we necessarily
have
\[
 |a_k(\lambda)|=1,
 \qquad 1\leq k\leq n+1.
\]

Recall that, for $u_1,\ldots,u_m\in\mathbb T$, the elementary
symmetric functions satisfy
\begin{equation}\label{eq:symmetric-reflection}
 s_j(u_1,\ldots,u_m)
 =
 s_m(u_1,\ldots,u_m)
 \overline{s_{m-j}(u_1,\ldots,u_m)},
 \qquad 1\leq j\leq m-1.
\end{equation}
Indeed,
\begin{align*}
 &s_m(u_1,\ldots,u_m)
 \overline{s_{m-j}(u_1,\ldots,u_m)}\\
 &\quad=
 \left(\prod_{k=1}^{m}u_k\right)
 \sum_{\substack{I\subseteq\{1,\ldots,m\}\\
                 |I|=m-j}}
 \prod_{k\in I}\overline{u_k}\\
 &\quad=
 \sum_{\substack{I\subseteq\{1,\ldots,m\}\\
                 |I|=m-j}}
 \prod_{k\notin I}u_k\\
 &\quad=s_j(u_1,\ldots,u_m),
\end{align*}
where we have used the identities
$u_k\overline{u_k}=1$. Applying \eqref{eq:symmetric-reflection} with $m=n+1$
and using \eqref{eq:boundary-symmetric} and
\eqref{eq:boundary-product}, we obtain
\begin{align*}
 y_j+\lambda x_j
 &=
 \lambda x_{n+1}
 \overline{y_{n+1-j}+\lambda x_{n+1-j}}\\
 &=
 \lambda x_{n+1}\overline{y_{n+1-j}}
 +
 x_{n+1}\overline{x_{n+1-j}},
\end{align*}
for every $\lambda\in\mathbb T$ and $1\leq j\leq n$. Thus
\[
 \left(y_j-x_{n+1}\overline{x_{n+1-j}}\right)
 +
 \lambda
 \left(x_j-x_{n+1}\overline{y_{n+1-j}}\right)=0
\]
for every $\lambda\in\mathbb T$. Since an affine polynomial that vanishes at every point
of $\mathbb T$ must be identically zero, we conclude that
\[
 x_j=x_{n+1}\overline{y_{n+1-j}},
 \qquad 1\leq j\leq n.
\]
This proves $(2)$.

\medskip
\noindent
$(2)\Rightarrow(3)$.
Put $\eta=x_{n+1}\in\mathbb T$. Since $y_0=1$, the reflection
identities can be written uniformly as
\[
 x_{j+1}=\eta\overline{y_{n-j}},
 \qquad 0\leq j\leq n.
\]
Consequently,
\begin{align*}
 P_{\textbf{x}}(w)
 &=
 \sum_{j=0}^{n}(-1)^jx_{j+1}w^j\\
 &=
 \eta\sum_{j=0}^{n}
 (-1)^j\overline{y_{n-j}}w^j.
\end{align*}
On the other hand, the definition of $Q_{\textbf{y}}^\sim$ gives
\[
 Q_\textbf{y}^\sim(w)
 =
 \sum_{j=0}^{n}
 (-1)^{n-j}\overline{y_{n-j}}w^j.
\]
It follows that
\[
 P_{\textbf{x}}(w)=(-1)^n\eta Q_{\textbf{y}}^\sim(w),
\]
as required.

\medskip
\noindent
$(3)\Rightarrow(1)$.
Suppose that $\textbf{y}\in\Gamma_n$ and
\[
 P_{\textbf{x}}=(-1)^n\eta Q_\textbf{y}^\sim
\]
for some $\eta\in\mathbb T$. Since $\textbf{y}\in\Gamma_n$, there exist
$b_1,\ldots,b_n\in\overline{\mathbb D}$ such that
\[
 Q_{\textbf{y}}(w)=\prod_{k=1}^{n}(1-b_kw).
\]
Therefore,
\[
 Q_{\textbf{y}}^\sim(w)=\prod_{k=1}^{n}(w-\overline{b_k}).
\]

For every $b\in\overline{\mathbb D}$ and $w\in\mathbb D$, we have
\begin{align*}
 |1-bw|^2-|w-\overline b|^2
 &=
 1-|b|^2-|w|^2+|b|^2|w|^2\\
 &=(1-|b|^2)(1-|w|^2)\\
 &\geq 0.
\end{align*}
Since $1-bw\neq 0$ for $w\in\mathbb D$, it follows that
\[
 \left|\frac{w-\overline b}{1-bw}\right|\leq 1.
\]
Consequently,
\begin{align*}
 \left|\frac{P_{\textbf{x}}(w)}{Q_{\textbf{y}}(w)}\right|
 &=
 \left|\frac{Q_\textbf{y}^\sim(w)}{Q_{\textbf{y}}(w)}\right|\\
 &=
 \prod_{k=1}^{n}
 \left|\frac{w-\overline{b_k}}{1-b_kw}\right|\\
 &\leq 1,\qquad w\in\mathbb D.
\end{align*}
By Proposition~\ref{closure}, we conclude that
$(\textbf{x},\textbf{y})\in\Gamma_{1,n}$.

Finally, the coefficient of $w^n$ in $Q_{\textbf{y}}^\sim$ is
one, whereas the coefficient of $w^n$ in $P_{\textbf{x}}$ is
$(-1)^nx_{n+1}$. Comparing these coefficients in
the identity
\[
 P_{\textbf{x}}=(-1)^n\eta Q_{\textbf{y}}^\sim
\]
gives
\[
 x_{n+1}=\eta.
\]
In particular, $|x_{n+1}|=1$. This completes the proof.
\end{proof}

Lemma~\ref{reflection} provides an explicit algebraic
description of the extremal set $K_{1,n}$. In particular,
every point of this set is uniquely determined by a
point of $\Gamma_n$ and a unimodular scalar.

More importantly, the lemma shows that the extremal
condition on the highest mixed coefficient is
equivalent to a polynomial reflection identity.
This identity will serve as the principal algebraic
ingredient in the construction of polynomial peak
functions on $K_{1,n}$.
Having obtained an algebraic characterization of
$K_{1,n}$, we now investigate its relationship with
the holomorphic geometry of $G_{1,n}$. In order to
show that $K_{1,n}$ is a closed boundary, it is
sufficient to construct, through each point of
$G_{1,n}$, an analytic disc whose boundary circle
is contained in $K_{1,n}$.

Such a construction is particularly useful because
it reduces a maximum modulus problem on the
$(2n+1)$-dimensional coefficient domain to a
one-variable maximum modulus problem on $\mathbb D$.

The reflection operation introduced above suggests
considering the polynomial pair
\[
 Q+\lambda P^\sim,\qquad P+\lambda Q^\sim,
\]
where $(Q,P)$ is the polynomial pair associated
with a fixed point of $G_{1,n}$ and $\lambda\in\mathbb D$.

The essential feature of this construction is that
the difference between the squared moduli of these
polynomials on $\mathbb T$ is a scalar multiple of the
original difference $|Q|^2-|P|^2$. This difference
remains strictly positive when $|\lambda|<1$ and
vanishes when $|\lambda|=1$.

After a suitable normalization of the constant
coefficient of the first polynomial, this observation
leads to the following analytic-disc theorem.

\begin{thm}\label{discs}
Let
\(
 K_{1,n}
 =
 \left\{
 (\textbf{x},\textbf{y})\in\Gamma_{1,n}:|x_{n+1}|=1
 \right\}.
\)
For every $\textbf{a}=(\textbf{x},\textbf{y})\in G_{1,n}$, there exists an open
neighbourhood $U$ of $\overline{\mathbb D}$ and a holomorphic
map
\[
 f:U\longrightarrow\C^{2n+1}
\]
such that
\begin{enumerate}
\item $f(0)=\textbf{a}$;

\item $f(\mathbb D)\subseteq G_{1,n}$;

\item $f(\mathbb T)\subseteq K_{1,n}$;

\item $f$ is injective on $\overline{\mathbb D}$.
\end{enumerate}
Moreover, the highest mixed coordinate of $f$ is
a biholomorphic automorphism of $\mathbb D$.
\end{thm}

\begin{proof}
Fix $\textbf{a}=(\textbf{x},\textbf{y})\in G_{1,n}$ and write
\[
 Q:=Q_{\textbf{y}},\qquad P:=P_{\textbf{x}}.
\]
Put $c:=(-1)^nx_{n+1}.$
By Proposition~\ref{basic}, we have $|c|<1$. For $\lambda\in\overline{\mathbb D}$, define
\begin{equation}\label{eq:disc-polynomials}
 Q_\lambda
 :=
 \frac{Q+\lambda P^\sim}{1+\lambda\overline c},
 \qquad
 P_\lambda
 :=
 \frac{P+\lambda Q^\sim}{1+\lambda\overline c}.
\end{equation}
Since $|c|<1$, we have
\[
 |1+\lambda\overline c|
 \geq 1-|\lambda||c|
 \geq 1-|c|>0
\]
for every $\lambda\in\overline{\mathbb D}$. Furthermore, the constant coefficient of $Q$ is one,
and the constant coefficient of $P^\sim$ is
$\overline c$. Hence
\[
 Q_\lambda(0)
 =
 \frac{1+\lambda\overline c}
 {1+\lambda\overline c}
 =1.
\]
Both $Q_\lambda$ and $P_\lambda$ have degree at most
$n$. Therefore, there exist unique coefficient vectors
$\textbf{x}(\lambda)\in\C^{n+1}$ and $\textbf{y}(\lambda)\in\C^n$ such
that
\[
 Q_\lambda=Q_{\textbf{y}(\lambda)},
 \qquad
 P_\lambda=P_{\textbf{x}(\lambda)}.
\]
Define
\[
 f(\lambda):=(\textbf{x}(\lambda),\textbf{y}(\lambda)).
\]
The coefficients of the polynomials in
\eqref{eq:disc-polynomials} are rational functions of
$\lambda$ whose common denominator is
$1+\lambda\overline c$. Consequently, $f$ is
holomorphic on a neighbourhood of $\overline{\mathbb D}$.
Moreover,
\[
 Q_{\textbf{0}}=Q,\qquad P_{\textbf{0}}=P,
\]
and hence $f(0)=\textbf{a}$.

We next establish that $Q_\lambda$ is nonvanishing on
$\overline{\mathbb D}$ for every $\lambda\in\overline{\mathbb D}$.
Since $\textbf{a}\in G_{1,n}$, Proposition~\ref{closure} gives
\[
 |P(w)|<|Q(w)|,\qquad w\in\mathbb T,
\]
and $Q$ is nonvanishing on $\overline{\mathbb D}$. By \eqref{eq:reflection-circle}, we have
\[
 |P^\sim(w)|=|P(w)|,\qquad w\in\mathbb T.
\]
Therefore, for every $\lambda\in\overline{\mathbb D}$,
\[
 |\lambda P^\sim(w)|
 \leq |P(w)|<|Q(w)|,\qquad w\in\mathbb T.
\]
Rouch\'e's theorem implies that $Q+\lambda P^\sim$
and $Q$ have the same number of zeros in $\mathbb D$,
counting multiplicities. Since $Q$ has no zeros in
$\mathbb D$, neither does $Q+\lambda P^\sim$. The strict boundary inequality also ensures that
$Q+\lambda P^\sim$ is nonvanishing on $\mathbb T$.
Consequently,
\begin{equation}\label{eq:disc-Q-nonvanishing}
 Q_\lambda(w)\neq 0,
 \qquad w\in\overline{\mathbb D},\quad
 \lambda\in\overline{\mathbb D}.
\end{equation}

We now compare the moduli of $Q_\lambda$ and
$P_\lambda$ on $\mathbb T$. For $w\in\mathbb T$, the reflection
identities give
\[
 P^\sim(w)=w^n\overline{P(w)},
 \qquad
 Q^\sim(w)=w^n\overline{Q(w)}.
\]
Consequently,
\begin{align*}
 |Q(w)+\lambda P^\sim(w)|^2
 &=
 |Q(w)|^2+|\lambda|^2|P(w)|^2\\
 &\quad+
 2\operatorname{Re}
 \left(
 \overline\lambda\,\overline w^{\,n}Q(w)P(w)
 \right),
\end{align*}
and
\begin{align*}
 |P(w)+\lambda Q^\sim(w)|^2
 &=
 |P(w)|^2+|\lambda|^2|Q(w)|^2\\
 &\quad+
 2\operatorname{Re}
 \left(
 \overline\lambda\,\overline w^{\,n}P(w)Q(w)
 \right).
\end{align*}
Subtracting the second identity from the first,
we obtain
\begin{align*}
 &|Q(w)+\lambda P^\sim(w)|^2
 -
 |P(w)+\lambda Q^\sim(w)|^2\\
 &\qquad=
 (1-|\lambda|^2)(|Q(w)|^2-|P(w)|^2).
\end{align*}
Dividing by $|1+\lambda\overline c|^2$ yields
\begin{equation}\label{eq:disc-defect}
 |Q_\lambda(w)|^2-|P_\lambda(w)|^2
 =
 \frac{
 (1-|\lambda|^2)(|Q(w)|^2-|P(w)|^2)
 }{|1+\lambda\overline c|^2},
 \qquad w\in\mathbb T.
\end{equation}

Suppose first that $\lambda\in\mathbb D$. Since
$|Q(w)|>|P(w)|$ for $w\in\mathbb T$, the right-hand side
of \eqref{eq:disc-defect} is strictly positive.
Therefore,
\[
 |P_\lambda(w)|<|Q_\lambda(w)|,
 \qquad w\in\mathbb T.
\]
Together with \eqref{eq:disc-Q-nonvanishing},
Proposition~\ref{closure} implies that
\[
 f(\lambda)\in G_{1,n}.
\]
Hence $f(\mathbb D)\subseteq G_{1,n}$. Suppose next that $\lambda\in\mathbb T$. In this case,
\eqref{eq:disc-defect} gives
\[
 |P_\lambda(w)|=|Q_\lambda(w)|,
 \qquad w\in\mathbb T.
\]
By \eqref{eq:disc-Q-nonvanishing}, the rational
function $P_\lambda/Q_\lambda$ is holomorphic on a
neighbourhood of $\overline{\mathbb D}$. The maximum
modulus principle therefore gives
\[
 \left|\frac{P_\lambda(w)}{Q_\lambda(w)}\right|
 \leq 1,\qquad w\in\mathbb D.
\]
Since $\textbf{y}(\lambda)\in\G_n\subseteq\Gamma_n$,
Proposition~\ref{closure} implies that
\[
 f(\lambda)\in\Gamma_{1,n}.
\]

It remains to establish that $f(\lambda)\in K_{1,n}$
for $\lambda\in\mathbb T$ and that $f$ is injective.

The coefficient of $w^n$ in $P$ is $c$, while the
coefficient of $w^n$ in $Q^\sim$ is one. Thus, by
\eqref{eq:disc-polynomials}, the coefficient of $w^n$
in $P_\lambda$ is
\[
 \frac{c+\lambda}{1+\lambda\overline c}.
\]
Consequently,
\begin{equation}\label{eq:disc-last-coordinate}
 x_{n+1}(\lambda)
 =
 \frac{x_{n+1}+(-1)^n\lambda}
 {1+(-1)^n\lambda\overline{x_{n+1}}}.
\end{equation}

Since $|x_{n+1}|<1$, the function in
\eqref{eq:disc-last-coordinate} is a biholomorphic
automorphism of $\mathbb D$. In particular, it is injective
on $\overline{\mathbb D}$ and satisfies
\[
 |x_{n+1}(\lambda)|=1,\qquad \lambda\in\mathbb T.
\]
It follows that
\[
 f(\mathbb T)\subseteq K_{1,n}.
\]

Finally, if $\lambda_1,\lambda_2\in\overline{\mathbb D}$ and
$f(\lambda_1)=f(\lambda_2)$, then
\[
 x_{n+1}(\lambda_1)=x_{n+1}(\lambda_2).
\]
The injectivity of the function in
\eqref{eq:disc-last-coordinate} implies that
$\lambda_1=\lambda_2$. Hence $f$ is injective on
$\overline{\mathbb D}$, completing the proof.
\end{proof}

Theorem~\ref{discs} establishes that every point of
$G_{1,n}$ lies on an embedded analytic disc whose
boundary circle is contained in $K_{1,n}$. Moreover,
the highest mixed coordinate provides a biholomorphic
parameter for each such disc.

The existence of these analytic discs reveals a direct
connection between the interior geometry of $G_{1,n}$
and the extremal set $K_{1,n}$. In particular, it
enables us to transfer the maximum modulus principle
from the unit disc to the coefficient domain.

The following corollary is an immediate consequence
of this construction.
\begin{cor}\label{closedboundary}
The set $K_{1,n}$ is a closed boundary for
$A(G_{1,n})$. In particular,
\[
 \max_{\textbf{a}\in\Gamma_{1,n}}|h(\textbf{a})|
 =
 \max_{\textbf{a}\in K_{1,n}}|h(\textbf{a})|,
 \qquad h\in A(G_{1,n}).
\]
Consequently,
\[
 bG_{1,n}\subseteq K_{1,n}.
\]
\end{cor}

\begin{proof}
Let $h\in A(G_{1,n})$ and fix $\textbf{a}\in G_{1,n}$.
By Theorem~\ref{discs}, there exists an analytic disc
$f$, holomorphic on a neighbourhood of $\overline{\mathbb D}$,
such that
\[
 f(0)=\textbf{a},\qquad
 f(\mathbb D)\subseteq G_{1,n},\qquad
 f(\mathbb T)\subseteq K_{1,n}.
\]
Since $h$ is continuous on $\Gamma_{1,n}$ and
holomorphic on $G_{1,n}$, the composition $h\circ f$
is continuous on $\overline{\mathbb D}$ and holomorphic
on $\mathbb D$.

By the maximum modulus principle,
\begin{align*}
 |h(\textbf{a})|
 &=
 |(h\circ f)(\textbf{0})|\\
 &\leq
 \max_{\lambda\in\mathbb T}|(h\circ f)(\lambda)|\\
 &\leq
 \max_{\boldsymbol{\xi}\in K_{1,n}}|h(\boldsymbol{\xi})|.
\end{align*}
Since $\textbf{a}\in G_{1,n}$ was arbitrary, we obtain
\[
 \sup_{\textbf{a}\in G_{1,n}}|h(\textbf{a})|
 \leq
 \max_{\boldsymbol{\xi}\in K_{1,n}}|h(\boldsymbol{\xi})|.
\]
Using the density of $G_{1,n}$ in $\Gamma_{1,n}$ and
the continuity of $h$, it follows that
\[
 \max_{\textbf{a}\in\Gamma_{1,n}}|h(\textbf{a})|
 \leq
 \max_{\boldsymbol{\xi}\in K_{1,n}}|h(\boldsymbol{\xi})|.
\]
The reverse inequality follows immediately from
$K_{1,n}\subseteq\Gamma_{1,n}$.

Finally, $K_{1,n}$ is a closed subset of the compact
set $\Gamma_{1,n}$, and hence it is compact. Thus
$K_{1,n}$ is a closed boundary for $A(G_{1,n})$.
By the defining minimality of the Shilov boundary,
we conclude that
\[
 bG_{1,n}\subseteq K_{1,n}.
\]
\end{proof}

The preceding corollary establishes one of the two
inclusions required for the identification of the
Shilov boundary. However, the fact that $K_{1,n}$ is
a closed boundary does not, by itself, imply that
it is the smallest closed boundary.

To prove the reverse inclusion, we shall show that
every point of $K_{1,n}$ is a polynomial peak point.
Recall that a point $\boldsymbol{\xi}\in\Gamma_{1,n}$ is called
a polynomial peak point if there exists a polynomial
$p$ such that
\[
 p(\boldsymbol{\xi})=1
 \quad \text{and}\quad
 |p(\textbf{a})|<1,\qquad
 \textbf{a}\in\Gamma_{1,n}\setminus\{\boldsymbol{\xi}\}.
\]
Every closed boundary for the polynomial algebra
must contain every polynomial peak point.

The reflection identities established in
Lemma~\ref{reflection} are particularly useful in
constructing such peak functions. Although a natural
function measuring the distance from a fixed point
of $K_{1,n}$ involves complex conjugates, these
reflection identities allow the conjugated coordinate
functions to be replaced by holomorphic polynomial
expressions after multiplication by the highest
mixed coordinate.

This observation leads to an explicit construction
of polynomial peak functions and, consequently, to
a complete characterization of the Shilov boundary.
\begin{thm}\label{boundary}
The Shilov boundary $bG_{1,n}$ of $A(G_{1,n})$ is
precisely the set
\[
 K_{1,n}
 =
 \left\{
 (\textbf{x},\textbf{y})\in\Gamma_{1,n}:|x_{n+1}|=1
 \right\}.
\]
Equivalently,
\[
 bG_{1,n}
 =
 \left\{
 (\textbf{x},\textbf{y})\in\C^{2n+1}:
 \begin{array}{l}
 \textbf{y}\in\Gamma_n,\quad |x_{n+1}|=1,\\[2pt]
 x_j=x_{n+1}\overline{y_{n+1-j}},
 \quad 1\leq j\leq n
 \end{array}
 \right\}.
\]
Moreover, every point of $bG_{1,n}$ is a polynomial
peak point on $\Gamma_{1,n}$.
\end{thm}

\begin{proof}
By Corollary~\ref{closedboundary}, we already have
\[
 bG_{1,n}\subseteq K_{1,n}.
\]
We shall establish the reverse inclusion by constructing
an appropriate polynomial at each point of $K_{1,n}$. Fix
\[
 \boldsymbol{\xi}=(x^0,y^0)\in K_{1,n},
\]
and put
\[
 \eta:=x_{n+1}^0\in\mathbb T.
\]
For notational convenience, write $t=x_{n+1}$.

Consider the nonnegative continuous function
$F_{\boldsymbol{\xi}}:K_{1,n}\to[0,\infty)$ defined by
\begin{equation}\label{eq:boundary-distance}
 F_{\boldsymbol{\xi}}(\textbf{x},\textbf{y})
 :=
 |t-\eta|^2+\sum_{j=1}^{n}|y_j-y_j^0|^2.
\end{equation}
Clearly, $F_{\boldsymbol{\xi}}(\boldsymbol{\xi})=0$.

Conversely, suppose that $F_{\boldsymbol{\xi}}(\textbf{x},\textbf{y})=0$ for some
$(\textbf{x},\textbf{y})\in K_{1,n}$. Then
\[
 t=\eta,\qquad y_j=y_j^0,\quad 1\leq j\leq n.
\]
By Lemma~\ref{reflection},
\[
 x_j=t\overline{y_{n+1-j}}
 =
 \eta\overline{y_{n+1-j}^0}
 =
 x_j^0,\qquad 1\leq j\leq n.
\]
Together with $x_{n+1}=\eta=x_{n+1}^0$, this gives
$(\textbf{x},\textbf{y})=\boldsymbol{\xi}$. Thus
\begin{equation}\label{eq:unique-zero-distance}
 F_{\boldsymbol{\xi}}(a)=0
 \quad\Longleftrightarrow\quad
 a=\boldsymbol{\xi},\qquad a\in K_{1,n}.
\end{equation}

Although the function $F_{\boldsymbol{\xi}}$ is not holomorphic,
we shall show that $tF_{\boldsymbol{\xi}}$ is the restriction to
$K_{1,n}$ of a polynomial in the coordinate variables.

Indeed, on $K_{1,n}$, we have $|t|=|\eta|=1$.
Therefore,
\begin{align*}
 t|t-\eta|^2
 &=
 t(t-\eta)(\overline t-\overline\eta)\\
 &=
 t\left(
 2-t\overline\eta-\eta\overline t
 \right)\\
 &=
 2t-\overline\eta t^2-\eta.
\end{align*}

Furthermore, Lemma~\ref{reflection} gives
\[
 t\overline{y_j}=x_{n+1-j},
 \qquad 1\leq j\leq n.
\]
Consequently,
\begin{align*}
 t|y_j-y_j^0|^2
 &=
 t(y_j-y_j^0)
 (\overline{y_j}-\overline{y_j^0})\\
 &=
 ty_j\overline{y_j}
 -
 t\overline{y_j^0}y_j
 -
 ty_j^0\overline{y_j}
 +
 t|y_j^0|^2\\
 &=
 x_{n+1-j}y_j
 -
 \overline{y_j^0}ty_j\\
 &\quad-
 y_j^0x_{n+1-j}
 +
 |y_j^0|^2t.
\end{align*}

Define the polynomial $H_{\boldsymbol{\xi}}$ on $\C^{2n+1}$ by
\begin{align}
 H_{\boldsymbol{\xi}}(\textbf{x},\textbf{y})
 &:=
 2t-\overline\eta t^2-\eta \notag\\
 &\quad+
 \sum_{j=1}^{n}
 \bigl(
 x_{n+1-j}y_j
 -
 \overline{y_j^0}ty_j
 -
 y_j^0x_{n+1-j}
 +
 |y_j^0|^2t
 \bigr).
 \label{eq:peak-auxiliary-polynomial}
\end{align}
By the preceding calculations,
\begin{equation}\label{eq:peak-polynomial-identity}
 H_{\boldsymbol{\xi}}(\textbf{x},\textbf{y})=tF_{\boldsymbol{\xi}}(\textbf{x},\textbf{y}),
 \qquad (\textbf{x},\textbf{y})\in K_{1,n}.
\end{equation}

Since $K_{1,n}$ is compact and $F_{\boldsymbol{\xi}}$ is continuous,
we may choose $\varepsilon>0$ sufficiently small
that
\[
 \varepsilon\max_{a\in K_{1,n}}F_{\boldsymbol{\xi}}(a)<1.
\]
Consider the polynomial
\begin{equation}\label{eq:peak-polynomial}
 p_{\boldsymbol{\xi}}(\textbf{x},\textbf{y})
 :=
 \overline\eta
 \bigl(t-\varepsilon H_{\boldsymbol{\xi}}(\textbf{x},\textbf{y})\bigr).
\end{equation}
By \eqref{eq:peak-polynomial-identity}, its restriction
to $K_{1,n}$ is given by
\[
 p_{\boldsymbol{\xi}}(\textbf{x},\textbf{y})
 =
 \overline\eta t
 \bigl(1-\varepsilon F_{\boldsymbol{\xi}}(\textbf{x},\textbf{y})\bigr).
\]
Since $|\eta|=|t|=1$ and
\[
 0\leq\varepsilon F_{\boldsymbol{\xi}}(\textbf{x},\textbf{y})<1,
\]
we obtain
\begin{equation}\label{eq:peak-modulus}
 |p_{\boldsymbol{\xi}}(\textbf{x},\textbf{y})|
 =
 1-\varepsilon F_{\boldsymbol{\xi}}(\textbf{x},\textbf{y}),
 \qquad (\textbf{x},\textbf{y})\in K_{1,n}.
\end{equation}

In particular,
\[
 p_{\boldsymbol{\xi}}(\boldsymbol{\xi})=1.
\]
Moreover, by \eqref{eq:unique-zero-distance},
\[
 |p_{\boldsymbol{\xi}}(\textbf{a})|<1,
 \qquad \textbf{a}\in K_{1,n}\setminus\{\boldsymbol{\xi}\}.
\]
Thus $p_{\boldsymbol{\xi}}$ attains its maximum modulus on $K_{1,n}$
uniquely at $\boldsymbol{\xi}$.

Since $K_{1,n}$ is a closed boundary for $A(G_{1,n})$,
Corollary~\ref{closedboundary} gives
\[
 \|p_{\boldsymbol{\xi}}\|_{\Gamma_{1,n}}
 =
 \|p_{\boldsymbol{\xi}}\|_{K_{1,n}}=1.
\]
By the defining property of the Shilov boundary,
\[
 \max_{a\in bG_{1,n}}|p_{\boldsymbol{\xi}}(\textbf{a})|=1.
\]
However, $bG_{1,n}\subseteq K_{1,n}$, and $\boldsymbol{\xi}$ is
the unique point of $K_{1,n}$ at which $|p_{\boldsymbol{\xi}}|$
attains the value one. Consequently,
\[
 \boldsymbol{\xi}\in bG_{1,n}.
\]
Since $\boldsymbol{\xi}\in K_{1,n}$ was arbitrary, we conclude
that
\[
 K_{1,n}\subseteq bG_{1,n}.
\]
Hence
\[
 bG_{1,n}=K_{1,n}.
\]
The explicit coordinate characterization of
$bG_{1,n}$ now follows from Lemma~\ref{reflection}.

It remains to show that $p_{\boldsymbol{\xi}}$ peaks at $\boldsymbol{\xi}$ on
the entire compact set $\Gamma_{1,n}$, rather than
merely on $K_{1,n}$.

Suppose that $\textbf{a}\in\Gamma_{1,n}$ satisfies
\[
 |p_{\boldsymbol{\xi}}(\textbf{a})|=1.
\]
Consider the restriction algebra
\[
 \mathcal{A}
 :=
 \{h|_{K_{1,n}}:h\in A(G_{1,n})\}
 \subseteq C(K_{1,n}).
\]
Since $K_{1,n}$ is a closed boundary, the restriction
map
\[
 A(G_{1,n})\longrightarrow\mathcal{A},
 \qquad h\longmapsto h|_{K_{1,n}},
\]
is isometric. In particular, it is injective.

Therefore, the functional
\[
 \Lambda_{\textbf{a}}:\mathcal{A}\longrightarrow\C
\]
defined by
\[
 \Lambda_{\textbf{a}}(h|_{K_{1,n}}):=h(\textbf{a})
\]
is well-defined. Moreover,
\[
 |\Lambda_{\textbf{a}}(h|_{K_{1,n}})|
 =
 |h(\textbf{a})|
 \leq
 \|h\|_{\Gamma_{1,n}}
 =
 \|h|_{K_{1,n}}\|_{K_{1,n}}.
\]
Thus $\|\Lambda_{\textbf{a}}\|\leq 1$. Since
$\Lambda_{\textbf{a}}(1)=1$, we have $\|\Lambda_{\textbf{a}}\|=1$.

By the Hahn--Banach theorem, $\Lambda_a$ admits a
norm-preserving extension to $C(K_{1,n})$.
The Riesz representation theorem then provides a
regular complex Borel measure $\mu$ on $K_{1,n}$
such that
\begin{equation}\label{eq:representing-measure}
 h(\textbf{a})=\int_{K_{1,n}}h(\boldsymbol{\zeta})\,d\mu(\boldsymbol{\zeta}),
 \qquad h\in A(G_{1,n}),
\end{equation}
and
\[
 \|\mu\|=1,\qquad
 \mu(K_{1,n})=1.
\]

We claim that $\mu$ is a probability measure.
Indeed, let
\[
 d\mu=g\,d|\mu|
\]
be the polar decomposition of $\mu$, where
$|g|=1$ almost everywhere with respect to $|\mu|$.
Then
\begin{align*}
 1
 &=
 \operatorname{Re}\mu(K_{1,n})\\
 &=
 \int_{K_{1,n}}\operatorname{Re}g\,d|\mu|\\
 &\leq
 \int_{K_{1,n}}1\,d|\mu|\\
 &=\|\mu\|=1.
\end{align*}
Consequently,
\[
 \int_{K_{1,n}}
 (1-\operatorname{Re}g)\,d|\mu|=0.
\]
Since the integrand is nonnegative, we obtain
$\operatorname{Re}g=1$ almost everywhere.
Together with $|g|=1$, this implies that
$g=1$ almost everywhere. Thus $\mu=|\mu|$ is a
positive measure of total mass one.

Applying \eqref{eq:representing-measure} to $p_\xi$,
we obtain
\begin{align*}
 1
 &=
 |p_{\boldsymbol{\xi}}(\textbf{a})|\\
 &=
 \left|
 \int_{K_{1,n}}p_{\boldsymbol{\xi}}(\boldsymbol{\zeta})\,d\mu(\boldsymbol{\zeta})
 \right|\\
 &\leq
 \int_{K_{1,n}}|p_{\boldsymbol{\xi}}(\boldsymbol{\zeta})|\,d\mu(\boldsymbol{\zeta})\\
 &\leq
 \mu(K_{1,n})=1.
\end{align*}
Hence
\[
 \int_{K_{1,n}}
 (1-|p_{\boldsymbol{\xi}}(\boldsymbol{\zeta})|)\,d\mu(\boldsymbol{\zeta})=0.
\]
By \eqref{eq:peak-modulus} and
\eqref{eq:unique-zero-distance}, the nonnegative
continuous function $1-|p_{\boldsymbol{\xi}}|$ vanishes precisely
at $\boldsymbol{\xi}$. It follows that $\mu$ is supported on the
singleton $\{\boldsymbol{\xi}\}$. Since $\mu$ is a probability
measure, we conclude that
\[
 \mu=\delta_{\boldsymbol{\xi}},
\]
where $\delta_{\boldsymbol{\xi}}$ denotes the Dirac measure at $\boldsymbol{\xi}$.

Therefore, \eqref{eq:representing-measure} becomes
\[
 h(\textbf{a})=h(\boldsymbol{\xi}),\qquad h\in A(G_{1,n}).
\]
In particular, applying this identity to each of
the coordinate functions yields $\textbf{a}=\boldsymbol{\xi}$.

Thus
\[
 p_{\boldsymbol{\xi}}(\boldsymbol{\xi})=1
 \quad\text{and}\quad
 |p_{\boldsymbol{\xi}}(\textbf{a})|<1,
 \qquad a\in\Gamma_{1,n}\setminus\{\boldsymbol{\xi}\}.
\]
Hence $\boldsymbol{\xi}$ is a polynomial peak point on
$\Gamma_{1,n}$. This completes the proof.
\end{proof}

Theorem~\ref{boundary} gives a complete description of
the distinguished boundary of the coefficient domain.
In particular, the single extremal condition
$|x_{n+1}|=1$, together with membership in
$\Gamma_{1,n}$, forces all the reflection identities
relating the $\textbf{x}$-coordinates to the $\textbf{y}$-coordinates.

The theorem also establishes a stronger property than
the identification of the Shilov boundary: every
point of the distinguished boundary is exposed by
an explicitly constructed polynomial peak function.
Thus no proper closed subset of $bG_{1,n}$ can serve
as a closed boundary for the domain algebra.

The explicit description of $bG_{1,n}$ will also be
useful in subsequent operator-theoretic investigations,
particularly in characterizing commuting normal tuples
whose joint spectra are contained in the distinguished
boundary.
Having identified the Shilov boundary of $G_{1,n}$,
it is natural to investigate the extent to which
the entire closed coefficient set can be recovered
from its distinguished boundary.

The polynomial convexity of $\Gamma_{1,n}$, established
in Proposition~\ref{convex}, together with the boundary
norm equality obtained above, implies that
$\Gamma_{1,n}$ is precisely the polynomial hull of
$bG_{1,n}$.

Moreover, the explicit peak-function construction in
Theorem~\ref{boundary} allows us to identify the set
of all polynomial peak points of $\Gamma_{1,n}$.
These observations are collected in the following
corollary.

\begin{cor}\label{cor:boundary-polynomial-hull}
The following assertions hold:
\begin{enumerate}
\item
The polynomial hull of $bG_{1,n}$ is $\Gamma_{1,n}$,
that is,
\[
 \widehat{bG_{1,n}}=\Gamma_{1,n}.
\]

\item
The set of all polynomial peak points of
$\Gamma_{1,n}$ is precisely $bG_{1,n}$.
\end{enumerate}
\end{cor}

\begin{proof}
$(1)$.
Since $bG_{1,n}$ is a closed boundary for
$A(G_{1,n})$, for every polynomial $p$ we have
\[
 \max_{\textbf{a}\in\Gamma_{1,n}}|p(\textbf{a})|
 =
 \max_{\boldsymbol{\xi}\in bG_{1,n}}|p(\boldsymbol{\xi})|.
\]
Consequently, for every $\textbf{a}\in\Gamma_{1,n}$,
\[
 |p(\textbf{a})|\leq
 \max_{\boldsymbol{\xi}\in bG_{1,n}}|p(\boldsymbol{\xi})|.
\]
By the definition of the polynomial hull, it follows
that
\[
 \Gamma_{1,n}\subseteq\widehat{bG_{1,n}}.
\]

Conversely, since $bG_{1,n}\subseteq\Gamma_{1,n}$,
monotonicity of the polynomial hull gives
\[
 \widehat{bG_{1,n}}
 \subseteq\widehat{\Gamma_{1,n}}.
\]
By Proposition~\ref{convex}, the set $\Gamma_{1,n}$
is polynomially convex. Hence
\[
 \widehat{\Gamma_{1,n}}=\Gamma_{1,n},
\]
which establishes the reverse inclusion.

\medskip
\noindent
$(2)$.
By Theorem~\ref{boundary}, every point of $bG_{1,n}$
is a polynomial peak point on $\Gamma_{1,n}$.

Conversely, suppose that $\textbf{a}\in\Gamma_{1,n}$ is a
polynomial peak point. Then there exists a polynomial
$p$ satisfying
\[
 p(\textbf{a})=1,\qquad
 |p(\boldsymbol{\xi})|<1,\quad
 \boldsymbol{\xi}\in\Gamma_{1,n}\setminus\{\textbf{a}\}.
\]
In particular,
\[
 \|p\|_{\Gamma_{1,n}}=1.
\]
Since $bG_{1,n}$ is a closed boundary, we have
\[
 \max_{\boldsymbol{\xi}\in bG_{1,n}}|p(\boldsymbol{\xi})|=1.
\]
The compactness of $bG_{1,n}$ ensures that this
maximum is attained at some point of $bG_{1,n}$.
By the defining property of $p$, that point must
be $\textbf{a}$. Therefore,
\[
 \textbf{a}\in bG_{1,n}.
\]
This completes the proof.
\end{proof}

The preceding corollary shows that the closed coefficient
domain is completely determined by its distinguished
boundary through polynomial inequalities. More precisely,
\[
 \Gamma_{1,n}
 =
 \left\{
 \textbf{a}\in\C^{2n+1}:
 |p(\textbf{a})|\leq\max_{\boldsymbol{\xi}\in bG_{1,n}}|p(\boldsymbol{\xi})|
 \text{ for every }p\in\C[\textbf{x},\textbf{y}]
 \right\}.
\]
Thus the distinguished boundary encodes not only the
maximum modulus behaviour of functions in the domain
algebra but also the polynomially convex geometry of
the entire closed coefficient set.
We conclude this section by examining the one-variable
function theory associated with points of $bG_{1,n}$.
Proposition~\ref{closure} shows that every point of
$\Gamma_{1,n}$ determines a rational Schur function.
It is therefore natural to ask what additional
function-theoretic properties are imposed by membership
in the distinguished boundary.

The reflection identity obtained in Lemma~\ref{reflection}
implies that, for every point of $bG_{1,n}$, the associated
rational Schur function is in fact a finite Blaschke
product. Furthermore, its degree is determined explicitly
by the number of elementary symmetric parameters lying
in the open unit disc, counted with multiplicities.

The following corollary provides this description.

\begin{cor}\label{cor:boundary-inner-functions}
Let $(\textbf{x},\textbf{y})\in bG_{1,n}$ and suppose that
\[
 \textbf{y}=\pi_n(b_1,\ldots,b_n),
 \qquad b_1,\ldots,b_n\in\overline{\mathbb D},
\]
where $\pi_n$ denotes the elementary symmetric map.

Then
\begin{equation}\label{eq:boundary-blaschke-product}
 \frac{P_{\textbf{x}}(w)}{Q_{\textbf{y}}(w)}
 =
 (-1)^nx_{n+1}
 \prod_{k=1}^{n}
 \frac{w-\overline{b_k}}{1-b_kw},
 \qquad w\in\mathbb D.
\end{equation}
After cancellation of common factors, the rational
function $P_{\textbf{x}}/Q_{\textbf{y}}$ is a finite Blaschke product of
degree
\[
 d=\#\{k:|b_k|<1\},
\]
where the parameters are counted with multiplicities.
In particular, $0\leq d\leq n$, with unimodular
constants regarded as finite Blaschke products of
degree zero.
\end{cor}

\begin{proof}
Since $(\textbf{x},\textbf{y})\in bG_{1,n}$, Theorem~\ref{boundary}
and Lemma~\ref{reflection} give
\[
 |x_{n+1}|=1
 \quad\text{and}\quad
 P_{\textbf{x}}=(-1)^nx_{n+1}Q_y^\sim.
\]
Moreover, the elementary symmetric representation of
$y$ gives
\[
 Q_{\textbf{y}}(w)=\prod_{k=1}^{n}(1-b_kw).
\]
Reflecting this identity with respect to degree $n$,
we obtain
\[
 Q_{\textbf{y}}^\sim(w)=\prod_{k=1}^{n}(w-\overline{b_k}).
\]
Consequently,
\begin{align*}
 \frac{P_{\textbf{x}}(w)}{Q_{\textbf{y}}(w)}
 &=
 (-1)^nx_{n+1}
 \frac{Q_{\textbf{y}}^\sim(w)}{Q_{\textbf{y}}(w)}\\
 &=
 (-1)^nx_{n+1}
 \prod_{k=1}^{n}
 \frac{w-\overline{b_k}}{1-b_kw},
 \qquad w\in\mathbb D.
\end{align*}
This proves \eqref{eq:boundary-blaschke-product}.

Let
\[
 I:=\{k:|b_k|<1\},
 \qquad
 J:=\{k:|b_k|=1\}.
\]
If $k\in J$, then
\[
 w-\overline{b_k}
 =
 -\overline{b_k}(1-b_kw),
\]
since $|b_k|=1$. Thus the corresponding factor in
\eqref{eq:boundary-blaschke-product} reduces to the
unimodular constant $-\overline{b_k}$.

On the other hand, if $k\in I$, then
\[
 B_k(w):=
 \frac{w-\overline{b_k}}{1-b_kw}
\]
is a degree-one Blaschke factor with its unique zero
at $\overline{b_k}\in\mathbb D$.

It follows that, after cancellation,
\[
 \frac{P_{\textbf{x}}(w)}{Q_\textbf{y}(w)}
 =
 \omega
 \prod_{k\in I}
 \frac{w-\overline{b_k}}{1-b_kw},
\]
where
\[
 \omega
 :=
 (-1)^nx_{n+1}
 \prod_{k\in J}(-\overline{b_k})
 \in\mathbb T.
\]
Every zero of the numerator of the remaining product
lies in $\mathbb D$, whereas every zero of its denominator,
if any, lies outside $\overline{\mathbb D}$. Hence no
further cancellation is possible.

Therefore, the resulting rational function is a
finite Blaschke product of degree $|I|$, counted
with multiplicities.
\end{proof}

The preceding corollary provides a function-theoretic
interpretation of the distinguished boundary of
$G_{1,n}$. Namely, the reflection identities
characterizing the distinguished boundary give rise
to finite Blaschke products whose zeros are precisely
the conjugates of those elementary symmetric
parameters that lie in $\mathbb D$.

In particular, if $\textbf{y}\in\G_n$, then all the parameters
$b_1,\ldots,b_n$ belong to $\mathbb D$, and the associated
Blaschke product has degree exactly $n$. If some
parameters lie on $\mathbb T$, then the corresponding
factors cancel, resulting in a Blaschke product
of smaller degree.

This degree reduction reflects the position of the
parameter $\textbf{y}$ within the closed symmetrized polydisc
$\Gamma_n$ and provides an additional connection
between the geometry of $\Gamma_n$ and the rational
function theory associated with $bG_{1,n}$.

We emphasize, however, that the converse statement
does not hold in general: the fact that $P_{\textbf{x}}/Q_{\textbf{y}}$
is a rational inner function does not necessarily
imply that $(\textbf{x},\textbf{y})$ belongs to $bG_{1,n}$.

For instance, let
\[
 \textbf{y}=(0,\ldots,0),\qquad \textbf{x}=(1,0,\ldots,0).
\]
Then
\[
 Q_{\textbf{y}}(w)=1,\qquad P_{\textbf{x}}(w)=1,
\]
and hence $P_{\textbf{x}}/Q_{\textbf{y}}\equiv 1$ is a rational inner
function. Moreover,
\[
 R_{\textbf{x},\textbf{y}}(z,w)=1-z
\]
is nonvanishing on $\mathbb D^2$, so that
$(\textbf{x},\textbf{y})\in\Gamma_{1,n}$ by Proposition~\ref{closure}.
Nevertheless, $x_{n+1}=0$, and consequently
$(\textbf{x},\textbf{y})\notin bG_{1,n}$.

Thus the polynomial reflection identity
\[
 P_{\textbf{x}}=(-1)^nx_{n+1}Q_{\textbf{y}}^\sim,
 \qquad |x_{n+1}|=1,
\]
rather than the inner property of the quotient alone,
is the precise algebraic condition characterizing
the distinguished boundary.

\section{Boundary Hardy spaces and extensions}
The description of the distinguished boundary obtained in the preceding geometric analysis provides a natural starting point for the study of multiplication operators associated with $G_{1,n}$. In contrast to a construction based on a particular parametrization of the boundary and a prescribed product measure, we consider an arbitrary finite positive Borel measure of full support. This permits us to isolate those features of the operator theory that are consequences solely of the boundary reflection identities.
Throughout these two sections, let $n\geq1$ and write $K=bG_{1,n}$. We use the previously established description
\begin{equation}\label{boundary-data}
	K=\{(\textbf{x},\textbf{y}):\textbf{y}\in\Gamma_n,\ |x_{n+1}|=1,\ x_j=x_{n+1}\overline{y_{n+1-j}},\ 1\leq j\leq n\}.
\end{equation}
Here $\Gamma_n$ denotes the closed symmetrized polydisc. Let $\mu$ be a finite positive Borel measure with support $K$. Define
\[
\mathcal H=H^2(K,\mu)=\overline{\C[\textbf{x},\textbf{y}]|_K}^{\,L^2(K,\mu)},\qquad
\mathcal K=L^2(K,\mu).
\]
We use inner products linear in the first variable. For $g\in L^\infty(K,\mu)$, let $M_g$ denote multiplication by $g$ on $\mathcal K$, and let $P_{\mathcal H}$ denote the orthogonal projection onto $\mathcal H$. Since multiplication by a coordinate preserves the polynomial algebra and is bounded on $\mathcal K$, the space $\mathcal H$ is invariant for every coordinate multiplier. Accordingly, set
\begin{align*}
	U_j&=M_{x_j},& S_j&=U_j|_{\mathcal{H}} &&(1\leq j\leq n+1),\\
	V_j&=M_{y_j},& T_j&=V_j|_{\mathcal{H}} &&(1\leq j\leq n).
\end{align*}
For convenience, put $t=x_{n+1}$, $U=U_{n+1}$ and $S=S_{n+1}$.
The special role of the distinguished coordinate $t$ is already apparent from \eqref{boundary-data}. Its modulus is identically one on $K$, and multiplication by $t$ converts every conjugate coordinate into a holomorphic coordinate or a constant. The latter property is stronger than the mere existence of a commuting normal extension: it allows the entire boundary space to be generated from the Hardy space by backward translates of a single unitary. We first formulate the algebraic observation underlying this assertion.
\begin{lem}\label{laurent}
	Let $\mathscr P=\C[\textbf{x},\textbf{y}]|_K$ and let $\mathscr R$ be the unital algebra generated by the coordinate functions and their complex conjugates on $K$. Then
	\[
	\mathscr R=\bigcup_{m\geq0}\overline t^{\,m}\mathscr P,
	\qquad \overline{\mathscr R}^{\,\|\cdot\|_K}=C(K).
	\]
	In particular, $\mathscr R$ is dense in $L^2(K,\mu)$.
\end{lem}
\begin{proof}
	By \eqref{boundary-data}, on $K$ we have
	\begin{equation}\label{conjugates}
		\overline t=t^{-1},\quad
		\overline{x_j}=t^{-1}y_{n+1-j},\quad
		\overline{y_j}=t^{-1}x_{n+1-j}\quad(1\leq j\leq n).
	\end{equation}
	Thus each monomial in the coordinates and their conjugates can be expressed as $t^{-m}p$ for a nonnegative integer $m$ and $p\in\mathscr P$. For a finite sum of such monomials, choose the largest exponent $m$ and absorb the remaining nonnegative powers of $t$ into the numerator. This proves one inclusion; the reverse follows because $t^{-1}=\overline t$ belongs to $\mathscr R$. The sets $t^{-m}\mathscr P$ are increasing since $t\mathscr P\subseteq\mathscr P$.
	
	The algebra $\mathscr R$ contains the constants, is closed under complex conjugation and separates points of $K$, since the coordinate functions do. The complex Stone--Weierstrass theorem therefore gives uniform density in $C(K)$. Since $K$ is compact metrizable and $\mu$ is finite, continuous functions are dense in $L^2(K,\mu)$. Uniform convergence also implies $L^2$ convergence by the estimate $\|f\|_2\leq\mu(K)^{1/2}\|f\|_K$. The last assertion follows.
\end{proof}

The preceding lemma explains why no assumption concerning a product decomposition of the measure is required. We now translate the boundary identities into operator relations and establish the minimality of the distinguished unitary extension.
\begin{prop}\label{extension}
	The tuple $(U_1,\ldots,U_{n+1},V_1,\ldots,V_n)$ is a commuting normal extension of $(S_1,\ldots,S_{n+1},T_1,\ldots,T_n)$. The operator $U$ is unitary and $S$ is an isometry. Moreover,
	\begin{equation}\label{normal-reflection}
		U_j=V_{n+1-j}^*U,\qquad V_j=U_{n+1-j}^*U\quad(1\leq j\leq n),
	\end{equation}
	and
	\begin{equation}\label{hardy-reflection}
		S_j=T_{n+1-j}^*S,\qquad T_j=S_{n+1-j}^*S\quad(1\leq j\leq n).
	\end{equation}
	Finally, $U$ is the minimal unitary extension of $S$; explicitly,
	\begin{equation}\label{minimal}
		\mathcal K=\overline{\bigcup_{m\geq0}U^{*m} \mathcal{H}}.
	\end{equation}
\end{prop}
\begin{proof}
	All multiplication operators on $\mathcal K$ commute, and $M_g^*=M_{\overline g}$ for every bounded measurable $g$. Hence each coordinate multiplier is normal. The invariance of $\mathcal H$ established above proves the extension assertion. Since $|t|=1$ on $K$, we have $U^*U=UU^*=I$. For $h\in \mathcal H$, $\|Sh\|=\|Uh\|=\|h\|$, proving that $S$ is an isometry.
	
	The identities \eqref{normal-reflection} follow by multiplying the pointwise reflection identities in \eqref{boundary-data}. For any coordinate multiplier $W$ leaving $\mathcal H$ invariant, $(W|_{\mathcal H})^*=P_{\mathcal H} W^*|_{\mathcal H}$. Since $U\mathcal H\subseteq \mathcal H$, compression of \eqref{normal-reflection} gives, for $h\in\mathcal H$,
	\[
	S_jh=P_{\mathcal H} V_{n+1-j}^*Uh=T_{n+1-j}^*Sh.
	\]
	The second identity in \eqref{hardy-reflection} follows by interchanging the roles of the two coordinate families.
	
	To establish minimality, note that $U^{*m}\mathcal H\subseteq U^{*(m+1)}\mathcal H$, because $U^{*m}h=U^{*(m+1)}Uh$ and $Uh\in\mathcal H$. Thus the union in \eqref{minimal} is a linear subspace. By Lemma~\ref{laurent}, it contains $\mathscr R$, a dense subspace of $\mathcal K$. This proves \eqref{minimal}. Any reducing subspace for $U$ containing $\mathcal H$ must contain every $U^{*m}\mathcal H$ and hence equals $\mathcal K$, which is precisely minimality.
\end{proof}

The proposition also identifies the joint normal extension as minimal: a common reducing subspace containing $\mathcal H$ must reduce $U$, and therefore must be all of $\mathcal K$. Notice that minimality of the unitary extension does not require $S$ to be a pure isometry. No assertion about purity is needed in the arguments below.

\section{A Brown--Halmos characterization}
For the classical Hardy space on the unit circle, the Brown--Halmos theorem characterizes Toeplitz operators by invariance under conjugation by the unilateral shift. In the present setting, the distinguished-coordinate isometry gives an analogous invariance relation. However, the boundary space carries several coordinate multipliers, and commutation with the distinguished unitary alone does not in general force an operator to be a scalar multiplication operator. The reflection identities provide the additional relations needed to recover commutation with the entire coordinate tuple.

For $\varphi\in L^\infty(K,\mu)$, define the Toeplitz operator with symbol $\varphi$ by
\[
\mathcal T_\varphi=P_{\mathcal H} M_\varphi|_{\mathcal H}.
\]
Clearly $\|\mathcal T_\varphi\|\leq\|\varphi\|_\infty$. Our aim is to obtain an intrinsic characterization of these operators and to prove that the symbol map is isometric and injective.

We first isolate the lifting principle associated with the distinguished isometry. The following lemma is stated in an abstract form to emphasize that its proof uses only the minimal unitary extension and not the particular realization of the Hardy space.
\begin{lem}\label{lifting}
	Let $S$ be an isometry on a Hilbert space $\mathcal H$ and $U$ its minimal unitary extension on $\mathcal  K$. If $A\in\mathcal B(\mathcal H)$ satisfies $S^*AS=A$, then there exists a unique $B\in\mathcal B(\mathcal K)$ such that
	\[
	BU=UB,\qquad P_{\mathcal H} B|_{\mathcal H}=A.
	\]
	Moreover, $\|B\|=\|A\|$.
\end{lem}
\begin{proof}
	Put $\mathcal K_0=\bigcup_{m\geq0}U^{*m}\mathcal H$. This is a dense linear subspace, and any finite collection of its vectors admits representations with a common index $m$. Iterating $S^*AS=A$ gives $S^{*r}AS^r=A$ for every integer $r\geq0$.
	For $f=U^{*m}h$ and $g=U^{*m}k$ in $\mathcal K_0$, define
	\begin{equation}\label{form}
		b(f,g)=\langle Ah,k\rangle.
	\end{equation}
	If a larger common index $m+r$ is used, the corresponding vectors in $\mathcal H$ are $S^rh$ and $S^rk$. The value of the form is unchanged because
	\[
	\langle AS^rh,S^rk\rangle=\langle S^{*r}AS^rh,k\rangle=\langle Ah,k\rangle.
	\]
	Any two choices of common index can be compared by passing to their maximum. For a fixed index the representations are unique by unitarity. Thus $b$ is well-defined; using a common index for finite sums also proves sesquilinearity. Furthermore,
	\[
	|b(f,g)|\leq\|A\|\|h\|\|k\|=\|A\|\|f\|\|g\|.
	\]
	The form extends uniquely to a bounded sesquilinear form on $\mathcal K$. By the Hilbert space representation theorem there is a unique bounded operator $B$ such that $b(f,g)=\langle Bf,g\rangle$, with $\|B\|\leq\|A\|$. Taking $m=0$ in \eqref{form} proves $P_{\mathcal H} B|_{\mathcal H}=A$, and hence the reverse norm inequality.
	
	For $f,g\in \mathcal K_0$, using the index $m+1$ for $U^*f,U^*g$ gives $b(U^*f,U^*g)=b(f,g)$. By density, $UBU^*=B$, or equivalently $BU=UB$. If $C$ is another operator commuting with $U$ and compressing to $A$, then it commutes with $U^*$ as well, so
	\[
	\langle CU^{*m}h,U^{*m}k\rangle=\langle Ch,k\rangle=\langle Ah,k\rangle.
	\]
	These matrix elements determine $C$ on a dense subspace, giving $C=B$.
\end{proof}

In particular, compression is an isometric bijection from the commutant of $U$ onto the space of operators satisfying the first Brown--Halmos relation. To exploit the remaining coordinate identities, we record the following consequence of minimality.
\begin{lem}\label{determination}
	Suppose $D_1,D_2\in\mathcal B(\mathcal K)$ commute with $U$ and satisfy $P_\mathcal H D_1|_{\mathcal H}=P_{\mathcal H} D_2|_{\mathcal H}$. Then $D_1=D_2$.
\end{lem}
\begin{proof}
	Set $D=D_1-D_2$. For $h,k\in\mathcal H$ and $m\geq0$, commutation with the unitary $U$ gives
	\[
	\langle DU^{*m}h,U^{*m}k\rangle=\langle Dh,k\rangle=0.
	\]
	By the increasing-union property and \eqref{minimal}, these identities imply $D=0$.
\end{proof}

The final ingredient concerns the identification of the commutant of the full coordinate tuple. Although this identification also follows from the maximal abelianness of the multiplication von Neumann algebra, a direct proof is useful here because it explicitly explains the role of the boundary measure.
\begin{lem}\label{multiplication}
	If $B\in\mathcal B(L^2(K,\mu))$ commutes with every coordinate multiplier and its adjoint, then $B=M_\varphi$ for a unique $\varphi\in L^\infty(K,\mu)$.
\end{lem}
\begin{proof}
	By Stone--Weierstrass and uniform approximation, $B$ commutes with $M_f$ for every $f\in C(K)$. For each Borel set $E\subseteq K$, regularity of the finite Borel measure gives continuous functions $f_k$ with $0\leq f_k\leq1$ and $f_k\to\mathbf1_E$ in $L^2$. Passing to a subsequence gives convergence almost everywhere. Dominated convergence applied to $|h|^2$ for $h\in L^2$ shows that $M_{f_k}\to M_{\mathbf1_E}$ strongly along this subsequence. Hence $B$ commutes with every $M_{\mathbf1_E}$.
	Since $\mu$ is finite, $1\in L^2(K,\mu)$. Set $\varphi=B1$. For every Borel set $E$,
	\[
	B\mathbf1_E=\mathbf1_E\varphi,\qquad
	\int_E|\varphi|^2\,d\mu\leq\|B\|^2\mu(E).
	\]
	Taking $E=\{ |\varphi|>\|B\|+\varepsilon\}$ (up to a null set) shows that $\|\varphi\|_\infty\leq\|B\|$. By linearity, $B$ agrees with $M_\varphi$ on simple functions and hence, by density, on all of $L^2$. Uniqueness follows by applying both multiplication operators to $1$.
\end{proof}

We are now in a position to establish the main result of this section. The first relation in the theorem produces a unique norm-preserving lift, while the remaining relations encode the reflection structure of the distinguished boundary. The key point is that the latter identities, initially imposed only on the Hardy space, become commutation relations on the full boundary space.
\begin{thm}\label{BH}
	For $A\in\mathcal B(\mathcal H)$, the following conditions are equivalent:
	\begin{enumerate}
		\item There exists $\varphi\in L^\infty(K,\mu)$ such that $A=\mathcal T_\varphi$.
		\item The operator $A$ satisfies
		\begin{align}
			S^*AS&=A,\label{bh1}\\
			S_j^*AS&=AT_{n+1-j},\label{bh2}\\
			T_j^*AS&=AS_{n+1-j},\label{bh3}
		\end{align}
		for $1\leq j\leq n$ in the last two identities.
	\end{enumerate}
	Moreover, the symbol $\varphi$ is unique up to equality $\mu$-almost everywhere, and $\|\mathcal T_\varphi\|=\|\varphi\|_\infty$.
\end{thm}
\begin{proof}
	$(1)\Rightarrow(2)$. Suppose $A=P_{\mathcal H} M_\varphi|_\mathcal H$ and put $B=M_\varphi$. Since multiplication operators commute and $U$ is unitary, $U^*BU=B$. For $h,k\in\mathcal H$ we obtain
	\[
	\langle S^*ASh,k\rangle=\langle BUh,Uk\rangle=\langle Bh,k\rangle=\langle Ah,k\rangle.
	\]
	Using \eqref{normal-reflection}, we have $U_j^*U=V_{n+1-j}$ and $V_j^*U=U_{n+1-j}$. Consequently,
	\begin{align*}
		\langle S_j^*ASh,k\rangle
		&=\langle BUh,U_jk\rangle\\
		&=\langle BU_j^*Uh,k\rangle\\
		&=\langle BV_{n+1-j}h,k\rangle
		=\langle AT_{n+1-j}h,k\rangle.
	\end{align*}
	Here the last equality uses invariance of $\mathcal H$ under $V_{n+1-j}$. Interchanging $U_j$ and $V_j$ in the same calculation gives
	\[
	\langle T_j^*ASh,k\rangle=\langle AS_{n+1-j}h,k\rangle.
	\]
	Since $h,k$ are arbitrary, all three relations follow.
	
	\medskip\noindent
	$(2)\Rightarrow(1)$. Assume \eqref{bh1}--\eqref{bh3}. By Proposition~\ref{extension} and Lemma~\ref{lifting}, there is a unique operator $B$ on $\mathcal K$ commuting with $U$ and compressing to $A$, with $\|B\|=\|A\|$.
	
	Fix $1\leq j\leq n$. For $h,k\in \mathcal H$, relation \eqref{bh2} gives
	\begin{align*}
		\langle U_j^*BUh,k\rangle
		&=\langle BUh,U_jk\rangle
		=\langle ASh,S_jk\rangle\\
		&=\langle AT_{n+1-j}h,k\rangle
		=\langle BV_{n+1-j}h,k\rangle.
	\end{align*}
	Both $U_j^*BU$ and $BV_{n+1-j}$ commute with $U$: this follows from the commutation of the multiplication operators and their adjoints with $U$, together with $BU=UB$. Their compressions to $\mathcal H$ coincide by the preceding calculation. Lemma~\ref{determination} therefore yields
	\[
	U_j^*BU=BV_{n+1-j}=BU_j^*U.
	\]
	Multiplying on the right by $U^*$ gives $U_j^*B=BU_j^*$.
	
	Similarly, relation \eqref{bh3} gives, for $h,k\in \mathcal H$,
	\begin{align*}
		\langle V_j^*BUh,k\rangle
		&=\langle ASh,T_jk\rangle\\
		&=\langle AS_{n+1-j}h,k\rangle
		=\langle BU_{n+1-j}h,k\rangle.
	\end{align*}
	Applying Lemma~\ref{determination} once again gives
	\[
	V_j^*BU=BU_{n+1-j}=BV_j^*U,
	\]
	and hence $V_j^*B=BV_j^*$. Since $U_j^*$ and $V_j^*$ are normal, Fuglede's theorem implies that $B$ also commutes with $U_j$ and $V_j$. Furthermore, $B$ commutes with $U$ and $U^*$. Thus $B$ commutes with every coordinate multiplier and its adjoint.
	By Lemma~\ref{multiplication}, there exists a unique $\varphi\in L^\infty(K,\mu)$ such that $B=M_\varphi$. Compressing to $\mathcal H$ gives $A=\mathcal T_\varphi$.
	
	Finally, if $A=\mathcal T_\varphi$, the multiplication operator $M_\varphi$ is a lift commuting with $U$. By uniqueness in Lemma~\ref{lifting}, it is the norm-preserving lift of $A$. Consequently,
	\[
	\|\mathcal T_\varphi\|=\|M_\varphi\|=\|\varphi\|_\infty.
	\]
	If $\mathcal T_\varphi=\mathcal T_\psi$, uniqueness of the lift gives $M_\varphi=M_\psi$; applying this identity to $1$ yields $\varphi=\psi$ almost everywhere.
\end{proof}

The theorem shows that the boundary reflection relations are not merely identities satisfied by coordinate multiplication operators. They determine the entire space of Toeplitz operators through linear equations involving only the restricted coordinate tuple. In particular, the norm of a Toeplitz operator recovers the essential supremum of its symbol, even when the boundary measure is not invariant under rotations.

The following consequence makes explicit the functional-analytic structure of the class just characterized. It is useful when considering limits of Toeplitz operators and the distinction between analytic and general measurable symbols.
\begin{cor}\label{structure}
	The map $\varphi \mapsto \mathcal T_\varphi$ is a unital, adjoint-preserving linear isometry onto a weak-operator closed linear subspace of $\mathcal B(\mathcal H)$. If $\varphi$ belongs to the uniform closure of coordinate polynomials on $K$, then $\mathcal T_\varphi=M_\varphi|_{\mathcal H}$.
\end{cor}
\begin{proof}
	Linearity, preservation of the identity and $\mathcal T_\varphi^*=\mathcal T_{\overline\varphi}$ follow from compression. The norm assertion is Theorem~\ref{BH}. Each of \eqref{bh1}--\eqref{bh3} is a linear equation involving multiplication on either side by fixed bounded operators. Such operations are continuous in the weak operator topology, so their common solution space is weak-operator closed. Finally, if polynomials $p_k$ converge uniformly to $\varphi$ on $K$, then $M_{p_k}\to M_\varphi$ in operator norm. Each $M_{p_k}$ leaves $\mathcal H$ invariant; hence so does $M_\varphi$, proving the last assertion.
\end{proof}

We emphasize that the symbol map need not be multiplicative on all of $L^\infty(K,\mu)$; compression does not in general preserve products. The characterization above concerns the linear space of Toeplitz operators, not an assertion that this space is an algebra. The proof rests on the minimality of the distinguished unitary extension and the algebraic reflection structure of $K$, rather than on a Fourier decomposition associated with a particular boundary measure.

Throughout, $n\geq1$. We use the distinguished-boundary characterization, analytic-disc construction and Brown--Halmos theorem established in the preceding sections of the manuscript. In particular, writing $t=x_{n+1}$ and $K=bG_{1,n}$, we have the homeomorphism
\[
\tau(y,\eta)=(\eta\bar y_n,\ldots,\eta\bar y_1,\eta,y_1,\ldots,y_n),\qquad (y,\eta)\in\Gamma_n\times\T.
\]

\section{Product measures and Fourier decomposition}
The preceding characterization of Toeplitz operators applies to arbitrary finite positive boundary measures of full support. Such generality, however, does not by itself determine the Wold decomposition of the distinguished-coordinate isometry. In this section we select a product measure adapted to the parametrization of the distinguished boundary. This choice separates the circle variable from the symmetrized-polydisc variables and makes it possible to describe the Hardy space in terms of an increasing sequence of coefficient spaces. The resulting description also identifies the wandering subspace and gives a direct application to compact Toeplitz operators.
Let $\nu$ denote normalized $2n$-dimensional Lebesgue measure on $\G_n$, regarded as a measure on $\Gamma_n$, and let $m$ denote normalized Haar measure on $\T$. Set $\mu=\tau_*(\nu\otimes m)$. Since $\G_n$ is open and dense in $\Gamma_n$, every relatively open nonempty subset of $\Gamma_n$ has positive $\nu$-measure. Hence $\mu$ has full support on $K$. Pullback by $\tau$ identifies $L^2(K,\mu)$ unitarily with $L^2(\Gamma_n\times\T,\nu\otimes m)$. Under this identification the coordinate functions become
\[
x_j=\eta\overline{y_{n+1-j}}\ (1\leq j\leq n),\qquad t=\eta.
\]
We retain the notation $\mathcal H$ for the closure of coordinate polynomials and $S$ for multiplication by $t$ restricted to $\mathcal H$.
For $k\geq0$, define
\[
\mathcal P_k=\overline{\operatorname{span}\{y^\alpha\bar y^\beta: \alpha,\beta\in\mathbb N_0^n,\ |\beta|\leq k\}}^{L^2(\nu)},\qquad \mathcal P_{-1}=\{0\}.
\]
Here $|\beta|=\sum_j\beta_j$. The restriction on the antiholomorphic degree is dictated by the boundary reflection relations: each conjugate base coordinate is accompanied by one power of the circle variable. The following lemma records the precise algebraic mechanism underlying the Fourier decomposition.
\begin{lem}\label{monomials}
	The pullbacks of coordinate polynomials are exactly the finite linear combinations of functions $\eta^k y^\alpha\bar y^\beta$ with $k\geq |\beta|$. Moreover, $\mathcal P_k\subseteq\mathcal P_{k+1}$ and $\overline{\bigcup_{k\geq0}\mathcal P_k}=L^2(\nu)$.
\end{lem}
\begin{proof}
	A coordinate monomial $t^r\prod_{j=1}^n x_j^{\gamma_j}y^\alpha$ pulls back to $\eta^{r+|\gamma|}y^\alpha\prod_j\bar y_{n+1-j}^{\gamma_j}$. Conversely, if $k\geq|\beta|$, then $\eta^k y^\alpha\bar y^\beta$ is the pullback of
	\[
	t^{k-|\beta|}y^\alpha\prod_{j=1}^n x_{n+1-j}^{\beta_j}.
	\]
	The inclusions follow from the definition. The union contains every polynomial in $y$ and $\bar y$. These polynomials form a unital self-adjoint algebra separating points of the compact set $\Gamma_n$. By Stone--Weierstrass they are uniformly dense in $C(\Gamma_n)$, which is dense in $L^2(\nu)$ by regularity of the finite measure. This proves the assertion.
\end{proof}
The preceding lemma shows that the coefficient spaces are not independent of the Fourier index. Rather, increasing the Fourier index permits additional antiholomorphic factors. The Hardy space is consequently a graded subspace of the ambient product $L^2$ space, and multiplication by the distinguished coordinate acts through the natural inclusions between successive grades.
\begin{thm}\label{fourier}
	Under the product-coordinate identification,
	\begin{align*}
		\mathcal H&=\bigoplus_{k\geq0}\eta^k\mathcal P_k,\\
		\mathcal H\ominus S\mathcal H&=\bigoplus_{k\geq0}\eta^k(\mathcal P_k\ominus\mathcal P_{k-1}).
	\end{align*}
	The isometry $S$ is pure and has countably infinite multiplicity.
\end{thm}
\begin{proof}
	For $a,b\in L^2(\nu)$ and integers $k,l$, Fubini's theorem gives
	\[
	\langle\eta^ka,\eta^lb\rangle=\langle a,b\rangle_{L^2(\nu)}\int_{\T}\eta^{k-l}\,dm(\eta).
	\]
	The last integral equals zero unless $k=l$, in which case it equals one. Thus the indicated Fourier subspaces are mutually orthogonal and each map $a\mapsto\eta^ka$ is isometric. Lemma~\ref{monomials} and closure of the polynomial span now give the first decomposition. Equivalently, a vector belongs to $\mathcal H$ precisely when its negative Fourier coefficients vanish, its $k$th coefficient belongs to $\mathcal P_k$ for $k\geq0$, and the squared norms of its coefficients are summable.
	Since $S$ is multiplication by $\eta$, it follows that
	\[
	S\mathcal H=\bigoplus_{k\geq1}\eta^k\mathcal P_{k-1}.
	\]
	The range is closed because $S$ is isometric. Taking orthogonal complements grade by grade yields the second decomposition, including the zeroth grade $\mathcal P_0$.
	For every integer $r\geq0$, the same argument gives
	\[
	S^r\mathcal H=\bigoplus_{k\geq r}\eta^k\mathcal P_{k-r}.
	\]
	A vector in $\bigcap_{r\geq0}S^r\mathcal H$ must therefore have every Fourier coefficient equal to zero. Hence this intersection is trivial, which is the purity criterion for an isometry. By the Wold decomposition, $S$ is unitarily equivalent to multiplication by the independent disc variable on $H^2(\D,\mathcal W)$, where $\mathcal W=\mathcal H\ominus S\mathcal H$.
	
	Finally, $\mathcal P_0\subseteq\mathcal W$ contains the linearly independent functions $1,y_1,y_1^2,\ldots$. Indeed, a polynomial relation among them in $L^2(\nu)$ would vanish on the open set $\G_n$ by continuity and full support, and hence would be the zero polynomial. Thus $\mathcal W$ is infinite dimensional. Separability of $L^2(\nu\otimes m)$ gives countably infinite multiplicity.
\end{proof}
The decomposition identifies the shift multiplicity without requiring an explicit orthonormal basis of any coefficient space. It also shows that the backward translates of $\mathcal H$ under multiplication by $\bar\eta$ exhaust the ambient space after taking closure, consistently with the minimal unitary extension established earlier.
We next apply purity to the Toeplitz operators characterized by the Brown--Halmos relations. The first of those relations alone is sufficient to rule out nonzero compact operators in the present model.
\begin{cor}\label{compact}
	If $A\in\mathcal B(\mathcal H)$ is compact and $S^*AS=A$, then $A=0$. In particular, the only compact Toeplitz operator for the product measure is zero, and its symbol vanishes almost everywhere.
\end{cor}
\begin{proof}
	Iteration gives $A=S^{*r}AS^r$ for every $r\geq0$. For $h,k\in\mathcal H$, the Fourier support of $S^rh$ is contained in the grades at least $r$. If $E_{\geq r}$ denotes the projection onto these grades, then
	\[
	|\langle S^rh,k\rangle|\leq\|h\|\,\|E_{\geq r}k\|\longrightarrow0.
	\]
	Thus $S^rh$ converges weakly to zero. A compact operator sends a bounded weakly null sequence to a norm-null sequence, so $\|AS^rh\|\to0$. Since $\|S^{*r}\|\leq1$,
	\[
	\|Ah\|=\|S^{*r}AS^rh\|\leq\|AS^rh\|\longrightarrow0.
	\]
	Hence $A=0$. For a Toeplitz operator the Brown--Halmos theorem gives the required invariance and uniqueness of the symbol, proving the final assertion.
\end{proof}
\section{Boundary moment matrices and Szeg\"{o} kernels}
The construction of $\mathcal H$ as a closed subspace of a boundary $L^2$ space does not immediately identify its elements with holomorphic functions on the interior. To obtain such an identification, one must establish boundedness of interior point evaluations and show that these evaluations separate the vectors of $\mathcal H$. We address both questions for the product measure. The torus symmetries provide finite-dimensional polynomial blocks, while the attached analytic discs yield the local evaluation estimates necessary for a faithful holomorphic realization.

The torus action $L_{\alpha,\beta}$ acts on coordinates by $x_j\mapsto\alpha\beta^{j-1}x_j$ and $y_l\mapsto\beta^ly_l$. Under $\tau$, this corresponds to $(y_l,\eta)\mapsto(\beta^ly_l,\alpha\beta^n\eta)$. The base transformation preserves $\G_n$ because it is induced by simultaneous rotation of the elementary symmetric parameters. Its real Jacobian has modulus one, so it preserves $\nu$. Haar measure is rotation invariant; consequently $\mu$ is invariant under the entire torus action.

Assign weights $(1,j-1)$ to $x_j$ and $(0,l)$ to $y_l$. A monomial has weight equal to the sum of the weights of its factors, counted with multiplicity. For $q\in\mathbb N_0^2$, let $M_q$ be the column of distinct monomials of weight $q$, in any fixed order, and let $\mathcal E_q$ be their span in $\mathcal H$. Empty blocks are omitted. Define
\[
C_q=\int_K\overline{M_q}M_q^T\,d\mu.
\]
The following lemma justifies the use of inverse moment matrices and the decomposition of the kernel into weight blocks.
\begin{lem}\label{weights}
	Every $\mathcal E_q$ is finite dimensional, $C_q$ is positive definite, and $\mathcal H=\bigoplus_q\mathcal E_q$.
\end{lem}
\begin{proof}
	Every coordinate has nonnegative weight whose two entries sum to at least one. Hence the total degree of a monomial of weight $q=(q_1,q_2)$ is at most $q_1+q_2$, so there are only finitely many such monomials. For a coefficient column $a$, we have
	\[
	a^*C_qa=\int_K|M_q^Ta|^2\,d\mu.
	\]
	If this vanishes, the polynomial $M_q^Ta$ vanishes on $K$ by continuity and full support. Since $K$ is a closed boundary for the polynomial algebra, it vanishes on $G_{1,n}$. The identity theorem for polynomials on an open subset of $\mathbb C^{2n+1}$ then gives $a=0$. Thus $C_q$ is positive definite.
	
	For $p\in\mathcal E_q$ and $h\in\mathcal E_{q'}$, invariance of $\mu$ implies
	\[
	\langle p,h\rangle=\alpha^{q_1-q'_1}\beta^{q_2-q'_2}\langle p,h\rangle
	\]
	for every $(\alpha,\beta)\in\T^2$. Distinct characters can be separated by a choice of torus parameter, so the inner product vanishes when $q\ne q'$. Every polynomial is a finite sum of weight components, and polynomials are dense by definition. The orthogonal decomposition follows.
\end{proof}
The finite-dimensional Gram matrices encode the inner products of the monomials. Their inverses therefore determine the reproducing kernels of the individual weight spaces. Before proving the required evaluation estimates, we formulate a general criterion for assembling these finite-dimensional kernels into a kernel on the domain.
\begin{prop}\label{moment-kernel}
	For $Z\in G_{1,n}$ put
	\[
	D(Z)=\sum_q M_q(Z)^TC_q^{-1}\overline{M_q(Z)}\in[0,\infty].
	\]
	Evaluation at $Z$ extends boundedly from polynomials to $\mathcal H$ if and only if $D(Z)<\infty$, in which case its squared norm is $D(Z)$. If $D$ is locally bounded, the evaluation map realizes $\mathcal H$ as holomorphic functions, with the quotient norm if its kernel is nontrivial. The resulting reproducing kernel is
	\[
	\mathbb S(Z,W)=\sum_q M_q(Z)^TC_q^{-1}\overline{M_q(W)},
	\]
	and the series converges locally uniformly on $G_{1,n}\times G_{1,n}$.
\end{prop}
\begin{proof}
	The coefficient norm in $\mathcal E_q$ is $a^*C_qa$. Taking the columns of $C_q^{-1/2}$ as coefficient vectors gives an orthonormal basis of this space. Consequently its kernel is $M_q(Z)^TC_q^{-1}\overline{M_q(W)}$. By Lemma~\ref{weights}, the union of these bases is a complete orthonormal polynomial system $(e_j)_{j\geq1}$. Thus $D(Z)=\sum_j|e_j(Z)|^2$.
	On a finite span, the squared norm of evaluation is the corresponding partial sum of $|e_j(Z)|^2$, by Cauchy--Schwarz with equality for coefficients proportional to $\overline{e_j(Z)}$. Taking the supremum over finite spans proves the criterion and the norm formula.
	
	Suppose now that $D$ is locally bounded. For $h=\sum_j a_je_j\in\mathcal H$, and any compact $L\subset G_{1,n}$,
	\[
	\sup_{Z\in L}\left|\sum_{j=N}^{M}a_je_j(Z)\right|
	\leq (\sup_L D)^{1/2}\left(\sum_{j=N}^{M}|a_j|^2\right)^{1/2}.
	\]
	The expansions therefore converge uniformly on compact subsets to holomorphic functions. Denote this realization map by $J$ and write $k_Z=\sum_j\overline{e_j(Z)}e_j$. With inner products linear in the first variable, $Jh(Z)=\langle h,k_Z\rangle$.
	For completeness, the map $Z\mapsto k_Z$ is norm continuous. Indeed, on a small closed polydisc about any interior point, the functions $Jh$ with $\|h\|\leq1$ are uniformly bounded by the local bound for $D^{1/2}$. Cauchy's estimates on a smaller polydisc give a uniform bound for their first derivatives. Taking the supremum of $|Jh(Z)-Jh(W)|$ over the unit ball yields norm continuity of $k_Z$. Hence $\{k_Z:Z\in L\}$ is compact for compact $L$. The orthogonal projections onto the tails of the basis converge strongly to zero and have norm at most one, so they converge uniformly on this compact set (by a finite net argument). Cauchy--Schwarz then gives uniform convergence of the kernel series on products of compact subsets.
	The kernel of $J$ is the closed subspace orthogonal to all $k_Z$. Identifying the quotient with its orthogonal complement makes the image a Hilbert space, and $k_W$ realizes as the stated reproducing kernel. This proves the assertion without presupposing injectivity of $J$.
\end{proof}
The remaining issue is to establish the local bound for $D$. A single attached disc controls a polynomial by its values on a boundary curve, but that curve need not carry positive product measure. We overcome this obstruction by averaging the disc inequality over a small interior polydisc. The averaging in the base coordinates produces a measure absolutely continuous with respect to the chosen product boundary measure, with a uniformly bounded density.

We first record a measure-theoretic fact needed when enlarging the image of the base-coordinate integration.
\begin{lem}\label{null}
	The set $\Gamma_n\setminus\G_n$ has $2n$-dimensional Lebesgue measure zero.
\end{lem}
\begin{proof}
	Every point of $\Gamma_n$ is the image of a point of $\overline\D^n$ under the elementary symmetric map $\pi_n$. If the image is not in $\G_n$, no preimage belongs to $\D^n$. Hence the difference is contained in $\pi_n(\partial(\D^n))$. The boundary of the polydisc is the union of $n$ sets with one coordinate on $\T$ and the remaining coordinates in $\overline\D$. Each has zero $2n$-dimensional Lebesgue measure by Fubini. The polynomial map $\pi_n$ is Lipschitz on the closed polydisc, since its derivative is bounded there and the polydisc is convex. Lipschitz maps in equal real dimensions preserve null sets. This proves the claim.
\end{proof}
We now establish the evaluation estimate, including the precise uniform constant. The proof uses only the previously constructed analytic discs, the mean-value inequality and the product structure of the measure.
\begin{thm}\label{eval}
	For every compact $L\subset G_{1,n}$ there exists $C_L>0$ such that every coordinate polynomial $p$ satisfies
	\[
	\sup_{Z\in L}|p(Z)|^2\leq C_L\int_K|p|^2\,d\mu.
	\]
	The holomorphic realization of $\mathcal H$ is faithful, and its Szeg\"{o} kernel is the locally uniformly convergent series in Proposition~\ref{moment-kernel}.
\end{thm}
\begin{proof}
	Write $Z=(u,t,y)$ with $u=(x_1,\ldots,x_n)$ and $t=x_{n+1}$. Replacing the parameter of the attached analytic disc of Theorem~\ref{discs} by $(-1)^n\lambda$ gives the coordinates
	\[
	t_\lambda=\frac{t+\lambda}{1+\lambda\bar t},\qquad
	(y_\lambda)_j=\frac{y_j+\lambda\overline{u_{n+1-j}}}{1+\lambda\bar t}.
	\]
	For $\lambda\in\T$ the boundary reflection relations imply $f_Z(\lambda)=\tau(y_\lambda,t_\lambda)$. The subharmonic mean-value inequality applied to $p\circ f_Z$ gives
	\begin{equation}\label{discmean}
		|p(Z)|^2\leq\int_{\T}|p(\tau(y_\lambda,t_\lambda))|^2\,dm(\lambda).
	\end{equation}
	Choose $r>0$ sufficiently small that the closed coordinate polydiscs of radius $r$ centered at points of $L$ have their union contained in $G_{1,n}$. This union is compact, so $|t|\leq r_0<1$ throughout it by the highest-coordinate estimate. For a fixed center $Z_0\in L$, denote the corresponding product of discs by $B_u\times B_t\times B_y$. Write $d\sigma_u,d\sigma_t,d\sigma_y$ for normalized volume on the respective factors. Repeated application of the one-variable subharmonic mean-value inequality, followed by \eqref{discmean}, gives
	\begin{equation}\label{average}
		|p(Z_0)|^2\leq\int_{B_u\times B_t\times B_y}\int_{\T}|p(\tau(y_\lambda,t_\lambda))|^2\,dm(\lambda)\,d\sigma_y\,d\sigma_t\,d\sigma_u.
	\end{equation}
	All integrands are nonnegative and measurable, so Tonelli's theorem permits the changes in integration order below.
	For fixed $u,t$, substitute $\eta=(t+\lambda)/(1+\lambda\bar t)$. The inverse map is $\lambda=(\eta-t)/(1-\bar t\eta)$. The derivative of this inverse has modulus $(1-|t|^2)/|1-\bar t\eta|^2$ on the circle. Thus the pushforward of Haar measure has density bounded by
	\[
	\frac{1+|t|}{1-|t|}\leq\frac{1+r_0}{1-r_0}.
	\]
	For fixed $u,t,\eta$, the parameter $\lambda$ is fixed. Make the affine change of base variables
	\[
	v_j=\frac{y_j+\lambda\overline{u_{n+1-j}}}{1+\lambda\bar t},\qquad 1\leq j\leq n.
	\]
	The inverse is $y_j=(1+\lambda\bar t)v_j-\lambda\overline{u_{n+1-j}}$, whose complex Jacobian determinant is $(1+\lambda\bar t)^n$. Its real Jacobian is therefore $|1+\lambda\bar t|^{2n}\leq(1+r_0)^{2n}$. The image of $B_y$ lies in $\Gamma_n$ because the attached disc has boundary in $K$. By Lemma~\ref{null}, enlarging this image to $\G_n$ changes the upper bound only by a null set. Writing $dV$ for ordinary Lebesgue measure, we obtain
	\begin{align*}
		\int_{B_y}|p(\tau(y_\lambda,\eta))|^2\,d\sigma_y
		&\leq\frac{(1+r_0)^{2n}}{(\pi r^2)^n}\int_{\G_n}|p(\tau(v,\eta))|^2\,dV(v).
	\end{align*}
	Combining this estimate with the Haar density bound in \eqref{average}, and observing that the remaining $u,t$ integrations are against probability measures, gives
	\[
	|p(Z_0)|^2\leq \frac{\operatorname{Vol}(\G_n)}{(\pi r^2)^n}\frac{(1+r_0)^{2n+1}}{1-r_0}\int_K|p|^2\,d\mu.
	\]
	The constant is independent of $Z_0\in L$. Proposition~\ref{moment-kernel} now yields a holomorphic realization $J$ and the kernel expansion.
	
	It remains to prove that $J$ is injective. For $g=(\alpha,\beta)\in\T^2$, let $R_gh=h\circ L_{\alpha,\beta}$ on boundary polynomials. Invariance of the measure extends this to a unitary operator on $\mathcal H$. The representation is strongly continuous: this holds on polynomials by their finite character expansions and extends by density and unitarity. Bounded evaluations and polynomial approximation give
	\[
	J(R_gh)(Z)=Jh(L_{\alpha,\beta}Z),\qquad Z\in G_{1,n}.
	\]
	For each weight $q$, the orthogonal projection onto $\mathcal E_q$ is the strong integral
	\[
	E_qh=\int_{\T^2}\bar\alpha^{q_1}\bar\beta^{q_2}R_gh\,dm(\alpha)dm(\beta).
	\]
	Indeed, this formula holds on each polynomial weight space by orthogonality of characters, and extends by density. If $Jh=0$, then applying bounded evaluation to this integral shows $J(E_qh)=0$ for every $q$. But $E_qh$ is represented by a polynomial, and a polynomial vanishing on the open domain is identically zero. Hence $E_qh=0$ for every $q$. Completeness of the orthogonal decomposition gives $h=0$. Thus the realization is faithful and no quotient is required.
\end{proof}
The evaluation theorem identifies the abstract boundary Hardy space with a Hilbert space of holomorphic functions on $G_{1,n}$. In particular, the norm of evaluation at $Z$ is $\mathbb S(Z,Z)^{1/2}$. The moment matrices provide a finite-dimensional description of each homogeneous contribution to this kernel, although their entries need not have a closed form for general $n$.

The torus decomposition also yields useful normalization and covariance properties of the kernel. These follow directly from the moment formula and require no further evaluation estimates.
\begin{cor}\label{covariance}
	For $Z,W\in G_{1,n}$ and $(\alpha,\beta)\in\T^2$,
	\[
	\mathbb S(L_{\alpha,\beta}Z,L_{\alpha,\beta}W)=\mathbb S(Z,W),\qquad \mathbb S(Z,0)=1.
	\]
	Moreover, $\mathbb S(Z,Z)\geq1$.
\end{cor}
\begin{proof}
	Every monomial in $M_q$ transforms by the same character $\alpha^{q_1}\beta^{q_2}$. The two character factors cancel in each kernel summand, proving covariance. The only monomial of weight $(0,0)$ is the constant one, and its Gram matrix is $[1]$ because $\mu$ is a probability measure. All other monomials vanish at the origin. This proves the normalization; nonnegativity of the remaining diagonal summands gives the inequality.
\end{proof}

\section{Transfer-function realizations and the matricial quotient}
In this and the subsequent sections, write $G=G_{1,n}$ and $K=bG_{1,n}$.
The coefficient description of $G$ makes it possible to formulate membership in terms of a scalar rational Schur function. However, the rational function alone does not determine the coefficient point: common factors of its numerator and denominator may disappear under cancellation. Consequently, a minimal realization of the reduced rational function is not sufficient for recovering the original determinant. Our purpose is to construct a realization of prescribed state dimension and prescribed characteristic polynomial, and then to show that a change of state coordinates makes the entire colligation strictly contractive. The latter step is a strict bounded-real argument which does not require observability or controllability.

For a block matrix $M=\left(\begin{smallmatrix}a&b\\c&D\end{smallmatrix}\right)$ acting on $\C\oplus\C^n$, let $\pi(M)$ denote the coefficient vector of $\det(I-M\operatorname{diag}(z,wI_n))$. The structured singular value $\mu_{1,n}(M)$ is the reciprocal of the infimum of $\max(|z|,|w|)$ over the zeros of this determinant, with the reciprocal of infinity defined to be zero.

We first isolate the algebraic part of the construction. The use of a cyclic state vector ensures that every numerator compatible with the prescribed denominator can be realized, even when the resulting system is not observable.
\begin{lem}\label{prescribed}
	Suppose $Q_y$ is zero-free on $\overline\D$. For every polynomial $P$ of degree at most $n$, there exist $D\in M_n(\C)$, $c\in\C^n$, $b\in M_{1,n}(\C)$ and $a\in\C$ such that $\rho(D)<1$, $\det(I-wD)=Q_y(w)$ and
	\[P(w)/Q_y(w)=a+wb(I-wD)^{-1}c.\]
\end{lem}
\begin{proof}
	Choose a companion matrix for $t^n-y_1t^{n-1}+\cdots+(-1)^ny_n$ and a cyclic vector $c$. Every nonzero eigenvalue $d$ of $D$ gives a zero $1/d$ of $Q_y$, so $\rho(D)<1$. Set $a=P(0)$. Consider the linear map
	\[b\longmapsto b\operatorname{adj}(I-wD)c\]
	into the space of polynomials of degree at most $n-1$. If its value is identically zero, then $b(I-wD)^{-1}c=0$ near zero. Expanding the resolvent gives $bD^kc=0$ for every $k\ge0$. Cyclicity implies $b=0$, since $c,Dc,\ldots,D^{n-1}c$ span $\C^n$. Both spaces have dimension $n$, so the map is surjective. As $P-aQ_y$ vanishes at zero, choose $b$ with image $(P-aQ_y)/w$. Dividing the resulting identity by $Q_y$ proves the assertion.
\end{proof}

The preceding lemma solves the coefficient interpolation problem but provides no bound on the norm of the colligation. The next lemma supplies the missing analytic ingredient. Its proof constructs a positive storage function by maximizing a strictly concave quadratic functional on the input space. The strict margin in the Schur norm is essential: it permits a penalty on both the state and input and yields a strict matrix inequality rather than a merely contractive one.
\begin{lem}[Strict contractive state similarity]\label{storage}
	Let $D$ be a finite dimensional matrix with $\rho(D)<1$, and suppose $f(w)=a+wb(I-wD)^{-1}c$ satisfies $\|f\|_{H^\infty}<1$. There exists a positive definite matrix $X$ such that
	\[M^*\operatorname{diag}(1,X)M\le \operatorname{diag}(1,X)-\epsilon I\]
	for some $\epsilon>0$. In particular $\operatorname{diag}(1,X^{1/2})M\operatorname{diag}(1,X^{-1/2})$ is a strict contraction.
\end{lem}
\begin{proof}
	For initial state $h$ and input $u=(u_k)_{k\ge0}\in\ell^2$, consider
	\[h_0=h,\qquad h_{k+1}=Dh_k+cu_k,\qquad v_k=bh_k+au_k.\]
	Iteration gives $h_k=D^kh+\sum_{j=0}^{k-1}D^{k-1-j}cu_j$. Stability implies $\|D^k\|\le C r^k$ for suitable $r<1$ and $C>0$ (for example by Jordan form). Hence the state sequence is $Eh+Ju$, where $E$ and $J$ are bounded by the geometric estimate and the convolution inequality on $\ell^2$. The output sequence is $Oh+Lu$ for bounded $O,L$. For zero initial state, the generating function of the output is $f$ times the generating function of the input. The identification of $\ell^2$ with $H^2(\D)$ therefore gives $\|L\|=\|f\|_\infty$.
	
	Choose $\epsilon>0$ so that $\delta=1-\|L\|^2-\epsilon(1+\|J\|^2)>0$. Define
	\[V(h)=\sup_{u\in\ell^2}\{\|Oh+Lu\|^2-\|u\|^2+\epsilon\|Eh+Ju\|^2+\epsilon\|u\|^2\}.\]
	To justify finiteness and quadratic dependence, set
	\[A_0=O^*O+\epsilon E^*E,\quad B_0=L^*O+\epsilon J^*E,\quad C_0=(1-\epsilon)I-L^*L-\epsilon J^*J.\]
	Then $C_0\ge\delta I$ and the expression under the supremum equals
	\[h^*A_0h+2\operatorname{Re}\langle u,B_0h\rangle-\langle C_0u,u\rangle,\]
	where the real part is independent of the convention for the inner product. Completing the square shows that the supremum is attained at $u=C_0^{-1}B_0h$ and equals $h^*Xh$, where $X=A_0+B_0^*C_0^{-1}B_0$. Taking zero input and retaining the initial state term gives $X\ge\epsilon I$.
	
	Fix the first input $u_0=s\in\C$. The remaining input is an arbitrary square summable sequence for the system starting at $Dh+cs$. Splitting the sum at time zero gives
	\[V(h)\ge |bh+as|^2-|s|^2+\epsilon(\|h\|^2+|s|^2)+V(Dh+cs).\]
	Substituting the quadratic formula for $V$ yields the claimed matrix inequality. Put $Y=\operatorname{diag}(1,X)$ and $M'=Y^{1/2}MY^{-1/2}$. Then $(M')^*M'\le I-\epsilon Y^{-1}\le (1-\epsilon/\|Y\|)I$. This proves strict contractivity. The transformed state matrix is similar to $D$, and the transformed transfer function is unchanged by cancellation of the similarity factors in the resolvent.
\end{proof}

We can now combine the algebraic and analytic constructions. In particular, the following result identifies the coefficient image of the ordinary matrix ball with that of the structured singular-value domain, without imposing minimality of the transfer-function representation.
\begin{thm}\label{realization}
	For $(\textbf{x},\textbf{y})\in\C^{2n+1}$ the following are equivalent:
	\begin{enumerate}\item $(\textbf{x},\textbf{y})\in G$;
		\item $Q_y$ is zero-free on $\overline\D$ and $\|P_{\textbf{x}}/Q_{\textbf{y}}\|_{H^\infty}<1$;
		\item there exists $M=\left(\begin{smallmatrix}a&b\\c&D\end{smallmatrix}\right)$ with $\|M\|<1$ such that $Q_{\textbf{y}}(w)=\det(I-wD)$ and $P_{\textbf{x}}(w)/Q_{\textbf{y}}(w)=a+wb(I-wD)^{-1}c$.
	\end{enumerate}
	Consequently $G=\pi(\{M:\|M\|<1\})=\pi(\{M:\mu_{1,n}(M)<1\})$.
\end{thm}
\begin{proof}
	The equivalence of (1) and (2) follows from the strict Schur-function criterion. Lemma~\ref{prescribed} gives a stable realization under (2), and Lemma~\ref{storage} gives a strict contraction by state similarity, preserving the denominator and transfer function. For (3), the Schur complement of $I-wD$ in $I-M\operatorname{diag}(z,wI_n)$ gives
	\[\det(I-M\operatorname{diag}(z,wI_n))=Q_{\textbf{y}}(w)(1-zf(w))=R_{\textbf{x},\textbf{y}}(z,w).\]
	The identity initially holds near zero and hence as a polynomial identity. On the closed bidisc the norm of $M\operatorname{diag}(z,wI_n)$ is at most $\|M\|<1$, so the determinant does not vanish. This proves (1) and the first image equality. For the second, nonvanishing on the closed bidisc is equivalent to nonvanishing on a slightly larger closed bidisc, by compactness and continuity. Equivalently the infimum in the definition of $\mu_{1,n}$ exceeds one (including infinity). This gives the second equality.
\end{proof}

The strict realization theorem also identifies the closed coefficient image. This consequence is useful when passing from interior points to spectral-set conditions on the closure.
\begin{cor}\label{closedimage}
	$\Gamma_{1,n}=\pi(\{M:\|M\|\le1\})$.
\end{cor}
\begin{proof}
	The image of the closed matrix ball is compact and contains $G$ by Theorem~\ref{realization}, so it contains $\Gamma_{1,n}$. Conversely, if $\|M\|\le1$, then $rM$ is a strict contraction for $0<r<1$. Continuity of $\pi$ gives $\pi(M)=\lim_{r\uparrow1}\pi(rM)\in\Gamma_{1,n}$.
\end{proof}
\begin{rem}
	The realization retains exactly $n$ state coordinates, including redundant states when common factors occur. It is a realization of the rational function associated with an individual coefficient point, not a realization theorem for arbitrary Schur functions on $G$.
\end{rem}
\section{Bergman spaces and kernel expansions}
We now pass from matricial representations to the holomorphic function theory of the domain. Unlike the boundary Hardy space, the Bergman space uses unnormalized Lebesgue volume $dV$ on $G$. The independent rotations of the two polynomial variables nevertheless provide the same grading by two nonnegative integer weights. This grading allows the kernel to be recovered from finite-dimensional moment matrices, without requiring explicit integration over the entire domain.

Write $A^2(G)=\mathcal O(G)\cap L^2(G,dV)$. Local mean-value estimates give bounded point evaluations, and also show that this is a closed subspace of $L^2(G)$. The torus action is
\[L_{\alpha,\beta}(\textbf{x},\textbf{y})=((\alpha\beta^{j-1}x_j)_{j=1}^{n+1},(\beta^ly_l)_{l=1}^n).\]
Assign weights $(1,j-1)$ to $x_j$ and $(0,l)$ to $y_l$. Let $M_q$ be the column of monomials of weight $q\in\mathbb N_0^2$, omitting empty spaces, and set $H_q=\int_G\overline{M_q}M_q^T\,dV$.

The key point in the following lemma is completeness: invariance alone gives orthogonality, but it is the Taylor expansion near the origin and connectedness of $G$ that identify every Fourier component with a polynomial.
\begin{lem}\label{weight}
	The torus Fourier projection of $A^2(G)$ at weight $q$ has range exactly the span of the monomials in $M_q$; all other characters have zero range. These finite-dimensional ranges are mutually orthogonal and their sum is dense.
\end{lem}
\begin{proof}
	The action $f\mapsto f\circ L_{\alpha,\beta}$ is unitary, since the domain and volume are invariant. It is strongly continuous: continuous compactly supported functions are dense in ambient $L^2$ and the action is continuous there by dominated convergence, then by approximation on all of $L^2$. The projection at character $(q_1,q_2)$ is
	\[E_q f(Z)=\int_{\T^2}\bar\alpha^{q_1}\bar\beta^{q_2} f(L_{\alpha,\beta}Z)\,dm(\alpha)dm(\beta).\]
	The integral is a Hilbert-space integral and agrees pointwise by bounded evaluation. On a small invariant polydisc about zero, integrate the Taylor expansion term by term. Only monomials of weight $q$ survive. Since every coordinate has strictly positive sum of its two weights, each such monomial has ordinary degree at most $q_1+q_2$. Thus the resulting polynomial is finite, and the identity theorem extends the formula to $G$. Orthogonality follows from character orthogonality. Completeness follows from the convergence in Hilbert norm of the two-variable Fej\'er means of the strongly continuous unitary action, by the approximate identity property of the Fej\'er kernels.
\end{proof}

Having identified the orthogonal summands, we may compute the reproducing kernel of each summand by inverting its Gram matrix. The following theorem is the volume analogue of the boundary moment-matrix representation.
\begin{thm}\label{bergman}
	The Bergman space is the orthogonal sum of its polynomial weight spaces, and its kernel is
	\[B_G(Z,W)=\sum_q M_q(Z)^TH_q^{-1}\overline{M_q(W)}.\]
	The series converges locally uniformly on $G\times G$. In particular $B_G(Z,0)=1/\operatorname{Vol}(G)$.
\end{thm}
\begin{proof}
	By Lemma~\ref{weight}, the weight spaces exhaust $A^2(G)$. For a nonzero coefficient column $c$, the polynomial $M_q^Tc$ is not identically zero on the open domain. Hence $c^*H_qc=\int_G|M_q^Tc|^2dV>0$. The kernel of this finite-dimensional space is $M_q(Z)^TH_q^{-1}\overline{M_q(W)}$, as is verified by integration against $M_q(W)^Tc$.
	
	Choose orthonormal bases of all summands and combine them into a complete orthonormal system $(e_j)$. The evaluation vectors $k_Z$ satisfy $\|k_Z\|^2=B_G(Z,Z)$, locally bounded by the mean-value inequality. Cauchy estimates on slightly larger compact neighbourhoods show that $Z\mapsto k_Z$ is norm-continuous: the derivatives of every unit-norm function are uniformly bounded there. Thus the image of a compact set under this map is compact in the Hilbert space. The tails of the orthogonal expansions of $k_Z$ converge uniformly on this compact image, by finite-net approximation and contractivity of the projections. Cauchy--Schwarz now gives local uniform convergence of $\sum_j e_j(Z)\overline{e_j(W)}$, and hence of the grouped moment-matrix series. Only the constant monomial survives at $W=0$, and its squared norm is $\operatorname{Vol}(G)$.
\end{proof}

\subsection{Fibre representation and matrix-weighted kernels}
The preceding expansion treats numerator and denominator variables simultaneously. The strict Schur-function criterion also exhibits $G$ as a family of balanced convex norm balls over $\G_n$. Separating these variables leads to a different kernel representation, in which the geometry of each fibre enters through a matrix-valued weight on the base.

For $\textbf{y}\in\G_n$, define $F_{\textbf{y}}=\{x:\max_{w\in\T}|P_{\textbf{x}}(w)/Q_{\textbf{y}}(w)|<1\}$ and $\omega(\textbf{y})=\operatorname{Vol}(F_{\textbf{y}})$. The maximum defines a norm, since the numerator map is linear and injective and $Q_{\textbf{y}}$ has no boundary zeros. Thus $F_{\textbf{y}}$ is balanced and convex. Fubini gives $\operatorname{Vol}(G)=\int_{\G_n}\omega(\textbf{y})dV(\textbf{y})$. Let $N_k$ be the column of monomials of ordinary degree $k$ in $\textbf{x}$ and put
\[W_k(\textbf{y})=\int_{F_y}\overline{N_k(\textbf{x})}N_k(\textbf{x})^T\,dV(\textbf{x}).\]
Before identifying the kernel, we establish the analytic properties of these matrix weights. In particular, their local lower bounds ensure that the coefficient spaces are genuine Hilbert spaces of holomorphic functions rather than merely measurable weighted spaces.
\begin{lem}\label{matrixweight}
	The matrices $W_k$ are measurable and positive definite. On each compact subset $E\subset\G_n$ there exists $c_E>0$ with $W_k(\textbf{y})\ge c_E I$ for $\textbf{y}\in E$. The space of holomorphic columns with finite norm $\int_{\G_n}f^*W_k f\,dV$ is complete and has locally bounded point evaluations.
\end{lem}
\begin{proof}
	Measurability follows by integrating the measurable function given by the integrand times the indicator of the open set $G$. Each fibre contains a ball about zero, and integration of the squared modulus of a nonzero polynomial over that ball is positive. For compact $E$, openness of $G$ and compactness of $\{0\}\times E$ give a common ball $B(0,r)$ contained in every $F_{\textbf{y}}$, $\textbf{y}\in E$. The Gram matrix of $N_k$ on this ball is positive definite, giving the uniform lower bound. Local mean-value estimates for holomorphic columns on slightly larger compact neighbourhoods give locally bounded evaluations in the weighted norm. A Cauchy sequence in this norm converges locally uniformly to a holomorphic column, and also in the ambient weighted $L^2$ space (which is isometric to ordinary vector $L^2$ by multiplication by $W_k^{1/2}$. The local lower bound identifies these two limits almost everywhere, proving completeness.
\end{proof}

Let $L_k(\textbf{y},\textbf{v})$ denote the matrix reproducing kernel of the space in Lemma~\ref{matrixweight}, with the convention that it is the sum of $f_i(\textbf{y})f_i(\textbf{v})^*$ over an orthonormal basis of columns. The next result expresses the Bergman kernel of $G$ in terms of these kernels on the lower-dimensional base.
\begin{thm}\label{fibre}
	For $(\textbf{x},\textbf{y}),(\textbf{u},\textbf{v})\in G$,
	\[B_G((\textbf{x},\textbf{y}),(\textbf{u},\textbf{v}))=\sum_{k\ge0}N_k(\textbf{x})^TL_k(y,v)\overline{N_k(u)}.\]
	The series converges locally uniformly. In particular $B_G((0,y),(0,v))=B_{\G_n,\omega}(y,v)$.
\end{thm}
\begin{proof}
	The circle action $\textbf{x}\mapsto\alpha \textbf{x}$ gives mutually orthogonal homogeneous summands by Fourier projection, with dense sum by the same approximate identity argument as in Lemma~\ref{weight}. For a function in the $k$th summand, Taylor expansion in $\textbf{x}$ near $(0,\textbf{y})$ shows that it has the form $N_k(\textbf{x})^Tf(\textbf{y})$. The coefficients are holomorphic in $\textbf{y}$, being derivatives along the zero section. The identity extends throughout each connected fibre. Conversely, every such holomorphic column defines a homogeneous holomorphic function on $G$. Fubini gives the exact norm identity
	\[\int_G|N_k(\textbf{x})^Tf(\textbf{y})|^2dV(\textbf{x},\textbf{y})=\int_{\G_n}f(\textbf{y})^*W_k(\textbf{y})f(\textbf{y})dV(\textbf{y}).\]
	Thus the correspondence is unitary onto the $k$th summand. Transporting orthonormal bases gives the stated series, with local uniform convergence by the compact evaluation-vector argument of Theorem~\ref{bergman}. At $\textbf{x}=\textbf{u}=0$ all positive degrees vanish and $N_0=1$, $W_0=\omega$, giving the scalar weighted kernel.
\end{proof}

This formula separates the contribution of the fibre degree from the base geometry. In particular, the zero section is governed by a weighted Bergman kernel on the symmetrized polydisc, rather than its ordinary unweighted kernel.
\section{An explicit kernel formula on an automorphism orbit}
The preceding representations involve moments that need not be explicitly computable. A complementary approach is to exploit the projective action of disc automorphisms on the coefficient space. We identify a family of points which can be moved to the origin by such transformations. The transformation law of the Bergman kernel then yields a closed expression, including nonvanishing and metric information on this orbit.

Put $m=2(n+1)$ and let $\xi(a,b)$ be the coefficient point of $(1-az)(1-bw)^n$, for $a,b\in\D$. Thus $y_l=\binom nl b^l$ and $x_j=a\binom n{j-1}b^{j-1}$. These points belong to $G$ by nonvanishing on the closed bidisc.

We first record the automorphism and its complex Jacobian separately, since the determinant exponent is central to the kernel calculation. The coefficient space before normalization has dimension $m$, whereas the affine coefficient domain has dimension $m-1$.
\begin{prop}\label{projective}
	For $a,b\in\D$, the map $F=F_{a,b}$ defined by
	\[R_{F(Z)}(z,w)=\frac{(1+az)(1+bw)^n}{R_Z(\bar a,\bar b)}R_Z\left(\frac{z+\bar a}{1+az},\frac{w+\bar b}{1+bw}\right)\]
	is a biholomorphic automorphism of $G$, with $F(\xi(a,b))=0$ and
	\[J_F(Z)=\frac{C}{R_Z(\bar a,\bar b)^m},\qquad C=(1-|a|^2)^{m/2}(1-|b|^2)^{nm/2}.\]
\end{prop}
\begin{proof}
	The unnormalized expression is a polynomial of bidegree at most $(1,n)$, with constant coefficient $R_Z(\bar a,\bar b)\ne0$. The two substitutions are disc automorphisms preserving the closed disc, and their prefactors are nonzero there. Hence the normalized polynomial defines a point of $G$. The coefficient map is holomorphic, and applying the substitutions with parameters $-a,-b$ reverses the transformation up to a nonzero scalar, which disappears upon normalization. This proves biholomorphicity. Substituting the polynomial of $\xi(a,b)$ gives the constant polynomial one after normalization.
	
	On the full coefficient space, the unnormalized substitution is a linear map $L$, the tensor product of the degree-one and degree-$n$ symmetric-power representations of the matrices $\left(\begin{smallmatrix}1&a\\\bar a&1\end{smallmatrix}\right)$ and $\left(\begin{smallmatrix}1&b\\\bar b&1\end{smallmatrix}\right)$ (or their transposes according to basis convention). For a two-dimensional matrix $A$ with eigenvalues $\lambda_1,\lambda_2$, the eigenvalues of its degree-$r$ symmetric power, when diagonalizable, are $\lambda_1^{r-j}\lambda_2^j$, $0\le j\le r$. Multiplying gives $(\det A)^{r(r+1)/2}$; polynomial continuity extends the formula to all matrices. The tensor product determinant identity therefore gives $\det L=(1-|a|^2)^{n+1}(1-|b|^2)^{n(n+1)}=C$.
	
	Write $d=m-1$, $v(Z)=(1,Z)^T$ in signed coefficient coordinates, and $Lv(Z)=s(Z)(1,F(Z))^T$, where $s=R_Z(\bar a,\bar b)$. The determinant of the matrix with columns $v,\partial_1v,\ldots,\partial_dv$ is one. Applying $L$ gives determinant $\det L$. Subtract from each differentiated column $(\partial_j s)/s$ times the first column. The resulting columns are $s(1,F)^T$ and $s(0,\partial_jF)^T$. Factoring $s$ from all $m$ columns gives $\det L=s^m J_F$. Passing from signed coefficients to the original coefficient coordinates conjugates the derivative by the same fixed invertible diagonal matrix, so its determinant is unchanged.
\end{proof}

The Jacobian formula makes it possible to evaluate the kernel whenever one argument lies in the indicated orbit. The normalization at zero from Theorem~\ref{bergman} is precisely what eliminates the unknown moment matrices.
\begin{thm}\label{orbit}
	For $Z\in G$ and $a,b\in\D$,
	\[B_G(Z,\xi(a,b))=\frac{1}{\operatorname{Vol}(G)R_Z(\bar a,\bar b)^{2n+2}}.\]
	In particular the kernel does not vanish whenever either argument lies in this orbit, and
	\[B_G(\xi(a,b),\xi(a,b))=\frac{(1-|a|^2)^{-m}(1-|b|^2)^{-nm}}{\operatorname{Vol}(G)}.\]
\end{thm}
\begin{proof}
	For a biholomorphism $F$ of $G$, change of variables shows that $h\mapsto J_F(h\circ F)$ is unitary on $A^2(G)$. Applying it to an orthonormal basis gives the transformation law
	\[B_G(Z,W)=J_F(Z)B_G(F(Z),F(W))\overline{J_F(W)}.\]
	For the automorphism of Proposition~\ref{projective}, $F(\xi)=0$ and $s(\xi)=(1-|a|^2)(1-|b|^2)^n$, so $s(\xi)^m=C^2$ and $J_F(\xi)=C^{-1}$. The constant kernel value at zero gives the claimed expression. The denominator is nonzero by the defining property of $G$. Hermitian symmetry gives nonvanishing when the first argument is in the orbit as well. Setting $Z=\xi$ yields the diagonal formula.
\end{proof}

The orbit formula does not imply global nonvanishing of the Bergman kernel. It does, however, give exact information about the restriction of the Bergman metric to this two-dimensional family. At the origin, the torus action further forces all mixed metric coefficients to vanish.
\begin{cor}\label{metric}
	The Bergman metric at zero is diagonal in coefficient coordinates. With the convention $g_{i\bar j}=\partial_i\bar\partial_j\log B_G(Z,Z)$, its entries in the $x_1$ and $y_1$ directions are $m$ and $m/n$, respectively. The pullback of the metric under $\xi$ is
	\[\xi^*g=\frac{m\,|da|^2}{(1-|a|^2)^2}+\frac{nm\,|db|^2}{(1-|b|^2)^2}.\]
\end{cor}
\begin{proof}
	The torus action is unitary in coefficient coordinates and preserves the kernel diagonal. Differentiating at its fixed point zero shows that a mixed metric coefficient can be nonzero only when the corresponding coordinate characters agree. All coordinate weights are distinct, so the matrix is diagonal. The logarithm of the diagonal formula in Theorem~\ref{orbit} is $-\log\operatorname{Vol}(G)-m\log(1-|a|^2)-nm\log(1-|b|^2)$. Taking its complex Hessian gives the pullback formula. At zero, $\partial_a\xi=e_{x_1}$ and $\partial_b\xi=ne_{y_1}$, so the metric entries are $m$ and $nm/n^2=m/n$.
\end{proof}

The explicit orbit calculation complements the moment and fibre representations: the former provides closed expressions on a geometrically distinguished family, while the latter describe the kernel throughout the domain. Determining global kernel nonvanishing or explicit values of all remaining metric coefficients requires further analysis.

\section{Complex geodesics and the Lempert property}
The boundary-disc construction has a geometric significance beyond the maximum modulus principle. In fact, the distinguished coordinate supplies a holomorphic left inverse for each of these discs. We shall also obtain extremal discs from the norm structure of individual fibres. These local constructions must be distinguished from the global problem of whether every pair of points can be joined by a complex geodesic. A holomorphic retract onto a higher-dimensional symmetrized polydisc provides an obstruction to global Lempert equality.

For a domain $\Omega$, write $c_\Omega$, $k_\Omega$ and $\ell_\Omega$ for the Carath\'eodory pseudodistance, Kobayashi pseudodistance and Lempert function, respectively. With $\rho(\lambda,\mu)=\tanh^{-1}|(\lambda-\mu)/(1-\bar\mu\lambda)|$, define
\begin{align*}
	c_\Omega(Z,W)&=\sup_{h\in\mathcal O(\Omega,\D)}\rho(h(Z),h(W)),\\
	\ell_\Omega(Z,W)&=\inf\{\rho(\lambda,\mu):f\in\mathcal O(\D,\Omega),\ f(\lambda)=Z,\ f(\mu)=W\}.
\end{align*}
The Kobayashi pseudodistance is the infimum of sums of Lempert functions over finite chains joining the two points. The Schwarz--Pick lemma and the triangle inequality give $c_\Omega\le k_\Omega\le\ell_\Omega$. Each quantity decreases under holomorphic maps. We first record the mechanism by which retracts preserve these quantities; it will be used both for individual discs and for higher-dimensional subdomains.
\begin{lem}\label{retract-distance}
	Let $i:\Omega_1\to\Omega_2$ and $r:\Omega_2\to\Omega_1$ be holomorphic maps with $r\circ i=\mathrm{id}$. For $d=c,k,\ell$ and $Z,W\in\Omega_1$,
	\[d_{\Omega_2}(i(Z),i(W))=d_{\Omega_1}(Z,W).\]
	In particular, a holomorphic disc with a holomorphic left inverse is a complex geodesic for all three quantities.
\end{lem}
\begin{proof}
	Contractivity for $i$ gives the inequality with the left side no larger than the right. Applying contractivity for $r$ to $i(Z),i(W)$ gives the reverse inequality. For $\Omega_1=\D$, all three quantities coincide with $\rho$, by Schwarz--Pick and the identity map.
\end{proof}
\subsection{Geodesics through arbitrary points}
The reflected polynomial pair used in the boundary analysis preserves the positivity of the difference $|Q|^2-|P|^2$ on the unit circle. The highest mixed coefficient transforms by a disc automorphism, suggesting that it can be used as an extremal holomorphic function on the entire domain. The following theorem makes this observation precise.
\begin{thm}\label{geod}
	Every $Z=(\textbf{x},\textbf{y})\in G$ lies on a rational complex geodesic extending holomorphically past $\overline\D$ and mapping $\T$ into $K$. With $c=(-1)^nx_{n+1}$ and reflection taken in degree $n$, this disc is given by the coefficient vectors of
	\[Q_\lambda=\frac{Q_{\textbf{y}}+\lambda P_{\textbf{x}}^\sim}{1+\lambda\bar c},\qquad P_\lambda=\frac{P_{\textbf{x}}+\lambda Q_{\textbf{y}}^\sim}{1+\lambda\bar c}.\]
	It passes through $Z$ at zero and has a holomorphic left inverse on $G$.
\end{thm}
\begin{proof}
	Write $Q=Q_{\textbf{y}}$, $P=P_{\textbf{x}}$. Diagonal restriction of $R_Z$ factors into $n+1$ terms $1-a_jt$ with $|a_j|<1$; comparison of highest coefficients gives $|c|<1$. The normalizing denominator is therefore nonzero on a neighbourhood of the closed disc. Since $P^\sim(0)=\bar c$, we have $Q_\lambda(0)=1$. The coefficient vectors consequently define a rational map $f$ holomorphic past the closed disc, with $f(0)=Z$.
	
	On $\T$, $F^\sim(w)=w^n\overline{F(w)}$. Since $|P|<|Q|$ there, Rouch\'e's theorem gives that $Q+\lambda P^\sim$ is zero-free on the closed disc whenever $|\lambda|\le1$. Expanding the squared moduli, the cross terms cancel and yield
	\[|Q_\lambda|^2-|P_\lambda|^2=\frac{(1-|\lambda|^2)(|Q|^2-|P|^2)}{|1+\lambda\bar c|^2}\quad\text{on }\T.\]
	For $|\lambda|<1$ the difference is strictly positive, proving membership in $G$. For $|\lambda|=1$, the quotient has modulus one on the circle and is contractive in the disc. Thus $f(\lambda)\in\overline G$ by the closure characterization. The highest coefficient of $P_\lambda$ is $(c+\lambda)/(1+\bar c\lambda)$, so $|x_{n+1}(f(\lambda))|=1$ on $\T$. The boundary characterization gives $f(\T)\subset K$.
	
	The function $t(W)=(-1)^nx_{n+1}(W)$ maps $G$ holomorphically into $\D$ by the same diagonal factorization. Hence
	\[h(W)=\frac{t(W)-c}{1-\bar c t(W)}\]
	is holomorphic into $\D$. Direct substitution gives $h(f(\lambda))=\lambda$. Lemma~\ref{retract-distance} now proves the geodesic assertion, including injectivity.
\end{proof}
The preceding left inverse identifies the intrinsic distance along each of these discs with a single coefficient distance. In particular, the remaining coordinates need not be used to compute the distance between two points on the same disc.
\begin{cor}
	For $Z,W$ on the image of any disc in Theorem~\ref{geod},
	\[c_G(Z,W)=k_G(Z,W)=\ell_G(Z,W)=\rho(x_{n+1}(Z),x_{n+1}(W)).\]
\end{cor}
\begin{proof}
	Write $Z=f(\lambda)$ and $W=f(\mu)$. The three distances equal $\rho(\lambda,\mu)$ by the left inverse. The distinguished coordinate of $f$ is a disc automorphism, which preserves $\rho$.
\end{proof}
\subsection{Fibre geodesics and a bidisc retract}
For fixed $\textbf{y}\in\G_n$, the fibre is the unit ball of the norm $x\mapsto\|P_{\textbf{x}}/Q_{\textbf{y}}\|_\infty$. Its radial discs are extremal in the fibre, but extremality in the larger domain requires a global holomorphic test function. Evaluation of the quotient at a fixed boundary point supplies exactly such a function.
\begin{prop}\label{fibre-geod}
	Let $\textbf{y}\in\G_n$ and $\textbf{u}\in\C^{n+1}$ satisfy $\|P_{\textbf{u}}/Q_{\textbf{y}}\|_\infty=1$. Then $f(\lambda)=(\lambda \textbf{u},\textbf{y})$ is a complex geodesic. In particular,
	\[c_G((0,\textbf{y}),(\textbf{x},\textbf{y}))=k_G((0,\textbf{y}),(\textbf{x},\textbf{y}))=\ell_G((0,\textbf{y}),(\textbf{x},\textbf{y}))=\rho(0,\|P_{\textbf{x}}/Q_{\textbf{y}}\|_\infty).\]
\end{prop}
\begin{proof}
	The fibre criterion gives $f(\D)\subset G$ by linearity of $P_{\textbf{x}}$ in $\textbf{x}$. Compactness of $\T$ gives a point $w_0$ where the norm is attained. Put $\theta=P_{\textbf{u}}(w_0)/Q_{\textbf{y}}(w_0)\in\T$. For every $(\textbf{v},\textbf{s})\in G$, $Q_{\textbf{s}}(w_0)\ne0$ and $|P_{\textbf{v}}(w_0)/Q_{\textbf{s}}(w_0)|<1$. Thus $H(v,s)=\bar\theta P_{\textbf{v}}(w_0)/Q_{\textbf{s}}(w_0)$ is holomorphic into $\D$ and $H\circ f=\mathrm{id}$. Apply Lemma~\ref{retract-distance}. For $\textbf{x}\ne0$, put $r=\|P_{\textbf{x}}/Q_{\textbf{y}}\|_\infty\in(0,1)$ and $\textbf{u}=\textbf{x}/r$; then $f(0)=(0,\textbf{y})$ and $f(r)=(\textbf{x},\textbf{y})$. The case $\textbf{x}=0$ is immediate.
\end{proof}
A second source of exact distance formulas is the two-dimensional family of factorized polynomials previously used in the Bergman kernel calculation. This family is not merely a parametrized submanifold: it is the image of a holomorphic retraction.
\begin{prop}\label{bidisc-retract}
	The map $\xi:\D^2\to G$ determined by $R_{\xi(a,b)}=(1-az)(1-bw)^n$ embeds the bidisc as a holomorphic retract. For $d=c,k,\ell$,
	\[d_G(\xi(a,b),\xi(a',b'))=\max\{\rho(a,a'),\rho(b,b')\}.\]
\end{prop}
\begin{proof}
	The factorized polynomial is nonvanishing on the closed bidisc. Its coefficients are $x_j=a\binom n{j-1}b^{j-1}$ and $y_j=\binom nj b^j$. On $G$, $|x_1|=|P_{\textbf{x}}(0)/Q_{\textbf{y}}(0)|<1$, and $|y_1|<n$ by the elementary symmetric representation. Therefore $r_0(\textbf{x},\textbf{y})=(x_1,y_1/n)$ maps into $\D^2$ and $r_0\circ\xi=\mathrm{id}$. To verify the distance formula on the bidisc, apply coordinate disc automorphisms sending $(a,b)$ to zero and the other point to $(A,B)$. Put $r=\max(|A|,|B|)$. If $r>0$, the disc $\lambda\mapsto(\lambda A/r,\lambda B/r)$ joins zero to $(A,B)$ at $r$, giving the upper bound for $\ell$. Coordinate projections give the matching lower bound for $c$. If $r=0$ the points coincide. The retract lemma completes the proof.
\end{proof}
\subsection{A symmetrized-polydisc retract and global failure of Lempert equality}
The existence of geodesics through every point does not imply that every pair can be joined by one. To investigate the global question, we use diagonal restriction of the defining polynomial. Its natural right inverse is obtained by polarization, which preserves stability by the Grace--Walsh--Szeg\"{o} coincidence theorem. This yields a retract of dimension $n+1$ rather than merely a two-dimensional family.
\begin{thm}\label{retract}
	Put $m=n+1$. The symmetrized polydisc $\G_m$ is a holomorphic retract of $G$. More precisely, the linear maps
	\[r(\textbf{x},\textbf{y})=(x_1+y_1,\ldots,x_n+y_n,x_{n+1}),\qquad j(s):\quad x_k=\frac{k}{m}s_k,\quad y_l=\frac{m-l}{m}s_l\]
	(where $1\le k\le m$, $1\le l<m$) satisfy $r(G)\subset\G_m$, $j(\G_m)\subset G$ and $r\circ j=\mathrm{id}$.
\end{thm}
\begin{proof}
	For $(\textbf{x},\textbf{y})\in G$, the polynomial $R_{\textbf{x},\textbf{y}}(t,t)$ is nonvanishing on $\overline\D$ and has constant coefficient one. Its signed coefficients are exactly $r(\textbf{x},\textbf{y})$. Factoring it into $m$ terms $1-a_kt$, with zero parameters permitted when the degree drops, gives $|a_k|<1$. Thus $r(\textbf{x},\textbf{y})\in\G_m$.
	
	Conversely let $s\in\G_m$ and $p(t)=1+\sum_{k=1}^m(-1)^ks_kt^k$. Its symmetric multi-affine polarization is
	\[\widehat p(t_1,\ldots,t_m)=1+\sum_{k=1}^m\frac{(-1)^ks_k}{\binom mk}e_k(t_1,\ldots,t_m).\]
	Here $e_k$ is the elementary symmetric polynomial and $\widehat p(t,\ldots,t)=p(t)$. The Grace--Walsh--Szeg\"{o} theorem for the convex circular region $\overline\D$ asserts that every value of $\widehat p$ on $\overline\D^m$ equals $p(t)$ for some $t\in\overline\D$. Since $p$ is nonvanishing there, so is $\widehat p$ on the closed polydisc. On setting $t_1=z$ and $t_2=\cdots=t_m=w$, we have
	\[e_k(z,w,\ldots,w)=\binom{m-1}{k}w^k+\binom{m-1}{k-1}zw^{k-1}.\]
	The ratios of the two binomial coefficients to $\binom mk$ are $(m-k)/m$ and $k/m$, respectively. Comparing coefficients gives $\widehat p(z,w,\ldots,w)=R_{j(s)}(z,w)$, which is zero-free on the closed bidisc. Hence $j(s)\in G$. Finally, the first $m-1$ coordinates of $r(j(s))$ equal $s_k$ and the last equals $s_m$. This proves the assertion.
\end{proof}
The retract preserves all three invariant quantities. Consequently, any failure of the triangle inequality for the Lempert function on the symmetrized polydisc persists on the larger coefficient domain. The following consequence uses the known result of Nikolov, Pflug and Zwonek \cite{NPZ}.
\begin{cor}\label{lempertfailure}
	For $n\ge2$, the Lempert function of $G$ fails the triangle inequality. There exist $Z,W\in G$ such that $c_G(Z,W)\le k_G(Z,W)<\ell_G(Z,W)$.
\end{cor}
\begin{proof}
	Since $m=n+1\ge3$, the result of Nikolov, Pflug and Zwonek supplies $s_1,s_2,s_3\in\G_m$ for which $\ell(s_1,s_3)>\ell(s_1,s_2)+\ell(s_2,s_3)$. By Theorem~\ref{retract} and Lemma~\ref{retract-distance}, the same inequality holds for $j(s_1),j(s_2),j(s_3)$ in $G$. In particular,
	\[k_G(j(s_1),j(s_3))\le\ell_G(j(s_1),j(s_2))+\ell_G(j(s_2),j(s_3))<\ell_G(j(s_1),j(s_3)).\]
	The inequality for $c_G$ follows from $c_G\le k_G$.
\end{proof}
\begin{rem}
	For $n=1$ the domain is the tetrablock up to permutation of coordinates, for which global Lempert equality is known \cite{EKZ}. Thus the equality holds precisely for $n=1$ in the present indexing. Related non-Lempert results for generalized tetrablocks were studied by Zapa{\l}owski \cite{Zap}. The indexing by total matrix size must be distinguished from indexing by repeated block size. The argument above covers total size three as well. We make no priority claim for this retract argument, nor do we claim a classification of all complex geodesics.
\end{rem}
\section{Further structure of Toeplitz operators}
The Brown--Halmos characterization identifies Toeplitz operators by algebraic relations on the Hardy space. We now examine the consequences at matrix levels and for the $C^*$-algebra generated by continuous symbols. The minimal unitary extension supplies a mechanism for recovering multiplication operators from compressions, while purity of the distinguished-coordinate isometry controls compact perturbations. These two properties play logically different roles and will be distinguished throughout.

Write $\mathcal H=H^2(K,\mu)$, $\mathcal K=L^2(K,\mu)$, $P=P_{\mathcal H}$, $U=M_{x_{n+1}}$ and $S=U|_{\mathcal H}$. For $\varphi\in L^\infty(K,\mu)$ put $\mathcal T_\varphi=PM_\varphi|_{\mathcal H}$. We use the earlier minimality identity $\mathcal K=\overline{\bigcup_{r\ge0}U^{-r}\mathcal H}$ and the Brown--Halmos characterization. Unless stated otherwise, $\mu$ is the product probability measure, for which $S$ is pure with infinite multiplicity. Inner products are linear in the first variable.
\subsection{Matrix norms, order and essential norms}
The scalar symbol norm identity can be extended to matrices without any additional geometric assumptions. The key point is that a common backward translate of the Hardy space contains any prescribed finite collection of vectors from the dense union. This observation also permits recovery of positivity from the compressed operators.
\begin{lem}\label{amplification}
	For $d\ge1$ put $H_d=\mathcal H\otimes\C^d$, $K_d=\mathcal K\otimes\C^d$, $U_d=U\otimes I_d$, $S_d=S\otimes I_d$. If $B\in\mathcal B(K_d)$ commutes with $U_d$ and $A=P_{H_d}B|_{H_d}$, then $\|B\|=\|A\|$. Moreover $B\ge0$ if and only if $A\ge0$.
\end{lem}
\begin{proof}
	The spaces $U_d^{-r}H_d$ increase and have dense union by scalar minimality and finite dimensionality of $\C^d$. Given $f,g$ in this union, choose a common $r$ so that $U_d^rf,U_d^rg\in H_d$. Commutation and unitarity give
	\[\langle Bf,g\rangle=\langle AU_d^rf,U_d^rg\rangle.\]
	Taking absolute values yields $|\langle Bf,g\rangle|\le\|A\|\|f\|\|g\|$. Density extends the estimate to $K_d$, proving $\|B\|\le\|A\|$; the reverse inequality is compression contractivity. If $A\ge0$, taking $g=f$ gives nonnegative quadratic forms on a dense subspace and hence on all of $K_d$. The polarization identity then implies positivity of $B$. The converse is immediate.
\end{proof}
For matrix-valued symbols, multiplication commutes with the scalar distinguished unitary. Thus the preceding lemma recovers the full matrix norm from the compression. Under the additional purity assumption, compact perturbations cannot decrease this norm, as the following theorem demonstrates.
\begin{thm}[Complete isometry and essential norm]\label{complete}
	For $\Phi\in L^\infty(K,\mu;M_d)$,
	\[\|\mathcal T_\Phi\|=\operatorname*{ess\,sup}_{\zeta\in K}\|\Phi(\zeta)\|.\]
	This norm equality holds for every finite positive full-support boundary measure. If $S$ is pure, then additionally $\|\mathcal T_\Phi\|_{\rm ess}=\|\mathcal T_\Phi\|$.
\end{thm}
\begin{proof}
	Apply Lemma~\ref{amplification} to $B=M_\Phi$. The norm of this multiplication operator equals the essential supremum of the pointwise matrix norm. For clarity, the upper estimate follows by integration; the lower estimate follows by testing on indicator functions times vectors from a countable dense subset of the unit sphere of $\C^d$, since the pointwise norm is the supremum over that subset.
	
	Since $U_dH_d\subset H_d$ and $M_\Phi$ commutes with $U_d$, compression gives $S_d^{*r}\mathcal T_\Phi S_d^r=\mathcal T_\Phi$ for all $r$. Purity implies $S_d^{*r}h\to0$ in norm by the Wold decomposition, and consequently $S_d^rh\to0$ weakly. If $C$ is compact on $H_d$, it follows that $\|CS_d^rh\|\to0$. Therefore
	\begin{align*}
		\|\mathcal T_\Phi h\|&=\|S_d^{*r}\mathcal T_\Phi S_d^rh\|\\
		&\le\|\mathcal T_\Phi-C\|\|h\|+\|CS_d^rh\|.
	\end{align*}
	Passing to the limit, then taking the supremum over unit vectors, gives $\|\mathcal T_\Phi\|\le\|\mathcal T_\Phi-C\|$. Taking the infimum over compact $C$ proves the essential norm identity, since $C=0$ is admissible.
\end{proof}
The same compression argument gives a matrix-order result. This is stronger than scalar positivity preservation: it identifies the operator system of symbols with its image at every matrix level, although the symbol correspondence is generally not multiplicative.
\begin{cor}\label{order}
	For every $d\ge1$, $\mathcal T_\Phi\ge0$ if and only if $\Phi(\zeta)\ge0$ almost everywhere. The symbol map is a unital complete order embedding and a complete isometry.
\end{cor}
\begin{proof}
	Lemma~\ref{amplification} identifies positivity of the compression with positivity of $M_\Phi$. Testing the latter on $\mathbf1_E v$ for measurable $E$ and vectors $v$ in a countable dense subset of $\C^d$ shows that $v^*\Phi(\zeta)v\ge0$ simultaneously almost everywhere for that subset. Continuity in $v$ and polarization give pointwise positive semidefiniteness. Conversely pointwise positivity gives a nonnegative integrated quadratic form. Unitality follows from $\mathcal T_1=I$, and complete isometry from Theorem~\ref{complete}.
\end{proof}
\subsection{Asymptotic products and recovery of symbols}
Toeplitz compression does not in general preserve multiplication. Nevertheless, the increasing family of backward translates exhausts the ambient boundary space. Conjugating a product by large powers of the distinguished isometry removes the intermediate compression in the strong operator topology. This is the mechanism behind the continuous-symbol quotient.
\begin{thm}[Asymptotic products]\label{asymprod}
	For $\varphi_1,\ldots,\varphi_l\in L^\infty(K,\mu)$, $l\ge1$,
	\[\operatorname*{s-lim}_{r\to\infty}S^{*r}\mathcal T_{\varphi_1}\cdots\mathcal T_{\varphi_l}S^r=\mathcal T_{\varphi_1\cdots\varphi_l}.\]
	This assertion requires minimality but not purity.
\end{thm}
\begin{proof}
	Put $P_r=U^{-r}PU^r$, the orthogonal projection onto $U^{-r}\mathcal H$. Minimality implies $P_r\to I$ strongly. Indeed, each vector in the increasing union is fixed by all sufficiently large $P_r$, and the projections are contractions. For $h\in\mathcal H$, $S^rh=U^rh$ and $S^{*r}=PU^{-r}|_{\mathcal H}$. Moving $U^r$ through each multiplication operator gives
	\[S^{*r}\mathcal T_{\varphi_1}\cdots\mathcal T_{\varphi_l}S^rh=PM_{\varphi_1}P_rM_{\varphi_2}\cdots P_rM_{\varphi_l}h.\]
	For $l=1$ there are no intermediate projections. For larger $l$, replace each $P_r$ successively by $I$. The difference is a finite telescoping sum, each term containing $P_r-I$ applied to a fixed vector, with all remaining factors uniformly bounded. Every term tends to zero in norm. The limit is $PM_{\varphi_1\cdots\varphi_l}h$, as required.
\end{proof}
\subsection{The continuous-symbol algebra}
The preceding asymptotic formula suggests assigning to a finite product of Toeplitz operators the product of its symbols. The main issue is whether this assignment is independent of the chosen expression for an operator. The norm identity and strong asymptotic formula resolve this issue and identify the kernel of the resulting homomorphism.
\begin{thm}[Continuous-symbol exact sequence]\label{exact}
	Let $\mathfrak T=C^*(\mathcal T_f:f\in C(K))$ and let $\mathfrak J$ be the closed two-sided ideal generated by $\mathcal T_f\mathcal T_g-\mathcal T_{fg}$, $f,g\in C(K)$. There is a surjective unital $*$-homomorphism $\sigma:\mathfrak T\to C(K)$ with $\sigma(\mathcal T_f)=f$ and exact sequence
	\[0\longrightarrow\mathfrak J\longrightarrow\mathfrak T\overset{\sigma}{\longrightarrow}C(K)\longrightarrow0.\]
	For the product measure, $\mathfrak T\cap\mathcal K(\mathcal H)\subseteq\mathfrak J$. Moreover $S^{*r}AS^r\to\mathcal T_{\sigma(A)}$ strongly for every $A\in\mathfrak T$.
\end{thm}
\begin{proof}
	Let $\mathfrak T_0$ be the algebra of finite sums of finite products of continuous-symbol Toeplitz operators. It is a unital $*$-algebra because $\mathcal T_f^*=\mathcal T_{\bar f}$, and its norm closure is $\mathfrak T$. Given a representation $A=\sum_i\prod_j\mathcal T_{f_{ij}}$, assign $f=\sum_i\prod_j f_{ij}$. Theorem~\ref{asymprod} gives $S^{*r}AS^r\to\mathcal T_f$ strongly. Hence $\|\mathcal T_f\|\le\|A\|$. Full support and continuity imply $\|f\|_{C(K)}=\|f\|_{L^\infty}$, so Theorem~\ref{complete} gives $\|f\|_{C(K)}\le\|A\|$. Applying this estimate to the difference of two representations proves well-definedness. The assignment respects multiplication, addition, adjoints and the identity by its construction. It therefore extends by continuity to a unital $*$-homomorphism $\sigma$ on $\mathfrak T$. It is onto since every $f\in C(K)$ is the image of $\mathcal T_f$.
	
	Every generating semicommutator belongs to $\ker\sigma$, hence $\mathfrak J\subset\ker\sigma$. In the quotient $\mathfrak T/\mathfrak J$, the map $\theta(f)=\mathcal T_f+\mathfrak J$ is a unital $*$-homomorphism by the defining relations of the ideal. Its range is closed (as the range of a $C^*$-homomorphism) and contains the generators of the quotient, so it is onto. The induced map $\widetilde\sigma$ satisfies $\widetilde\sigma\circ\theta=\mathrm{id}$. Surjectivity of $\theta$ then implies $\widetilde\sigma$ is injective. This proves exactness.
	
	For arbitrary $A\in\mathfrak T$, choose $A_j\in\mathfrak T_0$ with $\|A-A_j\|\to0$. For $h\in\mathcal H$, the difference $S^{*r}AS^rh-\mathcal T_{\sigma(A)}h$ has norm bounded by
	\[2\|A-A_j\|\|h\|+\|S^{*r}A_jS^rh-\mathcal T_{\sigma(A_j)}h\|.\]
	First let $r\to\infty$ and then $j\to\infty$. This proves the strong limit. If $A$ is compact and $S$ pure, then $\|AS^rh\|\to0$, so the limit vanishes. Injectivity of the symbol correspondence gives $\sigma(A)=0$, proving the compact inclusion.
\end{proof}
The exact sequence gives a lower bound for essential spectra. For real symbols, order bounds give the reverse inclusion because the distinguished boundary is connected. This argument does not require identifying the semicommutator ideal with the compact operators.
\begin{cor}\label{essential-spectrum}
Assume that $\mu$ is the product probability measure of Section~6 (or, more generally, that $S$ is pure).
	For $f\in C(K)$, $f(K)\subseteq\operatorname{spec}_{\rm ess}(\mathcal T_f)$. If $f$ is real-valued, then
	\[\operatorname{spec}(\mathcal T_f)=\operatorname{spec}_{\rm ess}(\mathcal T_f)=[\min_K f,\max_K f].\]
\end{cor}
\begin{proof}
	Let $q$ be the Calkin quotient. The kernel of $q|_{\mathfrak T}$ is contained in $\ker\sigma$ by Theorem~\ref{exact}, so $\sigma$ induces a unital homomorphism on the unital $C^*$-subalgebra $q(\mathfrak T)$. Spectral inclusion under unital homomorphisms and spectral permanence give $\operatorname{spec}_{C(K)}(f)\subset\operatorname{spec}(q(\mathcal T_f))$. The spectrum in $C(K)$ equals $f(K)$. For real $f$, compression of the pointwise order bounds gives $\min f\,I\le\mathcal T_f\le\max f\,I$. The spectrum of this self-adjoint operator is contained in the stated interval. Since $K\cong\Gamma_n\times\T$ is connected, $f(K)$ is the entire interval. The essential spectrum is contained in the spectrum, giving equality throughout.
\end{proof}
\subsection{The joint commutant and analytic Toeplitz operators}
The faithful holomorphic realization of the Hardy space permits a complementary description of the coordinate commutant. Since the constant function is cyclic for the coordinate tuple, an operator in the commutant is determined by its value on that function. Bounded point evaluations identify this action with holomorphic multiplication, while the Brown--Halmos relations identify its boundary symbol.
\begin{thm}[Commutant of the coordinate tuple]\label{multcomm}
	In the faithful holomorphic realization for the product measure, the joint commutant of the coordinate multiplication tuple consists exactly of bounded multiplication operators $M_h$ on $\mathcal H$. Every such operator is the restriction of a boundary multiplication operator leaving $\mathcal H$ invariant. Moreover $\sup_G|h|\le\|M_h\|$.
\end{thm}
\begin{proof}
	Let $A$ commute with all coordinate multipliers and put $h=A1$, regarded as a holomorphic function by faithful realization. For every polynomial $p$, commutation gives $Ap=p(A1)=ph$. For $f\in\mathcal H$, choose polynomials $p_j\to f$ in norm. Bounded evaluations give $p_j(Z)\to f(Z)$ and $(Ap_j)(Z)\to(Af)(Z)$ for each $Z\in G$. Thus $(Af)(Z)=h(Z)f(Z)$. Faithfulness proves $A=M_h$. Conversely bounded multiplication operators commute with each coordinate multiplier. If $k_Z$ denotes the evaluation vector, then $M_h^*k_Z=\overline{h(Z)}k_Z$. Since the constant function evaluates to one, $k_Z\ne0$, and hence $|h(Z)|\le\|M_h\|$.
	
	Write $S_j=M_{x_j}|_{\mathcal H}$ and $T_j=M_{y_j}|_{\mathcal H}$. The boundary reflection identities give $S_j^*S=T_{n+1-j}$ and $T_j^*S=S_{n+1-j}$. Commutation with $S$ gives $S^*AS=A$, and
	\[S_j^*AS=S_j^*SA=T_{n+1-j}A=AT_{n+1-j}.\]
	Similarly $T_j^*AS=AS_{n+1-j}$. The Brown--Halmos characterization therefore gives $A=\mathcal T_\varphi$ for a unique $\varphi\in L^\infty(K,\mu)$. To prove invariance rather than just compression, take $h_0,k\in\mathcal H$ and $r\ge0$. Then
	\begin{align*}
		\langle M_\varphi h_0,U^{-r}k\rangle&=\langle M_\varphi U^rh_0,k\rangle\\
		&=\langle AS^rh_0,k\rangle=\langle U^rAh_0,k\rangle\\
		&=\langle Ah_0,U^{-r}k\rangle.
	\end{align*}
	Minimality gives equality against a dense subspace of $\mathcal K$, so $M_\varphi h_0=Ah_0$. In particular $\varphi=A1$ as a boundary vector. Thus $A$ is an analytic Toeplitz operator in the asserted sense.
\end{proof}
The semicommutator ideal differs from the classical compact ideal. The infinite multiplicity of the distinguished shift gives a direct obstruction, which is worth recording explicitly.
\begin{prop}\label{noncompact-ideal}
	For the product measure, $\mathfrak J$ contains a noncompact projection of infinite rank. In particular $\mathfrak J$ is not contained in $\mathcal K(\mathcal H)$.
\end{prop}
\begin{proof}
	Since $\mathcal T_{x_{n+1}}=S$, $\mathcal T_{\bar x_{n+1}}=S^*$ and $|x_{n+1}|^2=1$ on $K$, the projection $I-SS^*$ is the negative of a generating semicommutator. Its range is the wandering subspace $\mathcal H\ominus S\mathcal H$, which has infinite dimension by the Fourier decomposition (it contains the degree-zero holomorphic polynomial space in the base variables). An infinite-rank orthogonal projection is not compact, proving the claim.
\end{proof}
\begin{rem}
	The exact sequence identifies the semicommutator ideal, not the compact ideal. The inclusion of compact elements of $\mathfrak T$ in $\mathfrak J$ does not assert that all compact operators belong to $\mathfrak T$. The results use standard lifting and asymptotic methods adapted to the present boundary geometry; their literature priority is not asserted.
\end{rem}

\end{document}